\documentclass[11pt]{amsart}
\usepackage{amsfonts, bm}
\allowdisplaybreaks

\usepackage{xcolor}
\usepackage{hyperref}
\usepackage{enumitem}
\makeatletter

\renewcommand{\tocsection}[3]{%
	\indentlabel{\@ifnotempty{#2}{\bfseries\ignorespaces#1 #2\quad}}\bfseries#3}

\usepackage{amsmath}
\usepackage{amssymb}
\usepackage{cite}
\newcommand\R{\mathbb R}
\newtheorem{theorem}{Theorem}[section]
\newtheorem{lemma}[theorem]{Lemma}
\newtheorem{proposition}[theorem]{Proposition}
\newtheorem{corollary}[theorem]{Corollary}
\numberwithin{equation}{section}

\makeatother

\usepackage{mathtools,needspace}
\newcommand{\F}{\mathcal F}
\makeatletter
\newcommand{\conditionlabel}[2]{%
  \begingroup
  \def\@currentlabel{\ensuremath{#1}}%
  \phantomsection\label{#2}%
  \endgroup}
\makeatother
\hypersetup{hypertexnames=false,colorlinks=false,pdfborder={0 0 1},
  pdftitle={Precise spreading rates for the radial nonlocal Fisher--KPP free boundary problem},
  pdfauthor={Hongkai Cao, Yihong Du, Wenjie Ni and Xiaoyan Zhang},
  pdfsubject={Spreading rates and delay estimates}}
\begin{document}

\title[Precise spreading rates]{Precise spreading rates  for the radial nonlocal Fisher--KPP free boundary problem}
\author[H. Cao, Y. Du, W. Ni, X. Zhang]{Hongkai Cao$^\dag$,  Yihong Du$^\ddag$, Wenjie Ni$^\ddag$ and Xiaoyan Zhang$^\dag$}
	\thanks{\hspace{-.5cm}
		\mbox{\ \ $^\dag$} School of Mathematics, Shandong University, Jinan, China.
		\\
		\mbox{\ \ $^\ddag$} School of Science and Technology, University of New England, Armidale, NSW 2351, Australia.
		\\
		\mbox{\small \ \ \ \  Emails:} chk@mail.sdu.edu.cn (H. Cao),\ ydu@une.edu.au (Y. Du),\ wni2@une.edu.au (W. Ni), \ zxysd@sdu.edu.cn (X. Zhang)}
	\thanks{ The research of Y. Du and W. Ni was supported by the Australian Research Council.
		The research of X. Zhang was supported by  the Natural Science Foundation of Shandong Province (No. ZR2021MA062)%
	}
\date{\today}
\begin{abstract}
We revisit the radially symmetric Fisher--KPP equation with nonlocal diffusion and free boundary $|x|=h(t)$, considered by Du and Ni in \cite{ref5, ref4}. We obtain precise spreading rates of $h(t)$ which significantly sharpen the results of \cite{ref5}, and  answer a question left open there. The new techniques developed here allow us to also improve results for dimension $N=1$ obtained by Du and Ni in \cite{ref3, ref2}.

\medskip

\end{abstract}
\maketitle
	\tableofcontents

\section{Introduction and main results}\label{sec1}

In this paper, we revisit the following radially symmetric Fisher--KPP nonlocal diffusion problem with a free boundary in $\R^N$, $N\ge2$, considered first by Du and Ni \cite{ref4}:

\begin{equation}\label{eq1.1}
\left\{\begin{aligned}
&u_t=d\int_{B_{h(t)}}J(x-y)u(t,y)\,dy-du+f(u),&&t>0,\quad |x|<h(t),\\
&u(t,x)=0,&&t>0,\quad |x|\ge h(t),\\
&h'(t)=\frac{\mu}{s_Nh(t)^{N-1}}\int_{B_{h(t)}}\int_{B_{h(t)}^c}J(x-y)u(t,x)\,dy\,dx,&&t>0,\\
&h(0)=h_0,\quad u(0,x)=u_0(x),&&|x|\le h_0,
\end{aligned}\right.
\end{equation}
where $d,\mu,h_0$ are given positive constants, $B_R=\{x\in\R^N:|x|<R\}$ for $R>0$, $B_R^c=\R^N\setminus B_R$, and $s_N=|\partial B_1|$ is the area of the unit sphere in $\R^N$.
The initial function $u_0$ satisfies
\[
u_0\in C(\overline{B}_{h_0})\text{ is radially symmetric},\quad
u_0=0\text{ on }\partial B_{h_0}\text{ and }u_0>0\text{ in }B_{h_0}.
\]
The nonlinear function $f$ is of  Fisher--KPP type, namely, it satisfies

\conditionlabel{\bf F}{F}
\[
\bm{(\mathrm{F})}:\quad \left\{\begin{aligned}
&f\in C^1([0,\infty)),\quad f(0)=f(1)=0,\quad f'(0)>0>f'(1),\\
&(1-u)f(u)>0\quad\text{for }u>0,\ u\ne1,\\
&f(u)/u\text{ is decreasing for }u>0.
\end{aligned}\right.
\]
The kernel function $J$  satisfies

\conditionlabel{\bf J}{J}
\[
{\bf (J)}:\quad J\in C(\R^N)\cap L^\infty(\R^N),\; J\ge0,\; J(0)>0,\; J(x)=J(|x|),\; \int_{\R^N}J(x)\,dx=1.
\]
Here and throughout this paper, for convenience, we abuse the notation a little to write $J(x)=J(|x|)=J(r), \ r=|x|$, for the radially symmetric function $J(x)$.

Problem \eqref{eq1.1} can be viewed as a model to describe the spreading of an invasive species,
with population density $u(t,x)$  at time $t$ and location $x$, and population range $B_{h(t)}$  at time $t$.
The free boundary $|x|=h(t)$ represents the invading front. Roughly speaking,
$J(x-y)$ is the probability  for an individual at $x$ to move to $y$,
and $d>0$ is the dispersal rate. The biological meaning of the free boundary condition is that $h'(t)$ is proportional to the outward flux of the population across the front $r=h(t)$.

The main purpose of this paper is to obtain a more precise description of   the long-time behaviour of the free boundary $h(t)$ than  \cite{ref5}, and to answer a question left open there. The methods can also be used to considerably sharpen  results for dimension $N=1$ obtained by Du and Ni in \cite{ref3, ref2}.
\medskip

Before describing our results of this paper in detail, let us briefly recall what is known.

\subsection{Known results for dimension \texorpdfstring{$N=1$}{N=1}}
The associated one-dimensional problem, first considered by Cao, Du, Li and Li \cite{ref:free-boundary}, is given by
\begin{equation}\label{eq1.2}
\left\{\begin{aligned}
&u_t=d\int_{g(t)}^{h(t)}J(x-y)u(t,y)\,dy-du+f(u),&&t>0,\quad g(t)<x<h(t),\\
&u(t,x)=0,&&t>0,\quad x\notin(g(t),h(t)),\\
&h'(t)=\mu\int_{g(t)}^{h(t)}\int_{h(t)}^\infty J(x-y)u(t,x)\,dy\,dx,&&t>0,\\
&g'(t)=-\mu\int_{g(t)}^{h(t)}\int_{-\infty}^{g(t)}J(x-y)u(t,x)\,dy\,dx,&&t>0,\\
&g(0)=g_0,\quad h(0)=h_0,\quad u(0,x)=u_0(x),&&g_0\le x\le h_0.
\end{aligned}\right.
\end{equation}
Here $g_0<h_0$, $f$ satisfies \eqref{F}, and $J$ satisfies \eqref{J} with $N=1$. The initial function $u_0$ satisfies
\[
u_0\in C([g_0,h_0]),\quad u_0(g_0)=u_0(h_0)=0,\quad
u_0(x)>0\quad\text{for }g_0<x<h_0.
\]

They proved that \eqref{eq1.2} has a unique global solution $(u,g,h)$ and satisfies a spreading--vanishing dichotomy, namely, as $t\to\infty$, one of the following alternatives occurs,
\[
\left\{\begin{aligned}
&\textup{\bf spreading:} &&g(t)\to-\infty,\quad h(t)\to\infty,\quad
u(t,\cdot)\to1\ \text{locally uniformly in }\R,\\
&\textup{\bf vanishing:} &&g(t)\to g_\infty>-\infty,\quad h(t)\to h_\infty<\infty,\quad
\|u(t,\cdot)\|_{L^\infty([g(t),h(t)])}\to0.
\end{aligned}\right.
\]

For $N\ge1$, we introduce the first and second moment conditions
\conditionlabel{{\bf M}_1}{M1}\conditionlabel{{\bf M}_2}{M2}
\[
({\bf M}_i): \quad\quad \ \ \ \ \ \ \ \  \int_{\R^N}|x|^iJ(x)\,dx<\infty,\quad i=1,2.
\]
For $N=1$, when spreading occurs, the first moment condition determines whether the asymptotic spreading speed is finite. Du, Li and Zhou \cite{ref1} proved that
\[
\lim_{t\to\infty}\frac{h(t)}t=\lim_{t\to\infty}\frac{-g(t)}t
=\begin{cases}
c_0\in(0,\infty),&\text{if \eqref{M1} holds},\\
+\infty,&\text{if \eqref{M1} fails},
\end{cases}
\]
where $c_0$ is determined by the semi-wave problem
\begin{equation}\label{eq1.3}
\left\{\begin{aligned}
&d\int_{-\infty}^0J(x-y)\phi_0(y)\,dy-d\phi_0(x)+c_0\phi_0'(x)+f(\phi_0(x))=0,\quad x<0,\\
&\phi_0(-\infty)=1,\ \phi_0(0)=0,\ c_0=\mu\int_{-\infty}^0\int_0^\infty J(x-y)\phi_0(x)\,dy\,dx,\ \phi_0'(x)<0 \ \mbox{ for } x\le0.
\end{aligned}\right.
\end{equation}
Du, Li and Zhou \cite{ref1} proved that \eqref{eq1.3} admits a unique solution pair $(c_0,\phi_0)\in(0,\infty)\times C^1((-\infty,0])$ if and only if \eqref{M1} holds.

In one space dimension, Du and Ni \cite{ref2} obtained  estimates for $h(t)-c_0t$ when \eqref{M1} holds and $f'$ is locally Lipschitz on $[0,\infty)$. More precisely,  it was shown in \cite{ref2} that 
\[
|h(t)-c_0t|+|g(t)+c_0t|=O(1)\mbox{ as $t\to\infty$ when \eqref{M2} holds.}
\]
The condition \eqref{M2} for the above estimate is sharp, as the difference $c_0t-h(t)$ may become unbounded as $t\to\infty$ when \eqref{M2} does not hold;
it was shown in \cite{ref2} that if $J(x)$ satisfies 
\[
\mbox{$J(x)\sim |x|^{-(1+\alpha)}$ as $|x|\to\infty$,}
\]
and so \eqref{M2} holds if and only if $\alpha>2$,  then
\begin{equation}\label{gap-1}
c_0t-h(t),\ c_0t+g(t)\sim
\begin{cases}
t^{2-\alpha},&1<\alpha<2,\\
\log t,&\alpha=2.
\end{cases}
\end{equation}
For $0<\alpha\le1$, accelerated spreading occurs, and they proved that
\begin{equation}\label{accel}
h(t),\ -g(t)\sim
\begin{cases}
t^{1/\alpha},&0<\alpha<1,\\
t\log t,&\alpha=1.
\end{cases}
\end{equation}
Here and throughout this paper, 
\[
\mbox{
 $a(s)\sim b(s)$ as $s\to\infty$ means that $C_1b(s)\le a(s)\le C_2b(s)$}
 \]
  for all sufficiently large $s$, and some constants $C_1,C_2>0$.

If 
\[
\lim_{|x|\to\infty}|x|^{N+\alpha}J(x)=\lambda\quad\text{for some }\lambda>0,
\]
then 
Du and Ni \cite{ref3} have sharpened \eqref{accel} to
\begin{equation}\label{eq1.4}
\left\{\begin{aligned}
&\lim_{t\to\infty}\frac{h(t)}{t^{1/\alpha}}
=\lim_{t\to\infty}\frac{-g(t)}{t^{1/\alpha}}
=\left[\frac{2^{1-\alpha}\mu\lambda}{1-\alpha}\right]^{1/\alpha},&&0<\alpha<1,\\
&\lim_{t\to\infty}\frac{h(t)}{t\log t}
=\lim_{t\to\infty}\frac{-g(t)}{t\log t}=\mu\lambda,&&\alpha=1.
\end{aligned}\right.
\end{equation}

\subsection{Known results for dimension \texorpdfstring{$N\geq 2$}{N\textgeq 2}}\label{sec1.2}
Du and Ni \cite{ref4} proved that \eqref{eq1.1} has a unique global solution $(u,h)$ and satisfies the same spreading--vanishing dichotomy: as $t\to\infty$,
\begin{equation}\label{eq1.5}
\left\{\begin{aligned}
&\textup{\bf spreading:}\quad  h(t)\to\infty,\quad u(t,\cdot)\to1\ \text{locally uniformly in }\R^N,\\
&\textup{\bf vanishing:}\quad  h(t)\to h_\infty<\infty,\quad \|u(t,\cdot)\|_{L^\infty(B_{h(t)})}\to0.
\end{aligned}\right.
\end{equation}
When spreading occurs,
they  proved that
\begin{equation}\label{eq1.6}
\lim_{t\to\infty}\frac{h(t)}t=
\begin{cases}
c_0\in (0, +\infty)&\text{if \eqref{M1} holds},\\
+\infty&\text{if \eqref{M1} fails},
\end{cases}
\end{equation}
where the speed $c_0$ is determined by the semi-wave problem \eqref{eq1.3} with $J$ replaced by $J_*$
 given by
\begin{equation}\label{eq1.7}
J_*(x_1):=\int_{\R^{N-1}}J(x_1, y)\,dy=\int_{\R^{N-1}}J\bigl(\sqrt{x_1^2+|y|^2}\bigr)\,dy,\quad x_1\in\R.
\end{equation}
This semi-wave problem has a unique solution pair $(c_0,\phi_0)\in(0,\infty)\times C^1((-\infty,0])$ under \eqref{M1}; see
 \cite{ref4}. 
 Clearly $J_*=J$ when $N=1$.

More accurate estimates for $h(t)$ have been obtained in Du and Ni \cite{ref5} if $J(x)$ satisfies
\conditionlabel{\bf J^{N+\alpha}}{JNalpha}
\[
{\bf (J^{N+\alpha})}:\ \ \ \ \ \ \  J(x)\sim |x|^{-N-\alpha}\quad\text{as }|x|\to\infty.
\]
More precisely, it was shown in \cite{ref5} that,
under \eqref{JNalpha} with $0<\alpha\le1$, \eqref{accel} holds. 

If $J(r)=O(r^{-N-\alpha})$ as $r\to\infty$ for some $\alpha>1$ and $f\in C^2([0,\infty))$,  then they obtained the following gap estimates in the finite-speed case:
\[
\left\{\begin{aligned}
&|c_0t-h(t)|=O(t^{2-\alpha}),&&1<\alpha<2,\\
&|c_0t-h(t)|=O(\log t),&&\alpha=2,\\
&c_0t-h(t)\sim\log t,&&\alpha>2.
\end{aligned}\right.
\]
This implies in particular that the gap is of order $\log t$ for compactly supported $J(x)$.
For $N=3$ and $1<\alpha\le2$, Du and Ni \cite{ref6} further proved under \eqref{JNalpha} and the additional assumption $(f(u)/u)'<0$ for $u>0$ that
\begin{equation}\label{N=3}
c_0t-h(t)\sim
\begin{cases}
t^{2-\alpha},&1<\alpha<2,\\
\log t,&\alpha=2.
\end{cases}
\end{equation}
The proof in \cite{ref6} took advantage of the fact that the formula relating $J_*$ and $J$ becomes particularly simple when $N=3$.

\subsection{A conjecture and a question}
Du and Ni \cite[Remark~1.3(ii)]{ref5} raised the following \underline{conjecture:}
\begin{quote} \ \ \ \  {\it The estimates in \eqref{N=3} hold for every $N\ge2$ under  \eqref{JNalpha}.}
\end{quote} 

In view of the one-dimensional results of \cite{ref3}, it is natural to  ask the following \underline{question:}

\begin{quote} \ \ {\it If \eqref{JNalpha} is strengthened to 

\conditionlabel{\bf J^{N+\alpha}_\lambda}{JNalphaLambda}
\[
{\bf (J^{N+\alpha}_\lambda):} \ \ \ \ \ \  \lim_{|x|\to\infty}|x|^{N+\alpha}J(x)=\lambda\quad\text{for some }\lambda>0,
\]
can we also sharpen the corresponding results of \cite{ref5} described in \eqref{accel} to a form similar to the one-dimensional result \eqref{eq1.4}?}
\end{quote}
\medskip

In this paper, we positively answer this question as well as the  conjecture  (see Theorem \ref{tm1.1} and Theorem \ref{tm1.2} (i)). Moreover, 
in the case of finite speed spreading, we also obtain precise estimates on the gap $c_0t-h(t)$ as $t\to\infty$, in a form similar in spirit to \eqref{eq1.4} (see Theorem \ref{tm1.2} (ii)). More precise convergence results are obtained when $J(x)$ satisfies \eqref{M2} (see Theorem \ref{tm1.3}).

\subsection{Main results}
We first consider accelerated spreading and answer the above question.

\begin{theorem}\label{tm1.1}
 If \eqref{JNalphaLambda} holds with $0<\alpha\le1$ and $N\geq 2$, then any spreading solution $(u, h)$ of \eqref{eq1.1} satisfies
\begin{equation}\label{eq1.9}
\begin{cases}
\displaystyle\lim_{t\to\infty}\frac{h(t)}{t^{1/\alpha}}
=K_{\alpha,N},&0<\alpha<1,\\[6pt]
\displaystyle\lim_{t\to\infty}\frac{h(t)}{t\log t}
=K_{\alpha,N},&\alpha=1,
\end{cases}
\end{equation}
where 
\begin{equation*}
K_{\alpha,N}:=	\begin{cases}
	(\alpha\mu\lambda A_{N,\alpha})^{1/\alpha},&0<\alpha<1,\\
	\mu\lambda\omega_{N-1},&\alpha=1.
	\end{cases}
\end{equation*}
Here $\omega_k$ is the volume of the unit ball in $\R^k$ for $k\ge1$, and $\omega_0=1$; for $0<\alpha<1$,
\begin{equation}\label{eq1.10}
A_{N,\alpha}:=\frac1{s_N}\int_{B_1}\int_{B_1^c}|x-y|^{-N-\alpha}\,dy\,dx
=\frac{\pi^{(N-1)/2}\Gamma((1-\alpha)/2)}
{\alpha 2^\alpha\Gamma((N+2-\alpha)/2)}.
\end{equation}
\end{theorem}

We next consider the finite-speed case. Let $(u,h)$ solve \eqref{eq1.1} if $N\ge2$, and let $(u,g,h)$ solve \eqref{eq1.2} if $N=1$, and let  $(c_0,\phi_0)$ be the 
corresponding semi-wave solution pair given by  \eqref{eq1.3} with $J$ replaced by $J_*$.

\begin{theorem}\label{tm1.2}
Suppose spreading happens. 
\begin{enumerate}[label=\textup{(\roman*)},leftmargin=2.3em,beginpenalty=10000]
\item If $N\ge2$ and \eqref{JNalpha} holds with $1<\alpha\le2$, then, as $t\to\infty$,
\begin{equation}\label{eq1.11}
c_0t-h(t)\sim
\begin{cases}
t^{2-\alpha},&1<\alpha<2,\\
\log t,&\alpha=2.
\end{cases}
\end{equation}
\item If $N\ge1$ and \eqref{JNalphaLambda} holds with $1<\alpha\le2$, then
\begin{equation}\label{eq1.12}
\begin{cases}
\displaystyle\lim_{t\to\infty}\frac{c_0t-h(t)}{t^{2-\alpha}}=K_{\alpha,N},&1<\alpha<2,\\[6pt]
\displaystyle\lim_{t\to\infty}\frac{c_0t-h(t)}{\log t}=K_{2,N},&\alpha=2,
\end{cases}
\end{equation}
where $K_{\alpha,N}>0$ is given by \eqref{eq1.20}. For $N=1$, the same conclusions hold with $h(t)$ replaced by $-g(t)$.
\end{enumerate}
\end{theorem}

Part~\textup{(i)} here extends the estimates \eqref{N=3}  from $N=3$ to every $N\ge2$, hence answers the conjecture of \cite{ref5}.  Proposition~\ref{pr3.4} gives a kernel satisfying \eqref{JNalpha} but not \eqref{JNalphaLambda}, for which the corresponding limit in \eqref{eq1.12} does not exist.

For kernels with a finite second moment, which cover as special cases compactly supported kernels and those satisfying \eqref{JNalpha} with $\alpha>2$, we have the following more precise convergence results for spreading solutions.

\begin{theorem}\label{tm1.3}
Suppose that spreading occurs and \eqref{M2} holds. 
\begin{enumerate}[label=\textup{(\roman*)},leftmargin=2.3em,beginpenalty=10000]
\item If $N=1$, there exist $H_\infty,G_\infty\in\R$ such that
\begin{equation}\label{eq1.13}
\lim_{t\to\infty}[h(t)-c_0t]=H_\infty,\quad
\lim_{t\to\infty}[g(t)+c_0t]=G_\infty.
\end{equation}
\item If $N\ge2$, there is a uniquely determined constant $k_N>0$ such that
\begin{equation}\label{eq1.14}
\lim_{t\to\infty}\frac{c_0t-h(t)}{\log t}=k_N;
\end{equation}
if in addition $J$ is compactly supported, then there exists $H_\infty\in\R$ such that
\begin{equation}\label{eq1.15}
h(t)=c_0t-k_N\log t+H_\infty+o(1)\quad\text{as }t\to\infty.
\end{equation}
\end{enumerate}
\end{theorem}
(The formula for $k_N$ is given in \eqref{eq1.19}.)

\subsection{Two key ingredients and the 
definitions of \texorpdfstring{$k_N$ and $K_{\alpha, N}$}{k\_N and K\_\{α,N\}}} To significantly improve the existing results in \cite{ref2, ref3, ref4, ref5},  two key technical ingredients played a crucial role in this work.
We now briefly describe them, and also reveal how $k_N$ and $K_{\alpha, N}$ are defined. More details are given in Section~\ref{sec2} below.
\medskip

The first key ingredient is the following functional 
\begin{equation}\label{eq2.1}
\F_R[v]:=\frac{\mu}{s_NR^{N-1}}\int_{B_R}\int_{B_R^c}
J(x-y)v(|x|-R)\,dy\,dx,
\end{equation}
defined for all $R>0$ and $v\in L^\infty((-\infty,0])$.

To see its relevance to \eqref{eq1.1}, let us note that if $(u, h)$ solves \eqref{eq1.1} and
 $(R, v(x))=(h(t), u(t,x+R))$, then 
$h'(t)=\F_R[v]$. Moreover, if $(u, h)$ is a spreading solution, then $u(t,x)\to 1$ as $t\to\infty$ uniformly for $|x|$ in any bounded set. Therefore
$\F_{h(t)}[1]$ is an approximation of $h'(t)$. 
\medskip

To give a taste of how $\F_R[1]$ is used, we list below some properties of  $\F_R[1]$, where the constant $A_{N,\alpha}$ in \eqref{eq1.10} used to define $K_{\alpha, N}$ in Theorem \ref{tm1.1} is obtained.

\begin{proposition}\label{pr2.1}
Let $N\ge2$. The function $R\mapsto\F_R[1]$ is $C^1$ and nondecreasing on $(0,\infty)$.
\begin{enumerate}[label=\textup{(\roman*)},leftmargin=2.3em,beginpenalty=10000]
\item Under the first moment condition \eqref{M1}, 
\begin{equation}\label{eq2.2}\begin{cases}
\displaystyle\lim_{R\to\infty}\F_R[1]=\F_\infty[1] &\!\!\mathrel{:=}\displaystyle \mu\omega_{N-1}\int_0^\infty r^N J(r)\,dr\\
&= \displaystyle\mu\int_0^\infty zJ_*(z)\,dz=\mu\int_{-\infty}^0\int_0^\infty J_*(x-y)\,dy\,dx,\\[3mm]
\F_R[1]<\F_\infty[1] & \!\!\!\!\!\!\!\!\!\! \!\!\!\!\!\! \mbox{for every $R>0$.} 
\end{cases}
\end{equation}

\item If \eqref{JNalpha} holds with $1<\alpha\le2$, then 
\begin{equation}\label{eq2.3}
 \F_\infty[1]-\F_R[1]\sim R^{1-\alpha},\quad
0\le \frac{d}{dR}\F_R[1]=O(R^{-\alpha}) \mbox{ as } R\to+\infty.
\end{equation}
\item Under the second moment condition \eqref{M2},
\begin{equation}\label{eq2.4}
\F_\infty[1]-\F_R[1]=o(R^{-1}),\quad
\frac{d}{dR}\F_R[1]=o(R^{-2}) \mbox{ as } R\to+\infty.
\end{equation}
\item If \eqref{JNalphaLambda} holds with $0<\alpha\le1$, then
\begin{equation}\label{eq2.5}
\begin{cases}
\displaystyle\lim_{R\to\infty}\frac{\F_R[1]}{R^{1-\alpha}}=\mu\lambda A_{N,\alpha},&0<\alpha<1,\\[2mm]
\displaystyle\lim_{R\to\infty}\frac{\F_R[1]}{\log R}=\mu\lambda\omega_{N-1},&\alpha=1,
\end{cases} \ \ \  \mbox{where $A_{N,\alpha}$ is given by \eqref{eq1.10}.}
\end{equation}

\item If \eqref{JNalphaLambda} holds with $1<\alpha\le2$, then
\begin{equation}\label{eq2.6}
\lim_{R\to\infty}\frac{\F_\infty[1]-\F_R[1]}{R^{1-\alpha}}=\mu\lambda G_{N,\alpha}
\quad\text{with }\ G_{N,\alpha}:=\frac{\pi^{(N-1)/2}2^{1-\alpha}\Gamma((3-\alpha)/2)}
{\alpha(\alpha-1)\Gamma((N+2-\alpha)/2)}.
\end{equation}
\end{enumerate}
\end{proposition}

More generally, for $v\in L^\infty((-\infty,0])$, we define
\[
\F_\infty[v]:=\mu\int_{-\infty}^0\int_0^\infty
J_*(x-y)v(x)\,dy\,dx.
\]
Since $\F_\infty[\phi_0]=c_0$, an estimate of $\F_R[\phi_0]-c_0$ as $R\to\infty$ is important to control $h(t)-c_0t$. We have the following result.
\begin{proposition}\label{pr2.4}
Let $N\ge2$. Suppose either \eqref{JNalpha} holds with $\alpha>1$,
or \eqref{M2} holds. Then
\begin{equation}\label{eq2.30}
\F_R[\phi_0]-c_0=\F_R[1]-\F_\infty[1]+G_0R^{-1}+o(R^{-1}),
\end{equation}
where
 \begin{equation}\label{eq1.18}
G_0:=\frac{\mu(N-1)}4\int_0^\infty\!\int_0^\infty
(y-x)J_*(x+y)[\phi_0(-x)-\phi_0(-y)]\,dy\,dx\in (-\infty, 0).
\end{equation}
\end{proposition}

\medskip

 The second key ingredient is the linear operator $\mathcal L$ obtained by linearizing the semi-wave equation at the profile function $\phi_0$, given by, for every
  $v\in (C^1\cap L^\infty)((-\infty,0])$,
\begin{equation}\label{eq1.16}
\mathcal L[v](z):=d\int_{-\infty}^0J_*(z-y)v(y)\,dy-dv(z)+c_0v'(z)+f'(\phi_0(z))v(z),\quad z<0.
\end{equation}
We have the following result.
\begin{proposition}\label{le2.5}
For any $g\in (C\cap L^\infty)((-\infty, 0])$, the problem
\begin{equation}\label{eq2.38}
-\mathcal L[w](z)=g(z)\quad\text{for }z<0,\quad w(0)=0
\end{equation}
admits a unique bounded $C^1$ solution $w=(-\mathcal L)^{-1}[g]$, which satisfies
\begin{equation}\label{eq2.39}
 \|w\|_\infty+\|w'\|_\infty\le C\|g\|_\infty
\end{equation}
for some constant $C>0$ independent of $g$.
Moreover, $w\ge0$ if $g\ge0$, and $w(z)>0$ for every $z<0$ if $g>0$ on $(-\infty,0)$.
If $g(-\infty)=0$, then $w(-\infty)=w'(-\infty)=0$.
\end{proposition}

The above properties of $(-\mathcal L)^{-1}$ allow us to have good control of modifications of the semi-wave profile $\phi_0$ used to construct upper and lower solutions, which eventually leads to the desired sharp estimates of $c_0t-h(t)$ for large $t$.
 
 Let $v_*$ and $v_0$ be the bounded $C^1$ solutions of
\begin{equation}\label{eq1.17}
\left\{\begin{aligned}
&\mathcal L[v_*]=\phi_0',\quad v_*(0)=0,\\
&\mathcal L[v_0](z)=-\frac{d(N-1)}2\int_{-\infty}^0(y-z)J_*(z-y)\phi_0(y)\,dy,\quad v_0(0)=0.
\end{aligned}\right.
\end{equation}
 When $N=1$, we set $v_0\equiv0$ and $G_0=k_1=0$. We are now able to give the formulas for $k_N$ and $K_{\alpha,N}$, i.e.,
\begin{equation}\label{eq1.19}
 k_N:=-\frac{\F_\infty[v_0]+G_0}{c_0D_0} \ \mbox{ with } D_0:=1+\F_\infty[v_*].
\end{equation}
\begin{equation}\label{eq1.20}
K_{\alpha,N}:=
\begin{cases}
\displaystyle
\frac{\mu\lambda\,2^{1-\alpha}\pi^{(N-1)/2}\Gamma((3-\alpha)/2)}
{\alpha(\alpha-1)(2-\alpha)c_0^{\alpha-1}D_0\,\Gamma((N+2-\alpha)/2)},&1<\alpha<2,\\[10pt]
\displaystyle k_N+\frac{\mu\lambda s_N}{8c_0D_0},&\alpha=2.
\end{cases}
\end{equation}

\subsection{A trapping argument for convergence results}
Apart from the above two new ingredients, we would also like to point out another important technical trick which we call a ``trapping argument''  (see Section 5.1). More precisely,  
in the finite-speed case, we construct upper and lower solutions by perturbing $\phi_0$
to obtain sharp estimates for $u$ and $h(t)$, but to prove the convergence results in Theorem~\ref{tm1.3}, we combine these estimates
with a ``trapping argument'' (see Lemma \ref{le5.1}) to obtain the desired convergence result, which avoids the compactness argument used in earlier works with local diffusion problems (see, for example, Section 4 of \cite{ref:local-radial}); this is crucial here
because such compactness is lost for the nonlocal diffusion problem \eqref{eq1.1}. Moreover, even for the local diffusion problem, this trapping argument can be adapted to greatly simplify the known proofs in the literature,  since the rather involved arguments to identify the limiting problem (along some time sequence) as the semi-wave solution pair (see Section 4.1 of \cite{ref:local-radial}, for example) are no longer required for the desired convergence conclusion.

\subsection{Related works on sharp propagation rates}

Sharp propagation rates have been the focus of a considerable number of works. Here, we only point the interested reader to  a small sample of such works on  several related problems.

In  \cite{ref:local-1d,ref:local-radial}, one may find sharp propagation estimates for the corresponding free boundary problems with local diffusion.

The corresponding local diffusion Cauchy problem is  the classical Fisher--KPP equation \cite{ref:kpp,ref:fisher}:
\[
\mbox{ $u_t=\Delta u+f(u)$ for $t>0$,  $x\in \R^N$,\ \ $u(0, x)=u_0(x)$ in $\R^N$,}
\]
 where $f$ satisfies \eqref{F} and  $u_0\geq 0$ is a nontrivial compactly supported function. To describe the propagation dynamics, one examines the large time behaviour of the level set
\[
E_\theta(t):=\{x\in\R^N:u(t,x)=\theta\}\quad \mbox{with }\ \theta\in(0,1),\ t>0.
\]
Aronson and Weinberger \cite{ref:aronson-weinberger} proved that
\[
\lim_{t\to\infty}\frac{\sup_{x\in E_\theta(t)}|x|}{t}
=c_*:=2\sqrt{f'(0)}.
\]
Suppose in addition that $f\in C^2([0,1])$ and $u_0\leq 1$ is smooth; for $N=1$, Bramson \cite{ref:bramson} proved that
\[
\sup E_\theta(t)=c_*t-\frac{3}{c_*}\log t+C_{\theta, u_0}+o(1)\quad\text{as }t\to\infty,
\]
where $C_{\theta, u_0}$ is a constant. For a PDE proof of the logarithmic correction, see Hamel, Nolen, Roquejoffre and Ryzhik \cite{ref:hnrr}. For $N\ge2$ with radial initial function $u_0$, G\"artner \cite{ref:gartner} and Ducrot \cite{ref:ducrot} obtained
\[
\sup_{x\in E_\theta(t)}|x|=c_*t-\frac{N+2}{c_*}\log t+O(1).
\]
If $f$ is also concave on $[0,1]$, Roquejoffre, Rossi and Roussier-Michon \cite{ref:local-cauchy} showed that the $O(1)$ term can be replaced by $C_{\theta, u_0}+o(1)$ for some constant $C_{\theta, u_0}$.

For the nonlocal Cauchy problem
\[
u_t=d\int_{\R^N}J(x-y)u(t,y)\,dy-du+f(u),\quad t>0,\quad x\in\R^N,
\]
with $f$ and $J$ satisfying \eqref{F} and \eqref{J}, respectively, and with nontrivial compactly supported initial function $u_0\geq 0$, it is well known that, when $N=1$, the level set $E_\theta(t)$ has a finite spreading speed if and only if $J$ satisfies the thin-tail condition \cite{ref:weinberger,ref:yagisita}
\conditionlabel{\bf J_{\rm thin}}{Je}
\[
{\bf (J_{\rm thin})}:\quad \int_\R J(x)e^{\lambda x}\,dx<\infty\quad\text{for some }\lambda>0.
\]
When \eqref{Je} holds, this speed is the minimal travelling-wave speed \cite{ref:yagisita}. Otherwise, $\sup E_\theta(t)/t\to\infty$ and $\inf E_\theta(t)/t\to-\infty$ as $t\to\infty$ \cite{ref2,ref:garnier}. Note that when spreading occurs, the free boundary problem has a finite speed under the first moment condition \eqref{M1}, which is less restrictive than \eqref{Je}; see \cite{ref1}.

For $N\ge1$, assuming further that $J(x)$ and $u_0(x)$ are both smooth and compactly supported, $u_0(x)\in [0, 1]$ is radial, and $f(s)\ge f'(0)s-Cs^2$ for some $C>0$ and all sufficiently small $s>0$, very recently Roquejoffre and Zhang \cite{ref:nonlocal-cauchy} proved that
\[
\sup_{x\in E_{1/2}(t)}|x|=c_Jt-\frac{N+2}{2\lambda_J}\log t+C_0+o(1)
\]
for some constant $C_0$ depending on $u_0$, where
\[
c_J:=\min_{\lambda>0}\frac{d\left(\int_{\R^N}J(y)e^{\lambda y_1}\,dy-1\right)+f'(0)}{\lambda},
\]
and $\lambda_J>0$ is the minimizer achieving $c_J$. 

\subsection{Organization of the paper}
The rest of the paper is organized as follows.
Section~\ref{sec2} gives the key estimates needed in the later
comparison arguments. Section~\ref{sec3} proves
Theorem~\ref{tm1.2} and \eqref{eq1.14}, and
Section~\ref{sec4} gives the proof of Theorem~\ref{tm1.1}.
In Section~\ref{sec5} we complete the proof of Theorem~\ref{tm1.3}.

\section{Some key estimates}\label{sec2}
Unless otherwise stated, we assume $N\ge2$ in this section.

\subsection{\texorpdfstring{Estimates for $\F_R[1]$}{Estimates for FR[1]}}
We prove Proposition \ref{pr2.1} here.
\medskip

{\bf Proof of Proposition \ref{pr2.1}:}
Write $e_1=(1,0,\ldots,0)$ and $D_N(a)=|B_1\setminus(B_1-ae_1)|$ for $a\ge0$. By the definition of $\F_R[1]$ and  the symmetry of $J(x)$, we have
\begin{align*}
\F_R[1]&=\frac{\mu}{s_NR^{N-1}}\int_{B_R}\int_{B_R^c}J(x-y)\,dy\,dx=\frac{\mu}{s_NR^{N-1}}\int_{B_R}\int_{\R^N\setminus (B_R+x)}J(z)\,dz\,dx\\
&=\frac{\mu}{s_NR^{N-1}}\int_{B_R}\int_{\R^N}J(z)[1-{\bf 1}_{(B_R+x)}(z)]\,dz\,dx=\frac{\mu}{s_NR^{N-1}}\int_{\R^N}\int_{B_R}J(z)[1-{\bf 1}_{(B_R+x)}(z)]\,dx\,dz\\
&=\frac{\mu}{s_NR^{N-1}}\int_{\R^N}\int_{B_R}J(z)[1-{\bf 1}_{(B_R+z)}(x)]\,dx\,dz=\frac{\mu}{s_NR^{N-1}}\int_{\R^N}J(z)|B_R\setminus(B_R+z)|\,dz.
\end{align*}
Therefore
\begin{equation}\label{eq2.7}
\F_R[1]=\frac{\mu}{s_NR^{N-1}}\int_{\R^N}J(z)|B_R\setminus(B_R+z)|\,dz
=\mu R\int_0^\infty J(r)r^{N-1}D_N(r/R)\,dr.
\end{equation}

A direct calculation gives
\begin{equation}\label{eq2.8}
D_N(a)=\begin{cases}
2\omega_{N-1}\displaystyle\int_0^{a/2}(1-s^2)^{(N-1)/2}\,ds,&0\le a\le2,\\[4pt]
\omega_N,&a\ge2.
\end{cases}
\end{equation}
The function $D_N$ belongs to $C^1([0,\infty))$, with
\[
D_N'(a)=\begin{cases}
\omega_{N-1}(1-a^2/4)^{(N-1)/2},&0\le a\le2,\\
0,&a>2.
\end{cases}
\]
Thus $D_N$ is concave and satisfies
\begin{equation}\label{eq2.9}
0\le D_N(a)\le\min\{\omega_{N-1}a,\omega_N\},\quad
\lim_{a\downarrow0}\frac{D_N(a)}a=\omega_{N-1}.
\end{equation}
Then $0\le D_N(a)-aD_N'(a)\le\omega_N$ for $a\ge0$
allows differentiation under the integral in \eqref{eq2.7}, giving
\begin{equation}\label{eq2.10}
\frac{d}{dR}\F_R[1]=\mu\int_0^\infty J(r)r^{N-1}
\bigl[D_N(r/R)-(r/R)D_N'(r/R)\bigr]\,dr\ge0.
\end{equation}
Thus $\F_R[1]$ is $C^1$ and nondecreasing.\medskip

{\bf (i)} By \eqref{eq2.9},
\[
0\le RD_N(r/R)\le\omega_{N-1}r,\quad
\lim_{R\to\infty}RD_N(r/R)=\omega_{N-1}r.
\]
By \eqref{M1} and the dominated convergence theorem,
we obtain from \eqref{eq2.7} that
\[
\lim_{R\to\infty}\F_R[1]=\mu\omega_{N-1}\int_0^\infty r^NJ(r)\,dr.
\]
On the other hand, by the evenness of $J_*$,
\[
\begin{aligned}
\F_\infty[1]
=\mu\int_{-\infty}^0\int_0^\infty J_*(x-y)\,dy\,dx=\mu\int_0^\infty\int_x^\infty J_*(z)\,dz\,dx
=\mu\int_0^\infty zJ_*(z)\,dz.
\end{aligned}
\]
Setting $r=\sqrt{z^2+|y|^2}$ and changing the order of integration,
we obtain from \eqref{eq1.7} that
\begin{align*}
\int_0^\infty zJ_*(z)\,dz&=\int_{\R^{N-1}}\int_0^\infty zJ\bigl(\sqrt{z^2+|y|^2}\bigr)\,dz\,dy=\int_{\R^{N-1}}\int_{|y|}^\infty rJ(r)\,dr\,dy\\
&=\int_0^\infty rJ(r)\int_{|y|<r}dy\,dr=\omega_{N-1}\int_0^\infty r^NJ(r)\,dr.
\end{align*}
This proves the first line of \eqref{eq2.2}.

Subtracting \eqref{eq2.7} from \eqref{eq2.2} gives
\begin{equation}\label{eq2.11}
\F_\infty[1]-\F_R[1]=\mu R\int_0^\infty J(r)r^{N-1}
\bigl[\omega_{N-1}r/R-D_N(r/R)\bigr]\,dr.
\end{equation}
For $a>0$, we have
\[
0<\omega_{N-1}-D_N'(a)\le C\min\{a^2,1\}.
\]
Hence
\[
0<\omega_{N-1}a-D_N(a)
=\int_0^a\bigl[\omega_{N-1}-D_N'(s)\bigr]\,ds
\le C\min\{a^3,a\}.
\]
Since $J(0)>0$, \eqref{eq2.11} gives $\F_R[1]<\F_\infty[1]$.\medskip

{\bf (ii)} By \eqref{J} and \eqref{JNalpha}, there exist $C,r_0>0$ such that
\[
J(r)\le Cr^{-N-\alpha}\quad\text{for }r>0,\quad
J(r)\ge C^{-1}r^{-N-\alpha}\quad\text{for }r\ge r_0.
\]
Setting $r=Ra$ in \eqref{eq2.11} and \eqref{eq2.10}, we obtain
\[
\begin{aligned}
&R^{\alpha-1}\bigl(\F_\infty[1]-\F_R[1]\bigr)+R^\alpha \frac{d}{dR}\F_R[1]\\
=\;&\mu\int_0^\infty R^{N+\alpha}J(Ra)a^{N-1}
\Big\{\big[\omega_{N-1}a-D_N(a)\big]+\big[D_N(a)-aD_N'(a)\big]\Big\}\,da\\
=\;&\mu\int_0^\infty R^{N+\alpha}J(Ra)a^N
\bigl[\omega_{N-1}-D_N'(a)\bigr]\,da
\le C\int_0^\infty a^{-\alpha}\bigl[\omega_{N-1}-D_N'(a)\bigr]\,da\\
\le\;&C\left(\int_0^1a^{2-\alpha}\,da+\int_1^\infty a^{-\alpha}\,da\right)<\infty.
\end{aligned}
\]
For $R\ge r_0$ and $1\le a\le2$, we have $Ra\ge r_0$. Hence
\[
\begin{aligned}
R^{\alpha-1}\bigl(\F_\infty[1]-\F_R[1]\bigr)
&\ge\mu\int_1^2R^{N+\alpha}J(Ra)a^{N-1}
\bigl[\omega_{N-1}a-D_N(a)\bigr]\,da\\
&\ge C^{-1}\int_1^2a^{-1-\alpha}
\bigl[\omega_{N-1}a-D_N(a)\bigr]\,da>0.
\end{aligned}
\]
Thus \eqref{eq2.3} holds.\medskip

{\bf (iii)} By \eqref{eq2.11} and
\eqref{eq2.10}, we have
\[
0\le R\bigl(\F_\infty[1]-\F_R[1]\bigr)+R^2\frac{d}{dR}\F_R[1]
=\mu\int_0^\infty r^NJ(r)R\bigl[\omega_{N-1}-D_N'(r/R)\bigr]\,dr.
\]
By the estimate in (i), we have
\[
0\le R\bigl[\omega_{N-1}-D_N'(r/R)\bigr]\le Cr,\quad
\lim_{R\to\infty}R\bigl[\omega_{N-1}-D_N'(r/R)\bigr]=0.
\]
By \eqref{M2} and the dominated convergence theorem,
we obtain \eqref{eq2.4}.\medskip

{\bf (iv)} Suppose first that $0<\alpha<1$.
By \eqref{JNalphaLambda} and \eqref{eq2.9}, we have
\[
R^{N+\alpha}J(Ra)a^{N-1}D_N(a)
\le Ca^{-1-\alpha}D_N(a)
\le C\begin{cases}a^{-\alpha},&0<a\le1,\\a^{-1-\alpha},&a>1.\end{cases}
\]
Setting $r=Ra$ in \eqref{eq2.7} and applying the dominated convergence theorem, we obtain
\[
\lim_{R\to\infty}\frac{\F_R[1]}{R^{1-\alpha}}
=\mu\lambda\int_0^\infty a^{-1-\alpha}D_N(a)\,da.
\]
Using the change of variables in \eqref{eq2.7}, integrating by parts and then setting $t=a^2/4$, we obtain
\begin{align*}
\frac1{s_N}\int_{B_1}\int_{B_1^c}|x-y|^{-N-\alpha}\,dy\,dx
&=\int_0^\infty a^{-1-\alpha}D_N(a)\,da
=\frac1\alpha\int_0^2a^{-\alpha}D_N'(a)\,da\\
&=\frac{\omega_{N-1}}\alpha\int_0^2a^{-\alpha}(1-a^2/4)^{(N-1)/2}\,da
=\frac{\omega_{N-1}}{\alpha 2^\alpha}
B\left(\frac{1-\alpha}2,\frac{N+1}2\right)\\
&=\frac{\pi^{(N-1)/2}\Gamma((1-\alpha)/2)}
{\alpha 2^\alpha\Gamma((N+2-\alpha)/2)}=A_{N,\alpha}.
\end{align*}
Here $B(p,q)=\Gamma(p)\Gamma(q)/\Gamma(p+q)$ and $\omega_{N-1}=\pi^{(N-1)/2}/\Gamma((N+1)/2)$.

For $\alpha=1$, we use $0\le\omega_{N-1}a-D_N(a)\le Ca^3$ for $0\le a\le1$, as proved in (i), and $D_N(a)\le\omega_N$ for $a\ge1$.
By \eqref{eq2.7} and \eqref{JNalphaLambda}, we have
\[
\begin{aligned}
\left|\F_R[1]-\mu\omega_{N-1}\int_0^R r^NJ(r)\,dr\right|
&\le\frac{C}{R^2}\int_0^R r^{N+2}J(r)\,dr
+CR\int_R^\infty r^{N-1}J(r)\,dr\\
&\le\frac{C}{R^2}\int_0^R r\,dr+CR\int_R^\infty r^{-2}\,dr\le C.
\end{aligned}
\]
Since $r^{N+1}J(r)\to\lambda$ as $r\to\infty$, we have
$(\log R)^{-1}\int_0^R r^NJ(r)\,dr\to\lambda$ as $R\to\infty$.
This proves \eqref{eq2.5}.\medskip

{\bf (v)} By \eqref{JNalphaLambda} and (i), for $a>0$,
\[
R^{N+\alpha}J(Ra)a^{N-1}[\omega_{N-1}a-D_N(a)]
\le Ca^{-1-\alpha}\min\{a^3,a\}
\le C\begin{cases}a^{2-\alpha},&0<a\le1,\\a^{-\alpha},&a>1.\end{cases}
\]
Setting $r=Ra$ in \eqref{eq2.11} and applying the dominated convergence theorem, we obtain
\[
\lim_{R\to\infty}R^{\alpha-1}(\F_\infty[1]-\F_R[1])
=\mu\lambda\int_0^\infty a^{-1-\alpha}[\omega_{N-1}a-D_N(a)]\,da.
\]
For $0<a<2$, \eqref{eq2.8} gives
\[
-D_N''(a)=\frac{\omega_{N-1}(N-1)a}{4}(1-a^2/4)^{(N-3)/2}.
\]
Moreover, $D_N''\in L^1(1,2)$ and $D_N''=0$ on $(2,\infty)$.
Since $D_N(a)\ge aD_N'(a)$, the estimates in (i) give
\[
0\le\frac{\omega_{N-1}a-D_N(a)}{a^\alpha}
\le\frac{\omega_{N-1}-D_N'(a)}{a^{\alpha-1}}
\le C\min\{a^{3-\alpha},a^{1-\alpha}\} \quad \mbox{for } 1<\alpha\le2.
\]
Integrating by parts  and setting $t=a^2/4$, we obtain
\begin{align*}
&\int_0^\infty a^{-1-\alpha}\bigl[\omega_{N-1}a-D_N(a)\bigr]\,da
=\frac1\alpha\int_0^\infty a^{-\alpha}
\bigl[\omega_{N-1}-D_N'(a)\bigr]\,da\\
=\;&-\frac1{\alpha(\alpha-1)}\int_0^2a^{1-\alpha}D_N''(a)\,da
=\frac{(N-1)\omega_{N-1}}{4\alpha(\alpha-1)}
\int_0^2a^{2-\alpha}(1-a^2/4)^{(N-3)/2}\,da\\
=\;&\frac{(N-1)\omega_{N-1}}{2^\alpha\alpha(\alpha-1)}
B\left(\frac{3-\alpha}2,\frac{N-1}2\right)
=\frac{\pi^{(N-1)/2}2^{1-\alpha}\Gamma((3-\alpha)/2)}
{\alpha(\alpha-1)\Gamma((N+2-\alpha)/2)}=G_{N,\alpha}.
\end{align*}
This proves \eqref{eq2.6}.
\qed

\subsection{\texorpdfstring{Some estimates involving $\F_R$ and $A_R$}{Some estimates involving FR and AR}}
For the rest of this section assume the first moment condition \eqref{M1}.
For $e_1=(1,0,\ldots,0)$, set
\begin{equation}\label{eq2.12}
\widetilde J(r,\rho)=\int_{|y|=\rho}J(|re_1-y|)\,dS_y,
\quad r\ge0,\quad\rho>0.
\end{equation}
For $R>0$ and $v\in L^\infty((-\infty,0])$,
set $v(s)=0$ for $s>0$ and define
\begin{equation}\label{eq2.13}
\begin{aligned}
&A_R[v](s)=\int_{B_R}J((R+s)e_1-y)v(|y|-R)\,dy,\quad -R\le s\le0,\\
&A_*[v](s)=\int_{-\infty}^0J_*(s-\xi)v(\xi)\,d\xi,\quad s\le0.
\end{aligned}
\end{equation}
For the semi-wave profile $\phi_0$, the difference
$d(A_R[\phi_0]-A_*[\phi_0])$ measures the change in nonlocal diffusion
caused by replacing a planar boundary with a spherical boundary.
We estimate this difference to correct the semi-wave when constructing
radial upper and lower solutions.
Using radial coordinates, we obtain
\begin{equation}\label{eq2.14}
\begin{aligned}
&A_R[v](s)=\int_{-R}^0\widetilde J(R+s,R+\xi)v(\xi)\,d\xi,\\
&\F_R[v]=\mu\int_{-R}^0\left(1+\frac zR\right)^{N-1}v(z)
\int_0^\infty\widetilde J(R+z,R+\xi)\,d\xi\,dz.
\end{aligned}
\end{equation}

\Needspace{8\baselineskip}
\begin{lemma}\label{le2.2}
Let $N\ge1$. For $v\in L^\infty((-\infty,0])$,
\begin{equation}\label{eq2.15}
\lim_{R\to\infty}\F_R[v]=\F_\infty[v].
\end{equation}

If, in addition, $v\in C((-\infty,0])$, $v(0)=0$ and $v(-\infty)$ exists, then
\begin{equation}\label{eq2.16}
\lim_{R\to\infty}\sup_{-R\le s\le0}|A_R[v](s)-A_*[v](s)|=0.
\end{equation}
\end{lemma}
\begin{proof}
For $N=1$, we take $e_1=1$ and $z_1=z$ for $z\in\R$.
By \eqref{eq2.1}, we have
\begin{equation}\label{eq2.17}
\F_R[v]=\mu\int_0^R(1-\xi/R)^{N-1}v(-\xi)
\int_{B_R^c}J((R-\xi)e_1-y)\,dy\,d\xi.
\end{equation}
For fixed $\xi\ge0$, set $z=y-(R-\xi)e_1$.
Since $|z+(R-\xi)e_1|^2-R^2=2R(z_1-\xi)+|z-\xi e_1|^2$,
\[
\mathbf1_{\{|z+(R-\xi)e_1|\ge R\}}\longrightarrow\mathbf1_{\{z_1>\xi\}}
\quad\text{for a.e. }z\in\R^N \quad\text{as }R\to\infty.
\]
It follows from the dominated convergence theorem that, as $R\to\infty$,
\begin{equation}\label{eq2.18}
\int_{B_R^c}J((R-\xi)e_1-y)\,dy
=\int_{\{|z+(R-\xi)e_1|\ge R\}}J(z)\,dz
\longrightarrow\int_{\{z_1>\xi\}}J(z)\,dz
=\int_\xi^\infty J_*(y)\,dy.
\end{equation}
For $0\le\xi\le R$, we have
$\int_{B_R^c}J((R-\xi)e_1-y)\,dy\le\int_{|z|\ge\xi}J(z)\,dz$, and
\[
\int_0^\infty\int_{|z|\ge\xi}J(z)\,dz\,d\xi
=\int_{\R^N}|z|J(z)\,dz<\infty.
\]
Extend the integrand in \eqref{eq2.17} by zero for $\xi>R$.
Since $|v(-\xi)|\le\|v\|_\infty$ for a.e. $\xi>0$, it follows from \eqref{eq2.18}
and the dominated convergence theorem that
\[
\lim_{R\to\infty}\F_R[v]
=\mu\int_0^\infty v(-\xi)\int_\xi^\infty J_*(y)\,dy\,d\xi
=\F_\infty[v].
\]

\Needspace{8\baselineskip}
Suppose now that $v\in C((-\infty,0])$, $v(0)=0$, and $v(-\infty)$ exists.
Then $v$ is uniformly continuous on $\R$. Put $r=R+s$. By \eqref{eq1.7} and \eqref{eq2.13}, with $y=re_1+z$ and $\xi=s+z_1$, we have
\begin{equation}\label{eq2.19}
A_R[v](s)-A_*[v](s)=\int_{\R^N}J(z)
[v(|re_1+z|-R)-v(s+z_1)]\,dz.
\end{equation}
\Needspace{10\baselineskip}
Fix $\ell>0$. If $r\ge R/2$, $|z|\le\ell$, and $R>4\ell$, then
\begin{equation}\label{eq2.20}
0\le |re_1+z|-r-z_1
=\frac{|z|^2-z_1^2}{|re_1+z|+r+z_1}\le\frac{C|z|^2}{R}.
\end{equation}
For $N=1$, $|r+z|=r+z$ in this range. It follows that
\[
\begin{aligned}
\sup_{-R/2\le s\le0}|A_R[v](s)-A_*[v](s)|
&\le\sup_{\substack{x,y\in\R\\|x-y|\le C\ell^2/R}}|v(x)-v(y)|
+2\|v\|_\infty\int_{|z|>\ell}J(z)\,dz.
\end{aligned}
\]
For $0\le r<R/2$ and $|z|\le R/4$, we have
$\max\{|re_1+z|-R,s+z_1\}\le-R/4$. Hence \eqref{eq2.19} gives
\begin{equation}\label{eq2.21}
\sup_{-R\le s<-R/2}|A_R[v](s)-A_*[v](s)|
\le2\sup_{y\le-R/4}|v(y)-v(-\infty)|
+2\|v\|_\infty\int_{|z|>R/4}J(z)\,dz.
\end{equation}
Estimate \eqref{eq2.21} holds for any value of $v(0)$
and any nonnegative radial kernel with $\int_{\R^N}J(z)\,dz\le1$.
By the uniform continuity of $v$, letting $R\to\infty$ and then
$\ell\to\infty$ gives \eqref{eq2.16}.
\end{proof}

\Needspace{4\baselineskip}
For compactly supported $J$, we have the following estimates.
\begin{lemma}\label{le2.3}
Let $J\in C_c(\R^N)$ be nonnegative and radially symmetric,
and choose $L_J>0$ such that
$J(|x|)=0$ for $|x|>L_J$. There exists $C=C(N,\mu,J,L_J)>0$ such that, for $R>4L_J$
and $v\in L^\infty((-\infty,0])$,
\begin{equation}\label{eq2.22}
\left|\F_R[v]-\F_\infty[v]-\frac{G[v]}R\right|
\le CR^{-2}\|v\|_\infty,
\end{equation}
where
\begin{equation}\label{eq2.23}
G[v]=\frac{\mu(N-1)}2\int_{-L_J}^0\int_0^{L_J}(z+\xi)J_*(z-\xi)v(z)\,d\xi\,dz.
\end{equation}
In particular, $G[1]=0$ and $G[\phi_0]=G_0$, with $G_0$ as in \eqref{eq1.18}. 
Moreover, for $-R/2\le s\le0$,
\begin{equation}\label{eq2.24}
\left|A_R[v](s)-A_*[v](s)
-\frac{N-1}{2(R+s)}\int_\R yJ_*(y)v(s+y)\,dy\right|
\le CR^{-2}\|v\|_\infty.
\end{equation}
For each $S>0$, there exists $C_S=C_S(N,L_J)>0$ such that,
for $R>2\max\{S,L_J\}$ and $|z|,|\xi|\le S$,
\begin{equation}\label{eq2.25}
\left|\widetilde J(R+z,R+\xi)-J_*(z-\xi)
 \left(1+\frac{(N-1)(\xi-z)}{2R}\right)\right|
\le C_SR^{-2}J_*(z-\xi).
\end{equation}
\end{lemma}
\begin{proof}
For $r,\rho>0$ and $y\in\partial B_\rho$, let $\theta$ denote the angle
between $y$ and $e_1$. Then
\[
\widetilde J(r,\rho)=S_{N-1}\rho^{N-1}
\int_0^\pi
J\!\left(\sqrt{(r-\rho)^2+4r\rho\sin^2(\theta/2)}\right)
\sin^{N-2}\theta\,d\theta.
\]
Setting $t=2\sqrt{r\rho}\sin(\theta/2)$, we have
\[
\rho^{N-1}\sin^{N-2}\theta\,d\theta
=\left(\frac\rho r\right)^{(N-1)/2}t^{N-2}\cos^{N-3}(\theta/2)\,dt
=\left(\frac\rho r\right)^{(N-1)/2}t^{N-2}
\left(1-\frac{t^2}{4r\rho}\right)^{(N-3)/2}\,dt.
\]
Hence
\begin{equation}\label{eq2.26}
\widetilde J(r,\rho)=\left(\frac\rho r\right)^{(N-1)/2}S_{N-1}
\int_0^{2\sqrt{r\rho}}t^{N-2}J\!\left(\sqrt{(r-\rho)^2+t^2}\right)
\left(1-\frac{t^2}{4r\rho}\right)^{(N-3)/2}\,dt,
\end{equation}
where $S_{N-1}=|\mathbb S^{N-2}|$.
\Needspace{13\baselineskip}
Put $r=R+z$ and $\rho=R+\xi$. For $R>2\max\{S,L_J\}$,
$|z|,|\xi|\le S$ and $0\le t\le L_J$, we have $r,\rho>R/2$ and
$0\le t^2/(4r\rho)\le L_J^2/R^2<1/4$.
Taylor's formula gives, uniformly in $z,\xi,t$,
\begin{equation}\label{eq2.27}
\left|\left(\frac\rho r\right)^{(N-1)/2}
\left(1-\frac{t^2}{4r\rho}\right)^{(N-3)/2}
-1-\frac{(N-1)(\xi-z)}{2R}\right|\le C_SR^{-2}.
\end{equation}
Since $J(|x|)=0$ for $|x|>L_J$ and
\[
J_*(z-\xi)=S_{N-1}\int_0^{L_J}t^{N-2}
J\!\left(\sqrt{(z-\xi)^2+t^2}\right)\,dt,
\]
\eqref{eq2.25} follows from
\eqref{eq2.26} and \eqref{eq2.27}.

For $R>4L_J$ and $-R/2\le s\le0$, put $r=R+s$.
Since $r\ge R/2>2L_J$, we can apply \eqref{eq2.25}
with $S=L_J$ and $r$ in place of $R$ to $\widetilde J(r,r+y)$
for $|y|\le L_J$.
Moreover, $\widetilde J(r,\rho)=J_*(r-\rho)=0$ for $|r-\rho|>L_J$.
Setting $\xi=s+y$ in the first identity of \eqref{eq2.14}
and using \eqref{eq2.13}, we obtain
\[
\begin{aligned}
&\left|A_R[v](s)-A_*[v](s)
-\frac{N-1}{2r}\int_\R yJ_*(y)v(s+y)\,dy\right|\\
=\;&\left|\int_{-L_J}^{L_J}\left[\widetilde J(r,r+y)
-\left(1+\frac{(N-1)y}{2r}\right)J_*(y)\right]v(s+y)\,dy\right|\\
\le\;&Cr^{-2}\|v\|_\infty\int_{-L_J}^{L_J}J_*(y)\,dy
\le CR^{-2}\|v\|_\infty,
\end{aligned}
\]
which proves \eqref{eq2.24}.

For $R>4L_J$, \eqref{eq2.25} gives, uniformly for $-L_J\le z\le0\le\xi\le L_J$,
\begin{align*}
\left(1+\frac zR\right)^{N-1}\widetilde J(R+z,R+\xi)
&=\left[1+\frac{(N-1)z}{R}+\frac{(N-1)(\xi-z)}{2R}+O(R^{-2})\right]J_*(z-\xi)\\
&=\left[1+\frac{(N-1)(z+\xi)}{2R}+O(R^{-2})\right]J_*(z-\xi).
\end{align*}
Since $\widetilde J(R+z,R+\xi)=J_*(z-\xi)=0$ for $\xi-z>L_J$, it follows from
\eqref{eq2.14} and \eqref{eq2.23} that
\[
\begin{aligned}
\left|\F_R[v]-\F_\infty[v]-\frac{G[v]}R\right|
&\le CR^{-2}\|v\|_\infty
\int_{-L_J}^0\int_0^{L_J}J_*(z-\xi)\,d\xi\,dz\\
&=CR^{-2}\|v\|_\infty\int_0^\infty sJ_*(s)\,ds
\le CR^{-2}\|v\|_\infty.
\end{aligned}
\]
This proves \eqref{eq2.22}.
Finally, setting $z=-x$ in \eqref{eq2.23}
and exchanging $x,\xi$ gives
\[
G[v]=\frac{\mu(N-1)}4\int_0^{L_J}\int_0^{L_J}
(\xi-x)J_*(x+\xi)[v(-x)-v(-\xi)]\,d\xi\,dx.
\]
Thus $G[1]=0$ and $G[\phi_0]=G_0$.
\end{proof}

\subsection{The semi-wave and the linearized problem}
Let $\phi_0$ denote the semi-wave in \eqref{eq1.3} with $J$ replaced by $J_*$,
and set $\phi_0(s)=0$ for $s>0$. It follows from the semi-wave equation that
$\phi_0$ is Lipschitz on $\R$.

If $\int_0^\infty z^\eta J_*(z)\,dz<\infty$ for some $\eta>1$,
then by Du and Ni~\cite{ref2} we have
\begin{equation}\label{eq2.28}
0\le1-\phi_0(-\xi)\le C(1+\xi)^{-\eta}\quad\text{for }\xi\ge0.
\end{equation}

\begin{proposition}\label{pr:sec2-flux}
Suppose either \eqref{JNalpha} holds with $\alpha>1$,
or \eqref{M2} holds.
\begin{enumerate}[label=\textup{(\roman*)},leftmargin=2.3em,beginpenalty=10000]
\item We have
\begin{equation}\label{eq2.29}
\lim_{R\to\infty}R\sup_{-R\le s\le0}
\left|A_R[\phi_0](s)-A_*[\phi_0](s)
-\frac{N-1}{2R}\int_\R yJ_*(y)\phi_0(s+y)\,dy\right|=0.
\end{equation}
\item The integral $G_0$ in \eqref{eq1.18} is finite and strictly negative. Moreover,
\begin{equation}\label{eq:sec2-flux}
\F_R[\phi_0]=c_0+\F_R[1]-\F_\infty[1]+\frac{G_0}R+o(R^{-1}).
\end{equation}
\end{enumerate}
\end{proposition}
\begin{proof}
If \eqref{JNalpha} holds, fix $\eta\in(1,\alpha)$.
Under \eqref{M2} we may take any $\eta\in(1,2]$.
In either case, \eqref{eq2.28} holds since
\[
\int_0^\infty z^\eta J_*(z)\,dz
\le\int_{\R^N}|x|^\eta J(x)\,dx<\infty.
\]

\smallskip
\noindent{\bf Step 1.} \textit{Estimates for $J_\ell$.}
For $\ell\ge1$, define $J_\ell$ by
\begin{equation}\label{eq2.31}
J_\ell(|x|)=
\begin{cases}
J(|x|),& |x|\le\ell,\\
(2-|x|/\ell)J(|x|),& \ell<|x|<2\ell,\\
0,& |x|\ge2\ell,
\end{cases}
\quad \widehat J_\ell=J-J_\ell.
\end{equation}
Then $J_\ell\in C_c(\R^N)$, $0\le J_\ell\le J$ and
$J_\ell\uparrow J$ as $\ell\to\infty$.
Let $A_{R,\ell},A_{*,\ell},\F_{R,\ell},\F_{\infty,\ell},G_\ell$
and $J_{*,\ell}$ denote the corresponding quantities defined with
$J_\ell$ in place of $J$.
Similarly, $\widehat A_{R,\ell},\widehat A_{*,\ell},
\widehat{\F}_{R,\ell},\widehat{\F}_{\infty,\ell}$ and $\widehat J_{*,\ell}$
are defined with $\widehat J_\ell$ in place of $J$.

Applying \eqref{eq2.24} to $J_\ell$
and $v=\phi_0$ gives, for $R>8\ell$ and $-R/2\le s\le0$,
\[
\left|A_{R,\ell}[\phi_0](s)-A_{*,\ell}[\phi_0](s)
-\frac{N-1}{2(R+s)}\int_\R yJ_{*,\ell}(y)\phi_0(s+y)\,dy\right|
\le\frac{C_\ell}{R^2},
\]
where $C_\ell$ is independent of $R$ and $s$.
Since $\phi_0(-\infty)=1$ and $J_*$ is even, by \eqref{M1}
and the dominated convergence theorem we have
\begin{equation}\label{eq2.32}
\lim_{s\to-\infty}\int_\R yJ_*(y)\phi_0(s+y)\,dy
=\int_\R yJ_*(y)\,dy=0.
\end{equation}
Since $J_{*,\ell}$ is even and $\phi_0$ is nonincreasing, it follows from
\eqref{eq2.28} that for $s\le0$,
\[
\left|\int_\R yJ_{*,\ell}(y)\phi_0(s+y)\,dy\right|
\le\int_{-2\ell}^{2\ell}|y|J_{*,\ell}(y)[1-\phi_0(s+y)]\,dy
\le2\ell[1-\phi_0(s+2\ell)]\le C_\ell(1+|s|)^{-\eta}.
\]
Thus, for $-R/2\le s\le0$,
\[
\left|\frac1{R+s}-\frac1R\right|
\left|\int_\R yJ_{*,\ell}(y)\phi_0(s+y)\,dy\right|
\le\frac{2C_\ell|s|}{R^2(1+|s|)^\eta}\le\frac{2C_\ell}{R^2}.
\]

For $R>8\ell$, $J_\ell(|z|)=0$ if $|z|>R/4$.
Applying \eqref{eq2.21} with $J_\ell$ and $v=\phi_0$, we obtain from
\eqref{eq2.28} that
\[
\begin{aligned}
R\sup_{-R\le s<-R/2}|A_{R,\ell}[\phi_0](s)-A_{*,\ell}[\phi_0](s)|
&\le 2R[1-\phi_0(-R/4)]\le CR^{1-\eta}\longrightarrow0,\\
\sup_{-R\le s<-R/2}\left|\int_\R yJ_{*,\ell}(y)\phi_0(s+y)\,dy\right|
&\le C_\ell R^{-\eta}\longrightarrow0.
\end{aligned}
\]
This proves \eqref{eq2.29} for $J_\ell$.

\smallskip
\noindent{\bf Step 2.} \textit{Estimates for $\widehat J_\ell$.}
For $-R\le s\le0$, put $r=R+s$. By \eqref{eq2.13},
\[
(\widehat A_{*,\ell}[\phi_0]-\widehat A_{R,\ell}[\phi_0])(s)
=\int_{\R^N}\widehat J_\ell(|y-re_1|)[\phi_0(y_1-R)-\phi_0(|y|-R)]\,dy.
\]
First assume \eqref{JNalpha}. Since $\phi_0$ is absolutely continuous and $\phi_0=0$ on $[0,\infty)$, we have
\[
\phi_0(y_1-R)=-\int_{-\infty}^0\phi_0'(\xi)\mathbf1_{\{y_1<R+\xi\}}\,d\xi,\quad
\phi_0(|y|-R)=-\int_{-\infty}^0\phi_0'(\xi)\mathbf1_{B_{R+\xi}}(y)\,d\xi,
\]
where $B_\rho=\varnothing$ for $\rho\le0$. Since $B_\rho\subset\{y_1<\rho\}$,
\begin{equation}\label{eq2.33}
(\widehat A_{*,\ell}[\phi_0]-\widehat A_{R,\ell}[\phi_0])(s)
=-\int_{-\infty}^0\phi_0'(\xi)
\int_{\{y_1<R+\xi\}\setminus B_{R+\xi}}
\widehat J_\ell(|y-re_1|)\,dy\,d\xi.
\end{equation}
For $-R/2\le\xi\le0$, put $\rho=R+\xi\in[R/2,R]$.
For $y=(y_1,y')\in\{y_1<\rho\}\setminus B_\rho$,
write $z=y-re_1$.
If $y_1>0$ and $|y'|\le\rho/2$, then $|y|\ge\rho$ implies
\[
0<\rho-y_1\le\frac{|y'|^2}{\rho+y_1}\le\frac{2|y'|^2}{R}.
\]
If $y_1\le0$, then $|z|^2=|y|^2+r^2-2ry_1\ge\rho^2$.
If $|y'|>\rho/2$, then $|z|\ge|y'|>R/4$.
Since $\widehat J_\ell=0$ on $[0,\ell]$ and $|z|\ge |y'|$,
\eqref{JNalpha} gives
$\widehat J_\ell(|z|)\le C[1+\max\{\ell,|y'|\}]^{-N-\alpha}$.
Integrating in $y_1$ and using polar coordinates in $y'$, we obtain
\[
\begin{aligned}
&\int_{\{y_1<\rho\}\setminus B_\rho}\widehat J_\ell(|y-re_1|)\,dy
\le\frac CR\int_0^{\rho/2}a^N[1+\max\{\ell,a\}]^{-N-\alpha}\,da
+C\int_{|z|\ge R/4}\widehat J_\ell(|z|)\,dz\\
\le\;&\frac CR\left(\ell^{-N-\alpha}\int_0^\ell a^N\,da
+\int_\ell^\infty a^{-\alpha}\,da\right)
+C\int_{R/4}^\infty t^{-1-\alpha}\,dt
\le CR^{-1}\ell^{1-\alpha}+CR^{-\alpha}.
\end{aligned}
\]
Hence, for $R\ge4\ell$, $0\le r\le R$ and $R/2\le\rho\le R$,
\begin{equation}\label{eq2.34}
R\int_{\{y_1<\rho\}\setminus B_\rho}\widehat J_\ell(|y-re_1|)\,dy
\le C\ell^{1-\alpha}.
\end{equation}

For $\xi<-R/2$, we use $0\le\widehat J_\ell\le J$ to obtain
\[
\int_{\{y_1<R+\xi\}\setminus B_{R+\xi}}\widehat J_\ell(|y-re_1|)\,dy
\le\int_{\R^N}J(|y-re_1|)\,dy=1.
\]
Applying \eqref{eq2.34} and this estimate in
\eqref{eq2.33}, we obtain from \eqref{eq2.28} that
\begin{equation}\label{eq2.35}
\begin{aligned}
R\sup_{-R\le s\le0}|\widehat A_{R,\ell}[\phi_0](s)-\widehat A_{*,\ell}[\phi_0](s)|
&\le C\ell^{1-\alpha}\int_{-R/2}^0[-\phi_0'(\xi)]\,d\xi
+R\int_{-\infty}^{-R/2}[-\phi_0'(\xi)]\,d\xi\\
&\le C\ell^{1-\alpha}+R[1-\phi_0(-R/2)]\le C\ell^{1-\alpha}+CR^{1-\eta}.
\end{aligned}
\end{equation}

Now assume \eqref{M2}. For $|y|<R/2$, by \eqref{eq2.28}, we have
\[
0\le\phi_0(y_1-R)-\phi_0(|y|-R)\le1-\phi_0(-R/2)\le CR^{-\eta}.
\]
 For $|y|\ge R/2$, we have
\[
R(|y|-y_1)\le 2|y|(|y|-y_1)=\big|y-|y|e_1\big|^2
\le2|y-re_1|^2+2(|y|-r)^2\le4|y-re_1|^2.
\]
Using the Lipschitz continuity of $\phi_0$ and setting $z=y-re_1$, we obtain
\[
R\sup_{-R\le s\le0}|\widehat A_{R,\ell}[\phi_0](s)-\widehat A_{*,\ell}[\phi_0](s)|
\le CR^{1-\eta}+C\int_{|z|>\ell}|z|^2J(z)\,dz.
\]

In both cases,
\[
\sup_{s\le0}\left|\int_\R y\widehat J_{*,\ell}(y)\phi_0(s+y)\,dy\right|
\le\int_{|z|>\ell}|z|J(z)\,dz\longrightarrow0
\quad\text{as }\ell\to\infty.
\]
Combining these estimates with Step~1 and letting $R\to\infty$ and then
$\ell\to\infty$, we obtain \eqref{eq2.29}.

\smallskip
\noindent{\bf Step 3.} \textit{Estimate of $\F_R[\phi_0]$.}
Since $\F_\infty[\phi_0]=c_0$,
\[
\F_R[\phi_0]-c_0
=\F_R[1]-\F_\infty[1]-\{\F_R[1-\phi_0]-\F_\infty[1-\phi_0]\}.
\]
By \eqref{eq2.28}, $\eta>1$ and the first moment condition,
\[
\int_0^\infty\int_0^\infty
|y-x|J_*(x+y)|\phi_0(-x)-\phi_0(-y)|\,dy\,dx
\le2\int_0^\infty[1-\phi_0(-x)]\,dx
\int_0^\infty sJ_*(s)\,ds<\infty.
\]
Replacing $J_*$ by
$\widehat J_{*,\ell}=J_*-J_{*,\ell}$ and using
\eqref{eq1.7} and \eqref{eq2.31}, we obtain
\[
|G_0-G_\ell[\phi_0]|
\le C\int_0^\infty s\widehat J_{*,\ell}(s)\,ds
\le C\int_{|z|>\ell}|z|J(z)\,dz\longrightarrow0
\quad\text{as }\ell\to\infty.
\]

By \eqref{eq1.18}, we know that
\[
G_0=\frac{\mu(N-1)}4\int_0^\infty\!\int_0^\infty
(y-x)J_*(x+y)[\phi_0(-x)-\phi_0(-y)]\,dy\,dx<0,
\]
since $J_*(0)>0$ and $\phi_0'<0$ on $(-\infty,0]$.

For fixed $\ell$ and $R>8\ell$,
\eqref{eq2.22}, applied to $J_\ell$ and $v=1-\phi_0$,
and $G_\ell[1]=0$ give
\[
\left|R\{\F_{R,\ell}[1-\phi_0]-\F_{\infty,\ell}[1-\phi_0]\}
+G_\ell[\phi_0]\right|\le\frac{C_\ell}{R}.
\]
For $0\le \xi\le R$, $z_1>\xi$ implies $|(R-\xi)e_1+z|>R$. Hence
\[
\int_{B_R^c}\widehat J_\ell(|y-(R-\xi)e_1|)\,dy-\int_\xi^\infty\widehat J_{*,\ell}(y)\,dy
=\int_{\{|(R-\xi)e_1+z|\ge R,\,z_1\le \xi\}}\widehat J_\ell(|z|)\,dz.
\]
Since
\[
0\le R\left[1-\mathbf1_{[0,R]}(\xi)\left(1-\frac{\xi}{R}\right)^{N-1}\right]
\le (N-1)\xi,\quad \xi\ge0,
\]
it follows from \eqref{eq2.17} that
\begin{equation}\label{eq2.36}
\begin{aligned}
&R\bigl|\widehat{\F}_{R,\ell}[1-\phi_0]-\widehat{\F}_{\infty,\ell}[1-\phi_0]\bigr|\\
\le\;&\mu R\int_0^R[1-\phi_0(-\xi)]
 \int_{\{|(R-\xi)e_1+z|\ge R,\,z_1\le \xi\}}\widehat J_\ell(|z|)\,dz\,d\xi\\
&+\mu(N-1)\int_0^\infty\xi[1-\phi_0(-\xi)]\int_\xi^\infty\widehat J_{*,\ell}(y)\,dy\,d\xi.
\end{aligned}
\end{equation}
By \eqref{eq2.28},
\begin{equation}\label{eq2.37}
\int_0^\infty\xi[1-\phi_0(-\xi)]\int_\xi^\infty\widehat J_{*,\ell}(y)\,dy\,d\xi
\le\int_0^\infty[1-\phi_0(-\xi)]\,d\xi
\int_0^\infty s\widehat J_{*,\ell}(s)\,ds
\le C\int_{\R^N}|z|\widehat J_\ell(|z|)\,dz.
\end{equation}

Under \eqref{JNalpha}, taking $r=R-\xi$ and $\rho=R$ in
\eqref{eq2.34} gives, for $0\le\xi\le R$ and $R\ge4\ell$,
\[
R\int_{\{|(R-\xi)e_1+z|\ge R,\,z_1\le \xi\}}\widehat J_\ell(|z|)\,dz
\le C\ell^{1-\alpha}.
\]
Since $\int_{\R^N}|z|\widehat J_\ell(|z|)\,dz\le C\ell^{1-\alpha}$,
it follows from \eqref{eq2.28}, \eqref{eq2.36} and
\eqref{eq2.37} that
\[
\limsup_{R\to\infty}R\bigl|\widehat{\F}_{R,\ell}[1-\phi_0]
-\widehat{\F}_{\infty,\ell}[1-\phi_0]\bigr|\le C\ell^{1-\alpha}.
\]

Now assume \eqref{M2}. For $0\le\xi\le R$,
put $y=(R-\xi)e_1+z$. If $|y|\ge R$ and $z_1\le\xi$, the estimate
for $|y|-y_1$ in Step~2 with $r=R-\xi$ gives
\[
0\le\xi-z_1=R-y_1\le |y|-y_1\le 4|z|^2/R.
\]
Integrating first in $\xi$ and using $0\le1-\phi_0\le1$, we obtain
\[
\begin{aligned}
&R\int_0^R[1-\phi_0(-\xi)]
\int_{\{|(R-\xi)e_1+z|\ge R,\,z_1\le\xi\}}\widehat J_\ell(|z|)\,dz\,d\xi\\
\le\;&R\int_{\R^N}\widehat J_\ell(|z|)
\int_{z_1}^{z_1+4|z|^2/R}d\xi\,dz
\le4\int_{|z|>\ell}|z|^2J(z)\,dz.
\end{aligned}
\]
Since $\ell\ge1$ and
$\int_{\R^N}|z|\widehat J_\ell(|z|)\,dz
\le\int_{|z|>\ell}|z|^2J(z)\,dz$, it follows from
\eqref{eq2.36} and \eqref{eq2.37} that
\[
\limsup_{R\to\infty}R\bigl|\widehat{\F}_{R,\ell}[1-\phi_0]
-\widehat{\F}_{\infty,\ell}[1-\phi_0]\bigr|\le C\int_{|z|>\ell}|z|^2J(z)\,dz.
\]
In either case, as $\ell\to\infty$
\[
\limsup_{R\to\infty}
\bigl|R\{\F_R[1-\phi_0]-\F_\infty[1-\phi_0]\}+G_0\bigr|
\le |G_0-G_\ell[\phi_0]|
+\limsup_{R\to\infty}R\bigl|\widehat{\F}_{R,\ell}[1-\phi_0]
-\widehat{\F}_{\infty,\ell}[1-\phi_0]\bigr|\to0.
\]
 Together with the identity for $\F_R[\phi_0]-c_0$,
this proves \eqref{eq:sec2-flux}.
\end{proof}

To construct upper and lower solutions in
Section~\ref{sec3}, we need to modify the semi-wave
$\phi_0$ to account for the differences $d(A_R[\phi_0]-A_*[\phi_0])$
in diffusion and $\F_R[\phi_0]-\F_\infty[\phi_0]$ in boundary speed.
For this purpose, we study the functions $v_0$ and $v_*$ defined by \eqref{eq1.17}.
We first prove Proposition \ref{le2.5}.
\medskip

{\bf Proof of Proposition \ref{le2.5}:}
Since $\phi_0'$ is bounded, for $z<0$ we have
\[
\frac{d}{dz}A_*[\phi_0](z)
=\frac{d}{dz}\int_z^\infty J_*(y)\phi_0(z-y)\,dy
=-J_*(z)\phi_0(0)+A_*[\phi_0'](z).
\]
Differentiating \eqref{eq1.3} (with $J$ replaced by $J_*$) and using $\phi_0(0)=0$,
we obtain $\phi_0\in C^2((-\infty,0])$ and $\mathcal L[\phi_0']=0$.
Letting $z\to-\infty$ in \eqref{eq1.3} and then in
$\mathcal L[\phi_0']=0$, we obtain, by the dominated convergence theorem,
\[
\phi_0'(-\infty)=\phi_0''(-\infty)=0.
\]

Setting $\Phi=\phi_0-\phi_0'$, we deduce from \eqref{F} and $\mathcal L[\phi_0']=0$ that
\begin{equation}\label{eq2.40}
\left\{\begin{aligned}
&\mathcal L[\Phi]=\mathcal L[\phi_0]=\phi_0 f'(\phi_0)-f(\phi_0)\le0,\\
&\Phi(0)=-\phi_0'(0)>0,\quad \inf_{z\le0}\Phi(z)>0,\\
&\Phi(-\infty)=1,\quad \mathcal L[\Phi](-\infty)=f'(1)<0.
\end{aligned}\right.
\end{equation}
Choose $M=d+\|f'\|_{L^\infty(0,1)}+1$ and
$0<\varepsilon<\frac12\inf_{z\le0}\Phi(z)$, and set
$\Psi(z)=\Phi(z)-\varepsilon e^{Mz/c_0}$. Since
\[
\mathcal L[e^{M\,\cdot/c_0}](z)
=dA_*[e^{M\,\cdot/c_0}](z)+(M-d+f'(\phi_0(z)))e^{Mz/c_0}
\ge e^{Mz/c_0},
\]
we have $-\mathcal L[\Psi]\ge-\mathcal L[\Phi]+\varepsilon e^{Mz/c_0}$.
Together with \eqref{eq2.40}, this gives that there exists $\eta>0$ such that
\begin{equation}\label{eq2.41}
\inf_{z\le0}\Psi(z)>0,\quad -\mathcal L[\Psi](z)\ge\eta>0
\quad \mbox{for } z\le0.
\end{equation}

For $v\in (C\cap L^\infty)((-\infty, 0])$, define
\begin{equation}\label{eq2.42}
T_g[v](z)=\frac1{c_0}\int_z^0e^{-M(y-z)/c_0}
\bigl\{dA_*[v](y)+(M-d+f'(\phi_0(y)))v(y)+g(y)\bigr\}\,dy,\quad z\le0.
\end{equation}
Then $w\in (C\cap L^\infty)((-\infty, 0])$ solves \eqref{eq2.38}
if and only if $w$ is a fixed point of $T_g$.
Since $J_*\ge0$ and $M-d+f'(\phi_0)\ge1$, we have $T_g[v_1]\le T_g[v_2]$
whenever $v_1,v_2\in (C\cap L^\infty)((-\infty, 0])$ and $v_1\le v_2$. Also,
\[
\begin{aligned}
\Psi(z)-T_0[\Psi](z)
&=\Psi(0)e^{Mz/c_0}
+\frac1{c_0}\int_z^0e^{-M(y-z)/c_0}(-\mathcal L[\Psi](y))\,dy\\
&\ge\Psi(0)e^{Mz/c_0}+\frac\eta M(1-e^{Mz/c_0})
\ge\min\{\Psi(0),\eta/M\}>0.
\end{aligned}
\]
Since $\Psi$ is bounded, we can choose $\rho\in(0,1)$ such that
\begin{equation}\label{eq2.43}
0\le T_0[\Psi](z)\le\rho\Psi(z)\quad\text{for }z\le0.
\end{equation}

Let $w_0=0$ and $w_{n+1}=T_g[w_n]$.
Since $|T_g[0]|\le\|g\|_\infty/M\le C\|g\|_\infty\Psi$, \eqref{eq2.43} gives
\[
\begin{aligned}
|w_{n+1}-w_n|=|T_0^n[T_g[0]]|\le T_0^n[|T_g[0]|]\le C\|g\|_\infty T_0^n[\Psi]\le C\|g\|_\infty\rho^n\Psi,\quad n\ge0.
\end{aligned}
\]
Thus $w_n$ converges uniformly to some $w\in (C\cap L^\infty)((-\infty, 0])$ satisfying $w=T_g[w]$.
By \eqref{eq2.42}, $w\in C^1((-\infty,0])$.
Summing the estimates for $|w_{n+1}-w_n|$ over $n\ge0$,
we obtain $\|w\|_\infty\le C\|g\|_\infty$.
Since $\|A_*[w]\|_\infty\le\|w\|_\infty$, it follows from \eqref{eq2.38} that
\[
\|w'\|_\infty\le C\bigl(\|w\|_\infty+\|g\|_\infty\bigr)\le C\|g\|_\infty.
\]
This proves \eqref{eq2.39}.
If $\widetilde w$ is another bounded solution of \eqref{eq2.38}, then
$w-\widetilde w=T_0^n[w-\widetilde w]$ for every $n$, and hence
$|w-\widetilde w|\le C\rho^n\Psi\to0$. This proves uniqueness.

If $g\ge0$, then $w_1=T_g[0]\ge w_0=0$, so $0\le w_n\le w_{n+1}\le w$ for all $n\ge0$.
If $g>0$ on $(-\infty,0)$, then
$w(z)\ge w_1(z)=\frac1{c_0}\int_z^0e^{-M(y-z)/c_0}g(y)\,dy>0$ for every $z<0$.

Finally, suppose that $g(-\infty)=0$. If $w_n(-\infty)=0$, then
$A_*[w_n](z)=\int_\R J_*(s)w_n(z-s)\,ds\to0$ as $z\to-\infty$
by the dominated convergence theorem, since $J_*\in L^1(\R)$ and $w_n\in (C\cap L^\infty)((-\infty, 0])$.
Taking $s=y-z$ in \eqref{eq2.42}, we obtain
\[
|w_{n+1}(z)|\le C\int_0^{-z}e^{-Ms/c_0}
\bigl(|A_*[w_n](z+s)|+|w_n(z+s)|+|g(z+s)|\bigr)\,ds.
\]
Since $\|A_*[w_n]\|_\infty\le\|w_n\|_\infty$
and $\int_0^\infty e^{-Ms/c_0}\,ds=c_0/M$, we can again apply the dominated convergence theorem
to obtain $w_{n+1}(-\infty)=0$. As $w_0=0$, induction gives $w_n(-\infty)=0$ for every $n$.
The uniform convergence of $w_n$ to $w$ gives $w(-\infty)=0$ and hence $A_*[w](-\infty)=0$.
Letting $z\to-\infty$ in \eqref{eq2.38} gives $w'(-\infty)=0$.
\qed

\begin{corollary}\label{co2.6}
Problem~\eqref{eq1.17} admits a unique bounded $C^1$ solution $(v_*,v_0)$ given by
\begin{equation}\label{eq2.44}
v_*=(-\mathcal L)^{-1}[-\phi_0'],\quad
v_0=\frac{d(N-1)}2\,(-\mathcal L)^{-1}\!\left[\int_\R yJ_*(y)\phi_0(\,\cdot+y)\,dy\right].
\end{equation}
Moreover, $v_*(-\infty)=v_0(-\infty)=0$.
We have $v_*>0$ on $(-\infty,0)$ and hence $D_0=1+\F_\infty[v_*]>1$.
If $N=1$, then $v_0\equiv0$, whereas $v_0<0$ on $(-\infty,0)$ if $N\ge2$.
There exists $C>0$ such that $|v_*(z)|+|v_0(z)|\le C\phi_0(z)$ for all $z\le0$.
\end{corollary}
\begin{proof}
Since $J_*$ is even, $J_*(0)>0$ and $\phi_0'<0$ on $(-\infty,0]$, we have
\[
\int_\R yJ_*(y)\phi_0(z+y)\,dy
=\int_0^\infty yJ_*(y)[\phi_0(z+y)-\phi_0(z-y)]\,dy<0,\quad z<0.
\]
In view of \eqref{M1}, \eqref{eq2.32} and $\phi_0'(-\infty)=0$,
Proposition~\ref{le2.5} applied to \eqref{eq1.17} gives \eqref{eq2.44}
and the stated conclusions.
By \eqref{eq2.39} and $v_*(0)=v_0(0)=0$,
$|v_*(z)|+|v_0(z)|\le C_1\min\{1,|z|\}\le C\phi_0(z)$ for $z\le0$,
where we have used the fact that $\phi_0$ is decreasing and
$\phi_0'(0)<0$.
\end{proof}

\subsection{\texorpdfstring{The case $N=1$}{The case N=1}}\label{sec2.4}
Let $(c_0,\phi_0)$ be the unique solution of \eqref{eq1.3}.
For $R>0$ and $w\in L^\infty((-\infty,0])$,
it follows from \eqref{eq2.1} and \eqref{eq2.13} that
\[
\begin{aligned}
&\F_R[w]=\mu\int_{-R}^R w(|x|-R)\int_R^\infty J(x-y)\,dy\,dx,\\
&A_R[w](s)=\int_{-R}^R J(R+s-y)w(|y|-R)\,dy,\quad -R\le s\le0,
\end{aligned}
\]
where we have used symmetry in the first identity.

\begin{lemma}\label{le2.7}
If $\int_0^\infty z^\eta J(z)\,dz<\infty$ for some $\eta>1$, there is
$C>0$ such that, for $R\ge1$,
\begin{equation}\label{eq2.45}
\left\{\begin{aligned}
&\sup_{-R\le s\le0}|A_R[\phi_0](s)-A_*[\phi_0](s)|\le CR^{-\eta},\\
&|\F_R[\phi_0]-c_0+\F_\infty[1]-\F_R[1]|\le CR^{-\eta}.
\end{aligned}\right.
\end{equation}
Moreover, if \eqref{JNalphaLambda} holds with $1<\alpha\le2$, then
\begin{equation}\label{eq2.46}
\lim_{R\to\infty}R^{\alpha-1}\bigl(\F_\infty[1]-\F_R[1]\bigr)
=\frac{2^{1-\alpha}\mu\lambda}{\alpha(\alpha-1)}.
\end{equation}
\end{lemma}
\begin{proof}
For $R>0$, we have $\int_R^\infty J(x-y)\,dy=\int_{R-x}^\infty J(y)\,dy$.
Taking $z=R-x$ for $0\le x\le R$ and $z=R+x$ for $-R\le x\le0$,
we obtain for any $w\in L^\infty((-\infty,0])$
\begin{equation}\label{eq2.47}
 \F_R[w]=\mu\int_0^Rw(-z)[\int_z^\infty J(y)\,dy+\int_{2R-z}^\infty J(y)\,dy]\,dz.
\end{equation}
For $w=1$, this gives $\F_R[1]=\mu\int_0^{2R}\int_z^\infty J(y)\,dy\,dz$,
and hence $\F_\infty[1]-\F_R[1]=\mu\int_{2R}^\infty\int_z^\infty J(y)\,dy\,dz$.
It follows that
\begin{equation}\label{eq2.48}
\F_\infty[1]-\F_R[1]=\mu\int_{2R}^\infty(y-2R)J(y)\,dy,\quad
\frac{d}{dR}\F_R[1]=2\mu\int_{2R}^\infty J(y)\,dy.
\end{equation}

Suppose first that $\int_0^\infty z^\eta J(z)\,dz<\infty$ for some $\eta>1$.
By \eqref{eq2.28}, $\int_0^\infty[1-\phi_0(-z)]\,dz<\infty$.
Moreover,
\[
\int_{R/2}^\infty J(y)\,dy
\le\left(\frac2R\right)^\eta\int_0^\infty y^\eta J(y)\,dy\le CR^{-\eta}.
\]
Taking $w=1-\phi_0$ in \eqref{eq2.47}, we obtain
\begin{equation}\label{eq2.49}
\begin{aligned}
\frac{\F_R[1-\phi_0]-\F_\infty[1-\phi_0]}{\mu}
&=\int_0^R[1-\phi_0(-z)]\int_{2R-z}^\infty J(y)\,dy\,dz\\
&\quad-\int_R^\infty[1-\phi_0(-z)]\int_z^\infty J(y)\,dy\,dz.
\end{aligned}
\end{equation}
Since $2R-z\ge R$ for $0\le z\le R$ and $\F_\infty[\phi_0]=c_0$, it follows from \eqref{eq2.49} that
\[
\begin{aligned}
&|\F_R[\phi_0]-c_0+\F_\infty[1]-\F_R[1]|
=|\F_R[1-\phi_0]-\F_\infty[1-\phi_0]|\\
&\quad\le\mu\int_R^\infty J(y)\,dy
\left\{\int_0^R[1-\phi_0(-z)]\,dz+\int_R^\infty[1-\phi_0(-z)]\,dz\right\}\\
&\quad=\mu\int_R^\infty J(y)\,dy\int_0^\infty[1-\phi_0(-z)]\,dz
\le CR^{-\eta}.
\end{aligned}
\]

\enlargethispage{\baselineskip}
To estimate $A_R[\phi_0]-A_*[\phi_0]$, put $r=R+s$. Then
\[
\begin{aligned}
A_R[\phi_0](s)-A_*[\phi_0](s)
=\int_{-R}^0J(r-y)[\phi_0(-y-R)-\phi_0(y-R)]\,dy-\int_{-\infty}^{-R}J(r-y)\phi_0(y-R)\,dy.
\end{aligned}
\]
For $-R/2\le y\le0$, the monotonicity of $\phi_0$ and
\eqref{eq2.28} give
$0\le\phi_0(y-R)-\phi_0(-y-R)\le1-\phi_0(-R/2)\le CR^{-\eta}$.
For $y<-R/2$, we have $r-y\ge R/2$ since $r\ge0$. Thus
\[
|A_R[\phi_0](s)-A_*[\phi_0](s)|
\le CR^{-\eta}\int_{-R/2}^0J(r-y)\,dy
+\int_{R/2}^\infty J(y)\,dy\le CR^{-\eta}
\]
for $-R\le s\le0$. This proves \eqref{eq2.45}.

Suppose now that \eqref{JNalphaLambda} holds with $1<\alpha\le2$. Then
$R^{1+\alpha}J(Ra)\le Ca^{-1-\alpha}$ for $a\ge2$ and all large $R$.
Since $(a-2)a^{-1-\alpha}$ is integrable on $[2,\infty)$, we can apply
the dominated convergence theorem to obtain from \eqref{eq2.48}
\[
\begin{aligned}
R^{\alpha-1}\bigl(\F_\infty[1]-\F_R[1]\bigr)
=\mu\int_2^\infty R^{1+\alpha}J(Ra)(a-2)\,da\longrightarrow\mu\lambda\int_2^\infty(a-2)a^{-1-\alpha}\,da
=\frac{2^{1-\alpha}\mu\lambda}{\alpha(\alpha-1)}.
\end{aligned}
\]
This proves \eqref{eq2.46}.
\end{proof}

\section{\texorpdfstring{Estimates of $c_0t-h(t)$}{Estimates of c0t-h(t)}}\label{sec3}
We first record a uniform upper bound for the solution.

\begin{lemma}\label{le3.1}
Let $u$ be a solution of \eqref{eq1.1} for $N\ge2$, or of \eqref{eq1.2} for $N=1$. Assume only \eqref{J} and \eqref{F}, and put $M=\max\{1,\|u_0\|_\infty\}$.
Then there exists $\gamma>0$ such that
\begin{equation}\label{eq3.1}
0\le u(t,x)\le 1+(M-1)e^{-\gamma t}\le M,\quad t\ge0,\quad x\in\R^N.
\end{equation}
\end{lemma}
\begin{proof}
Since $f(s)<0$ for $s>1$ and $f'(1)<0$, we can choose $\gamma>0$ such that
$f(s)\le-\gamma(s-1)$ for $1\le s\le M$.
Set $y(t)=1+(M-1)e^{-\gamma t}$. Then $0\le u_0(x)\le y(0)$ and
$y'(t)=-\gamma(y(t)-1)\ge f(y(t))$.
Since $J\ge0$ and $\int_{\R^N}J(z)\,dz=1$, the comparison principle gives
\eqref{eq3.1}.
\end{proof}

We first consider $N\ge2$. The case $N=1$ is treated in Subsection~\ref{sec3.3}.

\subsection{Upper and lower solutions}
Suppose either \eqref{JNalpha} holds with $1<\alpha\le2$ or
\eqref{M2} holds. We write $u(t,r)=u(t,re_1)$ for $r\ge0$.
For $R>0$, set
\begin{equation}\label{eq3.2}
\begin{aligned}
\beta(R)&=\frac{\F_\infty[1]-\F_R[1]-(\F_\infty[v_0]+G_0)/R}{D_0}\\
&=\frac{\F_\infty[1]-\F_R[1]}{D_0}+\frac{c_0k_N}{R}
\ge\frac{c_0k_N}{R}>0,
\end{aligned}
\end{equation}
where the second equality follows from \eqref{eq1.19}.
Proposition~\ref{pr2.1}\textup{(i)} gives the lower bound and shows that
$\beta\in C^1((0,\infty))$ and $\beta(R)\to0$ as $R\to\infty$.

Fix $0<\varepsilon<1$. For $T>0$, consider
\begin{equation}\label{eq3.3}
 H_\pm'(t)=c_0-(1\mp\varepsilon)\beta(H_\pm(t)),\quad t>T.
\end{equation}
For each sufficiently large initial value $H_\pm(T)$, standard ODE theory gives
a unique solution of \eqref{eq3.3} on $[T,\infty)$ with
$c_0/2\le H_\pm'(t)\le c_0$.
Define
\begin{equation}\label{eq3.4}
\begin{aligned}
V_\pm(t,r)=\;&\phi_0(r-H_\pm(t))+\frac{v_0(r-H_\pm(t))}{H_\pm(t)}\\
&+\beta(H_\pm(t))\left[v_*(r-H_\pm(t))
\pm\frac{\varepsilon}{2c_0}\phi_0(r-H_\pm(t))\right]
\end{aligned}
\end{equation}
for $0\le r\le H_\pm(t)$, and set $V_\pm(t,r)=0$ for $r>H_\pm(t)$.
Here $v_0$ and $v_*$ are defined by \eqref{eq1.17}.

\begin{lemma}\label{le3.2}
For every $\varepsilon\in(0,1)$, there exist $T>0$ and initial radii
$H_-(T)<h(T)<H_+(T)$ such that the solutions $H_\pm$ of
\eqref{eq3.3} satisfy
\begin{equation}\label{eq3.5}
 H_-(t)\le h(t)\le H_+(t)\quad\text{for }t\ge T.
\end{equation}
\end{lemma}

\begin{proof}
We shall choose $T$ and $H_\pm(T)$ so that $(V_+,H_+)$ and $(V_-,H_-)$
are upper and lower solutions of \eqref{eq1.1}, respectively, for $t\ge T$.
To this end, we verify that $V_\pm\in C([T,\infty)\times[0,\infty))$, $V_\pm\ge0$ and
\begin{equation}\label{eq3.6}
\left\{\begin{aligned}
&(V_+)_t\ge d\int_0^{H_+(t)}\widetilde J(r,\rho)V_+(t,\rho)\,d\rho
-dV_++f(V_+),&&t>T,\quad 0\le r<H_+(t),\\
&V_+(t,H_+(t))=0,&&t\ge T,\\
&H_+'(t)\ge\mu\int_0^{H_+(t)}\left(\frac r{H_+(t)}\right)^{N-1}
V_+(t,r)\int_{H_+(t)}^\infty\widetilde J(r,\rho)\,d\rho\,dr,&&t\ge T,\\
&V_+(T,r)\ge u(T,r),&&0\le r\le h(T),
\end{aligned}\right.
\end{equation}
and
\begin{equation}\label{eq3.7}
\left\{\begin{aligned}
&(V_-)_t\le d\int_0^{H_-(t)}\widetilde J(r,\rho)V_-(t,\rho)\,d\rho
-dV_-+f(V_-),&&t>T,\quad 0\le r<H_-(t),\\
&V_-(t,H_-(t))=0,&&t\ge T,\\
&H_-'(t)\le\mu\int_0^{H_-(t)}\left(\frac r{H_-(t)}\right)^{N-1}
V_-(t,r)\int_{H_-(t)}^\infty\widetilde J(r,\rho)\,d\rho\,dr,&&t\ge T,\\
&V_-(T,r)\le u(T,r),&&0\le r\le H_-(T),
\end{aligned}\right.
\end{equation}
where $\widetilde J$ is defined by \eqref{eq2.12}.

\smallskip
\noindent{\bf Step 1.} \textit{We first estimate $\beta'$ and $V_\pm$.}
Under \eqref{JNalpha}, \eqref{eq2.3} gives
$0\le R\frac{d}{dR}\F_R[1]\le CR^{1-\alpha}\le C(\F_\infty[1]-\F_R[1])$,
while under \eqref{M2}, \eqref{eq2.4} gives
$R\frac{d}{dR}\F_R[1]=o(R^{-1})$.
Thus, for all sufficiently large $R$,
\begin{equation}\label{eq3.8}
|\beta'(R)|=-\beta'(R)=\frac{1}{D_0}\frac{d}{dR}\F_R[1]+\frac{c_0k_N}{R^2}
\le\frac{C\beta(R)}R.
\end{equation}

For $t\ge T$ and $0\le r\le H_\pm(t)$, \eqref{eq3.4},
Corollary~\ref{co2.6} and \eqref{eq3.2} with $R=H_\pm(t)$ give
\begin{equation}\label{eq3.9}
|V_\pm(t,r)-\phi_0(r-H_\pm(t))|
\le C\left[\frac1{H_\pm(t)}+\beta(H_\pm(t))\right]\phi_0(r-H_\pm(t))
\le C\beta(H_\pm(t))\phi_0(r-H_\pm(t)).
\end{equation}
Since $H_\pm(t)\ge H_\pm(T)$ and $\beta(R)\to0$ as $R\to\infty$,
we have $C\beta(H_\pm(t))\le1$ for all $t\ge T$ provided $H_\pm(T)$ is sufficiently large.
Hence $0\le V_\pm(t,r)\le2\phi_0(r-H_\pm(t))\le2$.
Since $\phi_0(0)=v_0(0)=v_*(0)=0$, \eqref{eq3.4} gives
$V_\pm(t,H_\pm(t))=0$ for $t\ge T$. Thus $V_\pm$ is continuous on
$[T,\infty)\times[0,\infty)$.

\smallskip
\noindent{\bf Step 2.} \textit{We verify the first inequality in each of \eqref{eq3.6} and \eqref{eq3.7}.}
For either choice of sign, write $H=H_\pm(t)$ and $z=r-H$.
For $t>T$ and $0\le r<H$, differentiating \eqref{eq3.4}
with respect to $t$ and using $z_t=-H'$ gives
\begin{equation}\label{eq3.10}
\begin{aligned}
(V_\pm)_t(t,r)
=\;&-H'\left[\phi_0'(z)+\frac{v_0'(z)}H+
\beta(H)\left(v_*'(z)\pm\frac{\varepsilon}{2c_0}\phi_0'(z)\right)\right]\\
&-\frac{H'}{H^2}v_0(z)+H'\beta'(H)
\left(v_*(z)\pm\frac{\varepsilon}{2c_0}\phi_0(z)\right).
\end{aligned}
\end{equation}
For $t>T$ and $0\le r<H$, \eqref{eq2.14} yields
\begin{equation}\label{eq3.11}
\begin{aligned}
&d\int_0^H\widetilde J(r,\rho)V_\pm(t,\rho)\,d\rho-dV_\pm(t,r)\\
=\;&d\bigl(A_H[\phi_0](z)-\phi_0(z)\bigr)
+\frac dH\bigl(A_H[v_0](z)-v_0(z)\bigr)\\
&+d\beta(H)\left[A_H[v_*](z)-v_*(z)
\pm\frac{\varepsilon}{2c_0}\bigl(A_H[\phi_0](z)-\phi_0(z)\bigr)\right].
\end{aligned}
\end{equation}
By \eqref{eq3.9}, $|V_\pm(t,r)-\phi_0(z)|\le C\beta(H)$ for $t>T$ and $0\le r<H$.
Since $f'$ is uniformly continuous on $[0,2]$, we have
\begin{equation}\label{eq3.12}
\begin{aligned}
f(V_\pm(t,r))
=\;&f(\phi_0(z))+f'(\phi_0(z))\left[\frac{v_0(z)}H
+\beta(H)\left(v_*(z)\pm\frac{\varepsilon}{2c_0}\phi_0(z)\right)\right]\\
&+\underbrace{\int_{\phi_0(z)}^{V_\pm(t,r)}[f'(s)-f'(\phi_0(z))]\,ds}_{o(\beta(H))}.
\end{aligned}
\end{equation}

For $t>T$, $-H\le z<0$ and $v\in\{v_0,v_*,\phi_0\}$,
\eqref{eq1.3} and \eqref{eq1.16} give
\[
\begin{aligned}
&-H'\phi_0'(z)-d(A_H[\phi_0](z)-\phi_0(z))-f(\phi_0(z))
=(c_0-H')\phi_0'(z)+d(A_*[\phi_0](z)-A_H[\phi_0](z)),\\
&-H'v'(z)-dA_H[v](z)+[d-f'(\phi_0(z))]v(z)
=-\mathcal L[v](z)+(c_0-H')v'(z)+d(A_*[v](z)-A_H[v](z)).
\end{aligned}
\]
Combining \eqref{eq3.10}--\eqref{eq3.12} with these two identities,
we obtain, for $t>T$ and $0\le r<H$,
\[
\begin{aligned}
&(V_\pm)_t(t,r)-d\int_0^H\widetilde J(r,\rho)V_\pm(t,\rho)\,d\rho+dV_\pm(t,r)-f(V_\pm(t,r))\\
=\;&\underbrace{d\bigl(A_*[\phi_0](z)-A_H[\phi_0](z)\bigr)-\frac{\mathcal L[v_0](z)}H}_{I_1}\\
&+\underbrace{(c_0-H')\phi_0'(z)-\beta(H)
\left(\mathcal L[v_*](z)\pm\frac{\varepsilon}{2c_0}\mathcal L[\phi_0](z)\right)}_{I_2}
+I_3+o(\beta(H)),
\end{aligned}
\]
where
\[
\begin{aligned}
I_3=\;&(c_0-H')\left[\frac{v_0'(z)}H+
\beta(H)\left(v_*'(z)\pm\frac{\varepsilon}{2c_0}\phi_0'(z)\right)\right]\\
&-\frac{H'}{H^2}v_0(z)+H'\beta'(H)\left(v_*(z)\pm\frac{\varepsilon}{2c_0}\phi_0(z)\right)\\
&+\frac dH\bigl(A_*[v_0](z)-A_H[v_0](z)\bigr)\\
&+d\beta(H)\left[A_*[v_*](z)-A_H[v_*](z)
\pm\frac{\varepsilon}{2c_0}\bigl(A_*[\phi_0](z)-A_H[\phi_0](z)\bigr)\right].
\end{aligned}
\]

We first estimate $I_1$. By \eqref{eq2.29},
\[
d\bigl(A_*[\phi_0](z)-A_H[\phi_0](z)\bigr)
=-\frac{d(N-1)}{2H}\int_\R yJ_*(y)\phi_0(z+y)\,dy+o(H^{-1})
\]
uniformly for $-H\le z\le0$ as $H\to\infty$.
On the other hand, by \eqref{eq2.44},
\[
\mathcal L[v_0](z)
=-\frac{d(N-1)}2\int_\R yJ_*(y)\phi_0(z+y)\,dy,\quad z<0.
\]
Thus $I_1=o(H^{-1})$ uniformly for $-H\le z<0$.
Since $H^{-1}\le\beta(H)/(c_0k_N)$ by \eqref{eq3.2}, we have $I_1=o(\beta(H))$.
For $I_2$, we use \eqref{eq3.3} and $\mathcal L[v_*](z)=\phi_0'(z)$
from \eqref{eq1.17} to obtain, for $t>T$ and $-H\le z<0$,
\[
\begin{aligned}
I_2=(1\mp\varepsilon)\beta(H)\phi_0'(z)
-\beta(H)\left(\phi_0'(z)\pm\frac{\varepsilon}{2c_0}\mathcal L[\phi_0](z)\right)=\pm\varepsilon\beta(H)\left[-\phi_0'(z)-\frac{\mathcal L[\phi_0](z)}{2c_0}\right].
\end{aligned}
\]
To estimate $I_3$, let $v\in\{v_0,v_*,\phi_0\}$. Then $v,v'\in (C\cap L^\infty)((-\infty, 0])$, $v(0)=0$ and
$v(-\infty)\in\{0,1\}$. By \eqref{eq2.16}, we have
\[
\sup_{-H\le z\le0}\left|A_*[v](z)-A_H[v](z)\right|=o(1)
\quad\text{as }H\to\infty.
\]
It follows from
\eqref{eq3.3}, \eqref{eq3.2} and \eqref{eq3.8}
that for $t>T$ and $-H\le z<0$,
\[
\begin{aligned}
|I_3|&\le C\left[|c_0-H'|\left(\frac1H+\beta(H)\right)+\frac1{H^2}+|\beta'(H)|\right]
+\left(\frac1H+\beta(H)\right)o(1)\\
&\le C\left[\beta(H)^2+\frac{\beta(H)}H\right]+o(\beta(H))=o(\beta(H)).
\end{aligned}
\]
Combining the estimates for $I_1$, $I_2$ and $I_3$, we obtain for $t>T$
\begin{equation}\label{eq3.13}
\begin{aligned}
&(V_\pm)_t(t,r)-d\int_0^H\widetilde J(r,\rho)V_\pm(t,\rho)\,d\rho
 +dV_\pm(t,r)-f(V_\pm(t,r))\\
=\;&{\pm}\varepsilon\beta(H)\left[-\phi_0'(z)-\frac{\mathcal L[\phi_0](z)}{2c_0}\right]
+o(\beta(H)),
\end{aligned}
\end{equation}
uniformly for $0\le r<H$ as $H\to\infty$.
For any $N\ge1$, set $\mathcal L[\phi_0](0)=0$.
Since $\phi_0(0)=f(0)=0$, \eqref{eq2.40} gives
\[
\mathcal L[\phi_0]\in C((-\infty,0]),\quad
\mathcal L[\phi_0](z)=\phi_0(z)f'(\phi_0(z))-f(\phi_0(z))\le0\quad\text{for }z\le0.
\]
Since $\mathcal L[\phi_0](-\infty)=f'(1)<0$, we can choose $S>0$ such that
$-\mathcal L[\phi_0](z)\ge -f'(1)/2$ for $z\le-S$.
As $\phi_0'<0$ on $(-\infty,0]$, we obtain
\begin{equation}\label{eq3.14}
\inf_{z\le0}\bigl[-2c_0\phi_0'(z)-\mathcal L[\phi_0](z)\bigr]
\ge\min\left\{-\frac{f'(1)}2,\ 2c_0\min_{-S\le z\le0}[-\phi_0'(z)]\right\}>0.
\end{equation}
Thus for $t>T$ and $0\le r<H_\pm(t)$, the left-hand side of
\eqref{eq3.13} is positive for $V_+$ and negative for $V_-$
provided $H_\pm(T)$ are sufficiently large.

\smallskip
\noindent{\bf Step 3.} \textit{We verify the free boundary conditions in \eqref{eq3.6} and \eqref{eq3.7}.}
With $H=H_\pm(t)$ as in Step~2, the change of variables
$z=r-H$, $\xi=\rho-H$ and \eqref{eq2.14} give
\[
\begin{aligned}
&\mu\int_0^H\left(\frac rH\right)^{N-1}V_\pm(t,r)
          \int_H^\infty\widetilde J(r,\rho)\,d\rho\,dr\\
=\;&\mu\int_{-H}^0\left(1+\frac zH\right)^{N-1}V_\pm(t,H+z)
          \int_0^\infty\widetilde J(H+z,H+\xi)\,d\xi\,dz\\
=\;&\F_H[V_\pm(t,H+\cdot)]=\F_H[\phi_0]+\frac{\F_H[v_0]}H
       +\beta(H)\F_H[v_*]\pm\frac{\varepsilon\beta(H)}{2c_0}\F_H[\phi_0].
\end{aligned}
\]
By \eqref{eq2.30} and \eqref{eq2.15},
\[
\begin{aligned}
&\F_H[\phi_0]=c_0+\F_H[1]-\F_\infty[1]+\frac{G_0}H+o(H^{-1})=c_0+o(1),\\
&\F_H[v_0]=\F_\infty[v_0]+o(1),\quad
  \F_H[v_*]=\F_\infty[v_*]+o(1).
\end{aligned}
\]
The choice of $\beta$ in \eqref{eq3.2} gives
\[
\F_H[1]-\F_\infty[1]+\frac{G_0+\F_\infty[v_0]}H
=-D_0\beta(H)=-\bigl(1+\F_\infty[v_*]\bigr)\beta(H).
\]
Since $H^{-1}=O(\beta(H))$ by \eqref{eq3.2}, we obtain
\[
\begin{aligned}
\F_H[V_\pm(t,H+\cdot)]
&=c_0-D_0\beta(H)+\beta(H)\F_\infty[v_*]
  \pm\frac\varepsilon2\beta(H)+o(\beta(H))\\
&=c_0-\beta(H)\pm\frac\varepsilon2\beta(H)+o(\beta(H)).
\end{aligned}
\]
By \eqref{eq3.3}, $H'=c_0-\beta(H)\pm\varepsilon\beta(H)$.
Since $H\ge H_\pm(T)$, for $H_\pm(T)$ sufficiently large we have
\[
\pm\bigl(H'-\F_H[V_\pm(t,H+\cdot)]\bigr)
=\frac{\varepsilon}{2}\beta(H)+o(\beta(H))
\ge\frac{\varepsilon}{4}\beta(H)>0\quad\text{for }t\ge T.
\]

\smallskip
\noindent{\bf Step 4.} \textit{We verify the initial inequalities in
	\eqref{eq3.6} and \eqref{eq3.7}.}

By Corollary~\ref{co2.6}, $v_0\le0$ and $v_*(-\infty)=0$.
	Since $\phi_0(-\infty)=1$, choose $A>0$ such that
	$v_*(z)\le\varepsilon\phi_0(z)/(2c_0)$ for $z\le-A$.
	As $\beta(R)\to0$ and $\phi_0(-A)<1$, fix $R_0>A$ sufficiently large that
	$\phi_0(-A)+\beta(R_0)\|v_*\|_\infty<1$.

	Take $H_-(T)=R_0$. By \eqref{eq3.4}, the choice of $A$ and the monotonicity of $\phi_0$, we have
	\[
	\max_{0\le r\le R_0}V_-(T,r)
	\le\max\left\{\phi_0(-R_0),\ \phi_0(-A)+\beta(R_0)\|v_*\|_\infty\right\}<1.
	\]
	Since $h(T)\to\infty$ and $u(T,\cdot)\to1$ uniformly on $[0,R_0]$,
	for all sufficiently large $T$ we have
	\[
	R_0<h(T),\quad V_-(T,r)\le u(T,r)\quad\text{for }0\le r\le R_0.
	\]

Next, take $H=H_+(T)=2h(T)$. For $0\le r\le h(T)$,
	we have $z=r-H\le-H/2$, so \eqref{eq2.28} gives
	$0\le1-\phi_0(z)\le CH^{-\eta}$ for some $\eta>1$.
	Since $v_*\ge0$, we obtain from \eqref{eq3.1},
	\eqref{eq3.4} and \eqref{eq3.2} that
	\[
	\begin{aligned}
		\frac{V_+(T,r)-u(T,r)}{\beta(H)}
		&\ge\frac{\varepsilon}{2c_0}\phi_0(z)
		-\frac{1-\phi_0(z)+|v_0(z)|/H+(M-1)e^{-\gamma T}}{\beta(H)}\\
		&\ge\frac{\varepsilon}{2c_0}\phi_0(-H/2)
		-C\left(H^{1-\eta}+\sup_{s\le-H/2}|v_0(s)|+He^{-\gamma T}\right)
		\longrightarrow\frac{\varepsilon}{2c_0}>0
	\end{aligned}
	\]
	as $T\to\infty$. Here we used $\eta>1$, $\phi_0(-\infty)=1$, $v_0(-\infty)=0$
	and $H/T\to2c_0$ by \eqref{eq1.6}.

Since $V_-(T,r)=0$ for $r\ge R_0$ and $u(T,r)=0$ for $r\ge h(T)$,
we have for all sufficiently large $T$
\[
 H_-(T)<h(T)<H_+(T),\quad
 V_-(T,r)\le u(T,r)\le V_+(T,r)\quad\text{for }r\ge0.
\]
Now we can use
the comparison principle of Du and Ni~\cite{ref4} to obtain \eqref{eq3.5}.
\end{proof}

\subsection{Proof of the higher-dimensional estimates}\label{sec3.2}
\begin{proposition}\label{pr3.3}
Suppose either \eqref{JNalpha} holds with $1<\alpha\le2$, or
\eqref{M2} holds. Then, for any fixed sufficiently large $t_0$,
\begin{equation}\label{eq3.15}
 c_0t-h(t)=\int_{t_0}^t\beta(c_0\tau)\,d\tau
 +o\left(\int_{t_0}^t\beta(c_0\tau)\,d\tau\right)
 \quad\text{as }t\to\infty.
\end{equation}
\end{proposition}
\begin{proof}
Fix $\varepsilon\in(0,1)$ and choose $T$ and $H_\pm$ as in the proof of
Lemma~\ref{le3.2}. Since $H_\pm'\ge c_0/2$, we have $H_\pm(t)\to\infty$.
Thus \eqref{eq3.3} gives $H_\pm'(t)\to c_0$ and hence $H_\pm(t)/t\to c_0$.
By \eqref{eq3.8},
\[
\left|\log\frac{\beta(H_\pm(t))}{\beta(c_0t)}\right|
=\left|\int_{c_0t}^{H_\pm(t)}\frac{\beta'(R)}{\beta(R)}\,dR\right|
\le C\left|\log\frac{H_\pm(t)}{c_0t}\right|\longrightarrow0.
\]
By \eqref{eq3.2},
$\int_{t_0}^t\beta(c_0\tau)\,d\tau\ge k_N\log(t/t_0)\to\infty$ as $t\to\infty$. Hence
\[
\lim_{t\to\infty}
\frac{\displaystyle\int_T^t\beta(H_\pm(\tau))\,d\tau}
     {\displaystyle\int_{t_0}^t\beta(c_0\tau)\,d\tau}
=\lim_{t\to\infty}\frac{\beta(H_\pm(t))}{\beta(c_0t)}=1.
\]
Integrating \eqref{eq3.3}, we obtain
\[
\begin{aligned}
c_0t-H_\pm(t)
&=c_0T-H_\pm(T)+(1\mp\varepsilon)\int_T^t\beta(H_\pm(\tau))\,d\tau\\
&=(1\mp\varepsilon+o(1))\int_{t_0}^t\beta(c_0\tau)\,d\tau.
\end{aligned}
\]
By \eqref{eq3.5},
\begingroup\postdisplaypenalty=10000
\[
1-\varepsilon\le\liminf_{t\to\infty}
\frac{c_0t-h(t)}{\int_{t_0}^t\beta(c_0\tau)\,d\tau}
\le\limsup_{t\to\infty}
\frac{c_0t-h(t)}{\int_{t_0}^t\beta(c_0\tau)\,d\tau}
\le1+\varepsilon.
\]
Letting $\varepsilon\downarrow0$ proves \eqref{eq3.15}.
\endgroup
\end{proof}

\begin{proof}[Proof of Theorem~\ref{tm1.2}\textup{(i)}]
For $1<\alpha\le2$, \eqref{eq2.3} and \eqref{eq3.2} give
$\beta(R)\sim R^{1-\alpha}$ as $R\to\infty$, since $R^{-1}\le R^{1-\alpha}$
for $R\ge1$.
It follows from \eqref{eq3.15} that, as $t\to\infty$,
\[
c_0t-h(t)
=(1+o(1))\int_{t_0}^t\beta(c_0\tau)\,d\tau
\sim\int_{t_0}^t\tau^{1-\alpha}\,d\tau
\sim\begin{cases}
t^{2-\alpha},&1<\alpha<2,\\
\log t,&\alpha=2,
\end{cases}
\]
which proves \eqref{eq1.11}.
\end{proof}

\begin{proof}[Proof of \eqref{eq1.12} and \eqref{eq1.14} for $N\ge2$]
Fix a sufficiently large $t_0$.
If \eqref{JNalphaLambda} holds with $1<\alpha<2$, then
\eqref{eq3.2} and \eqref{eq2.6} give
\[
 \lim_{R\to\infty}R^{\alpha-1}\beta(R)
 =\frac{\mu\lambda G_{N,\alpha}}{D_0}.
\]
Integration gives
\[
\int_{t_0}^t\beta(c_0\tau)\,d\tau
=\frac{\mu\lambda G_{N,\alpha}}
{(2-\alpha)c_0^{\alpha-1}D_0}\,t^{2-\alpha}+o(t^{2-\alpha}).
\]
Proposition~\ref{pr3.3} gives \eqref{eq1.12} for $1<\alpha<2$.

By \eqref{eq3.2},
$R\beta(R)=c_0k_N+R(\F_\infty[1]-\F_R[1])/D_0$.
Using $G_{N,2}=s_N/8$ in \eqref{eq2.6}
and recalling \eqref{eq2.4} and \eqref{eq1.20}, we obtain
\[
\lim_{R\to\infty}R\beta(R)=
\begin{cases}
\displaystyle c_0k_N+\frac{\mu\lambda s_N}{8D_0}=c_0K_{2,N},
&\text{if \eqref{JNalphaLambda} holds with $\alpha=2$},\\[5pt]
c_0k_N,&\text{if \eqref{M2} holds}.
\end{cases}
\]
{\postdisplaypenalty=10000
By \eqref{eq3.15},
\[
\lim_{t\to\infty}\frac{c_0t-h(t)}{\log t}
=\lim_{t\to\infty}\frac{\int_{t_0}^t\beta(c_0\tau)\,d\tau}{\log t}
=\lim_{t\to\infty}t\beta(c_0t)
=\frac1{c_0}\lim_{R\to\infty}R\beta(R).
\]
This proves \eqref{eq1.12} for $\alpha=2$ and \eqref{eq1.14}.}
\end{proof}

\subsection{Proof of the one-dimensional estimates}\label{sec3.3}
Let $(u,g,h)$ be a spreading solution of \eqref{eq1.2}, and assume
\eqref{JNalphaLambda} with $1<\alpha\le2$. Here $J_*=J$ and $v_0=G_0=k_1=0$.

We set $\beta(R)=(\F_\infty[1]-\F_R[1])/D_0$ for $R>0$.

\begin{proof}[Proof of Theorem~\ref{tm1.2}\textup{(ii)} for $N=1$]
{\bf Step 1.} \textit{We first estimate $\beta$, $A_R$ and $\F_R$.}
By \eqref{eq2.46},
\[
\lim_{R\to\infty}R^{\alpha-1}\beta(R)
=\frac{2^{1-\alpha}\mu\lambda}{\alpha(\alpha-1)D_0}.
\]
Thus $\beta(R)\to0$ and
$\beta(R)\ge cR^{1-\alpha}\ge c/R$ for all large $R$.
Moreover, \eqref{eq2.48} gives $\beta\in C^1((0,\infty))$ and,
in view of \eqref{JNalphaLambda},
\[
|\beta'(R)|=\frac{2\mu}{D_0}\int_{2R}^\infty J(y)\,dy
\le CR^{-\alpha}\le\frac{C\beta(R)}R.
\]
Fix $1<\eta<\alpha$. Then $\int_0^\infty z^\eta J(z)\,dz<\infty$.
By Corollary~\ref{co2.6}, $v_*\in (C\cap L^\infty)((-\infty, 0])$ and $v_*(0)=v_*(-\infty)=0$.
Applying \eqref{eq2.15} and \eqref{eq2.16} to $v_*$
and using \eqref{eq2.45} for $\phi_0$, we obtain, as $R\to\infty$,
\[
|\F_R[\phi_0]-c_0+D_0\beta(R)|\le CR^{-\eta}=o(\beta(R)),\quad
\F_R[v_*]\longrightarrow\F_\infty[v_*],\]
\[\sup_{-R\le z\le0}\bigl(|A_R[\phi_0](z)-A_*[\phi_0](z)|
+\beta(R)|A_R[v_*](z)-A_*[v_*](z)|\bigr)
\le CR^{-\eta}+\beta(R)o(1)=o(\beta(R)).
\]

\Needspace{6\baselineskip}
\noindent{\bf Step 2.} \textit{We construct the upper and lower solutions.}
Fix $0<\varepsilon<1$. By Step~1, for any $T>0$ and all sufficiently large $H_\pm(T)$,
\eqref{eq3.3} has a unique solution on $[T,\infty)$ with
$c_0/2\le H_\pm'(t)\le c_0$.
For $t\ge T$ and $|x|\le H_\pm(t)$, define $V_\pm(t,x)$ by
\eqref{eq3.4} with $r=|x|$ and $v_0=0$.
Set $V_\pm(t,x)=0$ for $|x|>H_\pm(t)$.
Since $|v_*|\le C\phi_0$ by Corollary~\ref{co2.6} and $\beta(R)\to0$ as $R\to\infty$,
we have $0\le V_\pm(t,x)\le2$ for $t\ge T$ and $x\in\R$.
As $\phi_0(0)=v_*(0)=0$,
\[
 V_\pm(t,-H_\pm(t))=V_\pm(t,H_\pm(t))=0\quad\text{for }t\ge T,\quad
 V_\pm\in C([T,\infty)\times\R).
\]

Write $H=H_\pm(t)$ and $z=|x|-H$. For $t>T$ and $|x|<H$,
we use $H+z=|x|$ and the formula for $A_H$ in Subsection~\ref{sec2.4} to obtain
\[
\begin{aligned}
 &d\int_{-H}^H J(x-y)V_\pm(t,y)\,dy-dV_\pm(t,x)\\
 =\;&d\left(1\pm\frac{\varepsilon\beta(H)}{2c_0}\right)
 \bigl(A_H[\phi_0](z)-\phi_0(z)\bigr)+d\beta(H)\bigl(A_H[v_*](z)-v_*(z)\bigr).
\end{aligned}
\]
Here we used the evenness of $J$ and $V_\pm(t,\cdot)$ for $x<0$.
For $t>T$ and $|x|<H$, \eqref{eq3.10} and
\eqref{eq3.12} hold with $r=|x|$ and $v_0=0$.
Using the estimates in Step~1 and arguing as in the proof of
\eqref{eq3.13}, we deduce from \eqref{eq3.14} that
\[
 \pm\left[(V_\pm)_t(t,x)-d\int_{-H}^H J(x-y)V_\pm(t,y)\,dy
 +dV_\pm(t,x)-f(V_\pm(t,x))\right]>0.
\]

By symmetry and the estimates in Step~1, \eqref{eq1.19} and
\eqref{eq3.3} give, for $t\ge T$,
\[
\begin{aligned}
 &{\mp}\left[(-H_\pm)'(t)+\mu\int_{-H}^H V_\pm(t,x)\int_{-\infty}^{-H}J(x-y)\,dy\,dx\right]\\
 =\;&{\pm}\left[H_\pm'(t)-\mu\int_{-H}^H V_\pm(t,x)\int_H^\infty J(x-y)\,dy\,dx\right]\\
 =\;&{\pm}\left[H_\pm'(t)-\left(1\pm\frac{\varepsilon\beta(H)}{2c_0}\right)
 \F_H[\phi_0]-\beta(H)\F_H[v_*]\right]
 =\frac\varepsilon2\beta(H)+o(\beta(H))>0.
\end{aligned}
\]

\Needspace{5\baselineskip}
\noindent{\bf Step 3.} \textit{We apply the comparison principle.}
As in Step~4 of the proof of Lemma~\ref{le3.2}, fix $H_-(T)=R_0$
independently of $T$ so that $\max_{|x|\le R_0}V_-(T,x)<1$.
Since spreading occurs, $u(T,\cdot)\to1$ uniformly on $[-R_0,R_0]$.
Hence for all sufficiently large $T$,
\[
 [-R_0,R_0]\subset(g(T),h(T)),\quad V_-(T,x)\le u(T,x)\quad\text{for }|x|\le R_0.
\]

 Next, take $H=H_+(T)=2\max\{h(T),-g(T)\}$. Then
$[g(T),h(T)]\subseteq[-H/2,H/2]$ and $H/T\to2c_0$
as $T\to\infty$.
By \eqref{eq2.28} and Step~1, we know
$1-\phi_0(-H/2)+e^{-\gamma T}\le CH^{-\eta}=o(\beta(H))$ as $T\to\infty$.
Since $\phi_0$ is decreasing and $v_*\ge0$, it follows from \eqref{eq3.4}
and \eqref{eq3.1} that for all sufficiently large $T$ and $g(T)\le x\le h(T)$,
\[
 V_+(T,x)\ge\left(1+\frac{\varepsilon\beta(H)}{2c_0}\right)\phi_0(-H/2)
 \ge1+\frac{\varepsilon\beta(H)}{4c_0}\ge1+(M-1)e^{-\gamma T}\ge u(T,x).
\]
By the comparison principle of Cao et al.~\cite{ref:free-boundary}, we have for $t\ge T$
\begin{equation}\label{eq3.16}
H_-(t)\le h(t)\le H_+(t),\quad H_-(t)\le-g(t)\le H_+(t).
\end{equation}
As in the proof of Proposition~\ref{pr3.3},
$H_\pm(t)/t\to c_0$ as $t\to\infty$.
In view of Step~1 and \eqref{eq1.20}, integration of
\eqref{eq3.3} gives
\[
\begin{aligned}
 c_0t-H_\pm(t)
 &=c_0T-H_\pm(T)+(1\mp\varepsilon)\int_T^t\beta(H_\pm(s))\,ds\\
 &=(1\mp\varepsilon+o(1))
 \begin{cases}
 K_{\alpha,1}t^{2-\alpha},&1<\alpha<2,\\
 K_{2,1}\log t,&\alpha=2.
 \end{cases}
\end{aligned}
\]
By \eqref{eq3.16}, letting first $t\to\infty$
and then $\varepsilon\downarrow0$ gives \eqref{eq1.12} for $h$ and $-g$.
\end{proof}

\subsection{An example}
\begin{proposition}\label{pr3.4}
Let $N\ge2$ and $1<\alpha\le2$. There exists an eventually strictly
decreasing kernel $J$ satisfying \eqref{J} and \eqref{JNalpha}.
For this kernel and $f(u)=u(1-u)$, there is a spreading solution for which
the quotient
\[
(c_0t-h(t))/t^{2-\alpha},\ 1<\alpha<2,\quad
(c_0t-h(t))/\log t,\ \alpha=2,
\]
has no limit as $t\to\infty$.
\end{proposition}

\begin{proof}
\noindent\textbf{Step 1.}
Suppose that $J$ satisfies \eqref{J} and \eqref{JNalpha} with $1<\alpha\le2$.
When spreading occurs, we can apply \eqref{eq3.15} with any fixed sufficiently large $t_0$.
Substituting for $\beta$ from \eqref{eq3.2} and setting $R=c_0\tau$, we obtain
\[
\begin{aligned}
 \frac{c_0t-h(t)}{t^{2-\alpha}}
 &=(1+o(1))\left[\frac{1}{c_0D_0t^{2-\alpha}}\int_{c_0t_0}^{c_0t}
 (\F_\infty[1]-\F_R[1])\,dR
 +k_N\frac{\log(t/t_0)}{t^{2-\alpha}}\right]
 &&\text{if }1<\alpha<2,\\
 \frac{c_0t-h(t)}{\log t}
 &=(1+o(1))\left[\frac{1}{c_0D_0\log t}\int_{c_0t_0}^{c_0t}
 (\F_\infty[1]-\F_R[1])\,dR
 +k_N\frac{\log(t/t_0)}{\log t}\right]
 &&\text{if }\alpha=2.
\end{aligned}
\]
By \eqref{eq2.3},
\[
 \int_{c_0t_0}^{c_0t}\bigl(\F_\infty[1]-\F_R[1]\bigr)\,dR
 \le C\int_{c_0t_0}^{c_0t}R^{1-\alpha}\,dR
 =\begin{cases}
 O(t^{2-\alpha}),&1<\alpha<2,\\
 O(\log t),&\alpha=2.
 \end{cases}
\]
Since $k_N\log(t/t_0)=o(t^{2-\alpha})$ for $1<\alpha<2$ and $k_N\log(t/t_0)/\log t\to k_N$, we obtain
\[
\left\{\begin{aligned}
&\frac{c_0t-h(t)}{t^{2-\alpha}}
 =\frac{1}{c_0D_0t^{2-\alpha}}\int_{c_0t_0}^{c_0t}
 (\F_\infty[1]-\F_R[1])\,dR+o(1),
 &&1<\alpha<2,\\
&\frac{c_0t-h(t)}{\log t}
 =k_N+\frac{1}{c_0D_0\log t}\int_{c_0t_0}^{c_0t}
 (\F_\infty[1]-\F_R[1])\,dR+o(1),
 &&\alpha=2.
\end{aligned}\right.
\]
By \eqref{eq2.11}, once $N$ and $\mu$ are fixed,
$\F_\infty[1]-\F_R[1]$ depends only on $J$.
Thus it suffices to construct an eventually strictly decreasing kernel $J$ satisfying
\eqref{J} and \eqref{JNalpha} for which
\[
 \frac1{t^{2-\alpha}}\int_{c_0t_0}^{c_0t}\bigl(\F_\infty[1]-\F_R[1]\bigr)\,dR\quad(1<\alpha<2)
 \quad\text{or}\quad
 \frac1{\log t}\int_{c_0t_0}^{c_0t}\bigl(\F_\infty[1]-\F_R[1]\bigr)\,dR\quad(\alpha=2)
\]
has no limit as $t\to\infty$.

\smallskip
\noindent\textbf{Step 2.}
We shall take $J(r)=r^{-N-\alpha}a(r)$ for large $r$ and show in Step~3 that
\[
 \F_\infty[1]-\F_R[1]=R^{1-\alpha}[\mu G_{N,\alpha}a(R)+o(1)].
\]
To ensure that
\[
 \frac1{t^{2-\alpha}}\int_{c_0t_0}^{c_0t} R^{1-\alpha}a(R)\,dR\quad (1<\alpha<2)
 \qquad\text{or}\qquad
 \frac1{\log t}\int_{c_0t_0}^{c_0t}\frac{a(R)}R\,dR\quad (\alpha=2)
\]
has no limit as $t\to\infty$, we take
\[
 a(r)=1+\tfrac12\sin(\log\log r),\quad r>e.
\]
Since $\tfrac12\le a(r)\le\tfrac32$, we can choose $R_0>e$ so large that
$s_N\int_{R_0}^\infty r^{-1-\alpha}a(r)\,dr<1$.
As in the definition of $\widehat J_\ell$ in \eqref{eq2.31} with $\ell=R_0$, we set
\begin{equation}\label{eq3.17}
J(r)=
\begin{cases}
(r/R_0-1)r^{-N-\alpha}a(r),& R_0\le r<2R_0,\\
r^{-N-\alpha}a(r),&r\ge2R_0.
\end{cases}
\end{equation}
By the choice of $R_0$, we can extend $J$ to a nonnegative continuous function on
$[0,\infty)$ with $J(0)>0$ and $s_N\int_0^\infty r^{N-1}J(r)\,dr=1$.

By construction, $J$ satisfies \eqref{J} and \eqref{JNalpha}.
Moreover,
\[
 |ra'(r)|\le\frac1{2\log r},\quad
 J'(r)=r^{-N-\alpha-1}
 \bigl[-(N+\alpha)a(r)+ra'(r)\bigr]<0
\]
for all sufficiently large $r$.

\smallskip
\noindent\textbf{Step 3.}
Let $D_N$ be given by \eqref{eq2.8}. For $R\ge2R_0$, setting $r=Rs$ in \eqref{eq2.11} and using the integral formula for
$G_{N,\alpha}$ in the proof of Proposition~\ref{pr2.1}\textup{(v)}, we obtain
\[
\frac{R^{\alpha-1}}\mu\bigl(\F_\infty[1]-\F_R[1]\bigr)-G_{N,\alpha}a(R)
=\int_0^\infty
\bigl[(Rs)^{N+\alpha}J(Rs)-a(R)\bigr]
s^{-1-\alpha}\bigl[\omega_{N-1}s-D_N(s)\bigr]\,ds.
\]
The function $r^{N+\alpha}J(r)$ is bounded by \eqref{J} and \eqref{eq3.17}.
For each fixed $s>0$ and $R\ge 2R_0/s$, we have
\[
 \big|(Rs)^{N+\alpha}J(Rs)-a(R)\big|
 =|a(Rs)-a(R)|
 \le\frac12\left|\log\left(1+\frac{\log s}{\log R}\right)\right|\to0
 \quad\text{as }R\to\infty.
\]
Since $s^{-1-\alpha}[\omega_{N-1}s-D_N(s)]$ is nonnegative with integral
$G_{N,\alpha}$ on $(0,\infty)$, we can apply the dominated convergence theorem to obtain
\begin{equation}\label{eq3.18}
 R^{\alpha-1}\bigl(\F_\infty[1]-\F_R[1]\bigr)=\mu G_{N,\alpha}a(R)+o(1).
\end{equation}

\smallskip
\noindent\textbf{Step 4.}
For $f(u)=u(1-u)$, we choose $h_0$ sufficiently large to ensure that spreading
occurs \cite{ref4}.
Fix $t_0$ as in Step~1 with $c_0t_0\ge2R_0$. It follows from \eqref{eq3.18} that
\[
 \int_{c_0t_0}^{c_0t}\bigl(\F_\infty[1]-\F_R[1]\bigr)\,dR
 =\mu G_{N,\alpha}\int_{c_0t_0}^{c_0t}R^{1-\alpha}a(R)\,dR
 +\begin{cases}
 o(t^{2-\alpha}),&1<\alpha<2,\\
 o(\log t),&\alpha=2.
 \end{cases}
\]

Suppose first that $1<\alpha<2$. Since $R^{2-\alpha}a'(R)=o(R^{1-\alpha})$ as $R\to\infty$, integration by parts gives
\begin{align*}
 \int_{c_0t_0}^{c_0t} R^{1-\alpha}a(R)\,dR
 &=\frac{(c_0t)^{2-\alpha}a(c_0t)}{2-\alpha}
 -\frac1{2-\alpha}\int_{c_0t_0}^{c_0t} R^{2-\alpha}a'(R)\,dR+O(1)\\*
 &=\frac{(c_0t)^{2-\alpha}a(c_0t)}{2-\alpha}+o(t^{2-\alpha}).
\end{align*}
Since $a(c_0t)-a(t)\to0$, it follows from Step~1 that
\begin{equation}\label{eq3.19}
 \frac{c_0t-h(t)}{t^{2-\alpha}}
 =\frac{\mu G_{N,\alpha}}{(2-\alpha)c_0^{\alpha-1}D_0}
 [1+\tfrac12\sin(\log\log t)]+o(1).
\end{equation}

For $\alpha=2$, the change of variables $s=\log R$ gives
\[
\begin{aligned}
 \int_{c_0t_0}^{c_0t}\frac{a(R)}R\,dR
 &=\log\frac{t}{t_0}+\frac12\int_{\log(c_0t_0)}^{\log(c_0t)}\sin(\log s)\,ds\\
 &=\log t+\frac{\log(c_0t)}4
 \bigl[\sin(\log\log(c_0t))-\cos(\log\log(c_0t))\bigr]+O(1).
\end{aligned}
\]
Since $G_{N,2}=s_N/8$ and $\log\log(c_0t)-\log\log t\to0$, Step~1 gives
\begin{equation}\label{eq3.20}
 \frac{c_0t-h(t)}{\log t}
 =k_N+\frac{\mu s_N}{8c_0D_0}
 \left(1+\tfrac14[\sin(\log\log t)-\cos(\log\log t)]\right)+o(1).
\end{equation}
It follows from \eqref{eq3.19} and \eqref{eq3.20} that in either case the quotient
has no limit as $t\to\infty$.
\end{proof}

\section{Accelerated spreading}\label{sec4}
Assume \eqref{JNalphaLambda} with $0<\alpha\le1$ and $N\ge2$.
We prove $h'(t)/\F_{h(t)}[1]\to1$ and then integrate the boundary speed
to obtain \eqref{eq1.9}.

\subsection{Uniform convergence to 1 away from the boundary}
\begin{lemma}\label{le4.1}
There exists a constant $C_*>0$ such that
\begin{equation}\label{eq4.1}
\lim_{t\to\infty}\sup_{0\le r\le h(t)-w(t)}|u(t,r)-1|=0,
\end{equation}
where $w(t)=C_*\F_{h(t)}[1]\log(2+h(t))$.
\end{lemma}
\begin{proof}
By \eqref{eq3.1}, it suffices to prove that
\[
\liminf_{t\to\infty}\inf_{|x|\le h(t)-w(t)}u(t,x)\ge1.
\]
Choose $m_f>0$ such that $f(v)\ge m_fv(1-v)$ for $0\le v\le1$,
and take $C_*>4M(N+\alpha+1)/m_f$, where $M$ is given in Lemma~\ref{le3.1}.
For large $t$, set
\[
k(t)=t-\frac{2(N+\alpha+1)}{m_f}\log(2+h(t)),\quad \ell=\frac{w(t)}2.
\]
The estimates in Subsection~\ref{sec1.2} give
\begin{equation}\label{eq4.2}
\lim_{t\to\infty}\frac{\log h(t)}{\log t}=\frac1\alpha.
\end{equation}
Thus $k(t)\to\infty$ as $t\to\infty$. Moreover, by \eqref{eq2.5},
$w(t)\to\infty$ and $w(t)/h(t)\to0$.
Fix any $x$ with $|x|\le h(t)-w(t)$. We construct a lower solution
on the fixed ball $B_\ell(x)$.

\smallskip
\noindent{\bf Step 1.} \textit{We prove that there exists $C_0>0$, independent of $t$ and $y$,
such that for all large $t$,}
\begin{equation}\label{eq4.3}
u(k(t)+1,y)\ge C_0(2+h(t))^{-N-\alpha}\quad\text{for }y\in B_{h(k(t))}.
\end{equation}
Since $h$ is increasing, Proposition~\ref{pr2.1} implies that
$\F_{h(s)}[1]$ is nondecreasing in $s$. By the free boundary condition in
\eqref{eq1.1} and \eqref{eq3.1}, we have
\[
h'(s)\le M\F_{h(s)}[1]\le M\F_{h(t)}[1]\quad\text{for }k(t)\le s\le t.
\]
By the choice of $C_*$ and $k(t)$,
\[
h(t)-h(k(t))\le M(t-k(t))\F_{h(t)}[1]<\frac{w(t)}2.
\]
Thus $|x|+\ell\le h(t)-w(t)/2<h(k(t))$, so $\overline{B_\ell(x)}\subset B_{h(k(t))}$.

By \eqref{JNalphaLambda}, there exist $K,c>0$ such that
$J(z)\ge c|z|^{-N-\alpha}$ for $|z|\ge K$.
Since $k(t)\to\infty$, it follows from \eqref{eq1.5} that for all large $t$,
$u(s,z)\ge1/2$ for $s\ge k(t)$ and $z\in B_{2K}$.
For $y\in B_{h(k(t))}$ and $z\in B_{2K}\setminus B_K(y)$, we have
$K\le |y-z|\le h(t)+2K$.
Moreover, $-du+f(u)\ge-Cu$ for some $C>0$, by \eqref{eq3.1} and $f(0)=0$.
Hence, for $k(t)\le s\le k(t)+1$ and $y\in B_{h(k(t))}$, \eqref{eq1.1} gives
\[
\begin{aligned}
u_s(s,y)+Cu(s,y)
&\ge d\int_{B_{h(s)}}J(y-z)u(s,z)\,dz\\
&\ge\frac d2\int_{B_{2K}\setminus B_K(y)}J(y-z)\,dz\\
&\ge\frac{cd}{2}\bigl(|B_{2K}|-|B_K|\bigr)(h(t)+2K)^{-N-\alpha}.
\end{aligned}
\]
Multiplying by $e^{Cs}$ and integrating from $k(t)$ to $k(t)+1$, we obtain, using $u(k(t),y)\ge0$,
\[
\begin{aligned}
u(k(t)+1,y)
&\ge\frac{cd}{2}\bigl(|B_{2K}|-|B_K|\bigr)(h(t)+2K)^{-N-\alpha}
\int_{k(t)}^{k(t)+1}e^{-C(k(t)+1-s)}\,ds\\
&=\frac{cd(1-e^{-C})}{2C}\bigl(|B_{2K}|-|B_K|\bigr)(h(t)+2K)^{-N-\alpha}.
\end{aligned}
\]
Since $K$ is fixed, \eqref{eq4.3} follows.

\smallskip
\noindent{\bf Step 2.} \textit{We construct a lower solution in $B_\ell(x)$ for $k(t)+1\le s\le t$.}
In view of \eqref{eq4.3}, let $\theta$ solve
\[
\left\{\begin{aligned}
&\theta'(s)=\frac{m_f}{2}\theta(s)(1-\theta(s)),\quad k(t)+1<s\le t,\\
&\theta(k(t)+1)=C_0(2+h(t))^{-N-\alpha}.
\end{aligned}\right.
\]
For large $t$, $0<\theta(k(t)+1)<1$, so $0<\theta(s)<1$ for $k(t)+1\le s\le t$.
The choice of $k(t)$ ensures that
\[
\frac{1-\theta(t)}{\theta(t)}
=\left[\frac{(2+h(t))^{N+\alpha}}{C_0}-1\right]e^{-m_f(t-k(t)-1)/2}
\le\frac{e^{m_f/2}}{C_0(2+h(t))}\longrightarrow0.
\]

Du and Ni~\cite{ref4} proved that for all sufficiently large $\ell$ the equation
\[
d\int_{B_\ell}J(y-z)\psi_\ell(z)\,dz-d\psi_\ell(y)
+\frac{m_f}{2}\psi_\ell(y)(1-\psi_\ell(y))=0\quad\text{for }y\in B_\ell
\]
has a unique positive solution $\psi_\ell\in C(\overline B_\ell)$ satisfying
$0<\psi_\ell\le1$ on $\overline B_\ell$ and $\psi_\ell(0)\to1$ as $\ell\to\infty$.

For $k(t)+1\le s\le t$ and $y\in\overline{B_\ell(x)}$, set
\[
v(s,y)=\theta(s)\psi_\ell(y-x).
\]
By Step~1 and \eqref{eq4.3},
\[
v(k(t)+1,y)\le\theta(k(t)+1)\le u(k(t)+1,y)
\quad\text{for }y\in\overline{B_\ell(x)}.
\]
For $k(t)+1<s\le t$ and $y\in B_\ell(x)$, using the equations for $\psi_\ell$ and $\theta$
and the fact that $v(s,y)\le\min\{\theta(s),\psi_\ell(y-x)\}$, we obtain
\[
\begin{aligned}
&d\int_{B_\ell(x)}J(y-z)v(s,z)\,dz-dv(s,y)+f(v(s,y))-v_s(s,y)\\
=\;&f(v(s,y))-\frac{m_f}{2}v(s,y)[2-\psi_\ell(y-x)-\theta(s)]\\
\ge\;&f(v(s,y))-m_fv(s,y)[1-v(s,y)]\ge0.
\end{aligned}
\]
Since $u\ge0$ and $B_\ell(x)\subset B_{h(s)}$ by Step~1, \eqref{eq1.1} gives
\[
u_s(s,y)\ge d\int_{B_\ell(x)}J(y-z)u(s,z)\,dz-du(s,y)+f(u(s,y)),
\quad k(t)+1<s\le t,\quad y\in B_\ell(x).
\]
By the comparison principle, $u(t,x)\ge v(t,x)=\theta(t)\psi_\ell(0)$.
Since $x$ was arbitrary and $\ell=w(t)/2\to\infty$ as $t\to\infty$, we obtain
\[
\inf_{|x|\le h(t)-w(t)}u(t,x)\ge\theta(t)\psi_\ell(0)\longrightarrow1.
\]
Together with \eqref{eq3.1}, this proves \eqref{eq4.1}.
\end{proof}

\subsection{Proof of Theorem~\ref{tm1.1}}
Let $w(t)$ be as in Lemma~\ref{le4.1}.
For $x\in B_{h(t)}$, it follows from \eqref{JNalphaLambda} and the boundedness of $J$ that
\[
\int_{B_{h(t)}^c}J(x-y)\,dy\le\int_{|z|\ge h(t)-|x|}J(z)\,dz
\le C(1+h(t)-|x|)^{-\alpha}.
\]
Recalling \eqref{eq2.1} and using \eqref{eq3.1} and
\eqref{eq4.1} in the free boundary condition, we obtain
\[
\begin{aligned}
|h'(t)-\F_{h(t)}[1]|
&\le\F_{h(t)}[1]\sup_{0\le r\le h(t)-w(t)}|u(t,r)-1|+C\int_{h(t)-w(t)}^{h(t)}\left(\frac{r}{h(t)}\right)^{N-1}(1+h(t)-r)^{-\alpha}\,dr\\
&\le o(\F_{h(t)}[1])+C\int_0^{w(t)}(1+s)^{-\alpha}\,ds.
\end{aligned}
\]
By \eqref{eq2.5}, $w(t)=O(h(t)^{1-\alpha}\log h(t))$ for $0<\alpha<1$
and $w(t)=O((\log h(t))^2)$ for $\alpha=1$. Hence
\[
\frac1{\F_{h(t)}[1]}\int_0^{w(t)}(1+s)^{-\alpha}\,ds
\le\begin{cases}
C(w(t)/h(t))^{1-\alpha},&0<\alpha<1,\\[3pt]
\displaystyle C\frac{\log(1+w(t))}{\log h(t)},&\alpha=1
\end{cases}
\longrightarrow0.
\]
Consequently,
\begin{equation}\label{eq4.4}
\lim_{t\to\infty}\frac{h'(t)}{\F_{h(t)}[1]}=1.
\end{equation}
For $0<\alpha<1$, it follows from \eqref{eq2.5} and
\eqref{eq4.4} that
\[
\frac{d}{dt}h(t)^\alpha
=\alpha h(t)^{\alpha-1}h'(t)\longrightarrow\alpha\mu\lambda A_{N,\alpha}.
\]
For $\alpha=1$, we also use \eqref{eq4.2} to obtain
\[
\frac{h'(t)}{\log t}
=\frac{h'(t)}{\log h(t)}\frac{\log h(t)}{\log t}
\longrightarrow\mu\lambda\omega_{N-1}.
\]
Integration gives \eqref{eq1.9} in both cases.\qed

\section{Completion of the proof of Theorem~\ref{tm1.3}}\label{sec5}

Since \eqref{eq1.14} was proved in Subsection~\ref{sec3.2},
it remains to prove \eqref{eq1.13} and \eqref{eq1.15}.

\subsection{A trapping argument}
Assume \eqref{M1}. For convenience of notation, 
for $N=1$, we take $x_1=x$,  $e_1=1$ and define $k_N=0$. Then for $N\geq 1$, define $K(t):=c_0t-k_N\log t$ for $t>1$, and
\begin{equation}\label{eq5.1}
\mathcal S:=\left\{\xi\in\R\,\middle|\,
\begin{aligned}
&\limsup_{t\to\infty}\,[h(t)-K(t)-\xi]\le 0,\\
&\limsup_{t\to\infty}\,\sup_{x\in\R^N}
\bigl[u(t,x)-\phi_0(x_1-K(t)-\xi)\bigr]\le0.
\end{aligned}
\right\}.
\end{equation}
Here $(c_0,\phi_0)$ is the unique solution pair of the semi-wave problem
\eqref{eq1.3} with $J$ replaced by $J_*$.

Moreover, for $\varepsilon>0$, define
\[
\mathcal S(\varepsilon):=\left\{\xi\in\R\,\middle|\,
\begin{aligned} &\mbox{There exists a sequence $t_n\to+\infty$ as $n\to\infty$ such that for  all large $n$,}\\[2mm]
&h(t_n)-K(t_n)-\xi\le 0,\ 
\ \ \sup_{x\in\R^N}
\bigl[u(t_n,x)-(1+\varepsilon)\phi_0(x_1-K(t_n)-\xi)\bigr]\le0.
\end{aligned}
\right\}.
\]
Clearly 
\[
\mbox{$\xi\in\mathcal S \implies\xi+\delta\in \mathcal S(\varepsilon)$ for every $\delta>0$ and $\varepsilon>0$.}
\]

\begin{lemma}\label{le5.1}
Suppose that $\mathcal S\ne\varnothing$ and $\liminf_{t\to\infty}[h(t)-K(t)]>-\infty$.
Assume further that there exist $C^*>0$ and $\varepsilon_*>0$ such that $\mathcal S$ possesses the following \underline{trapping} property:
\begin{equation}\label{eq5.2}
\xi\in\mathcal S(\varepsilon) \ \mbox{and }\ \varepsilon\in (0, \varepsilon_*]\Longrightarrow\ \xi+C^*\varepsilon\in\mathcal S.
\end{equation}
Then
\[
\lim_{t\to\infty}[h(t)-K(t)]=\min\mathcal S\in\R.
\]
\end{lemma}

\begin{proof}
Let $\xi_*=\inf\mathcal S$. Then $\xi_*=\lim_{n\to\infty}\xi_n$ along some sequence $\xi_n\in\mathcal S$.
By \eqref{eq5.1} and the assumptions of the lemma,
\[\begin{cases}
-\infty<\liminf_{t\to\infty}[h(t)-K(t)]
\le\limsup_{t\to\infty}[h(t)-K(t)]\le\xi_n,\\[2mm]
\limsup_{t\to\infty}\,\sup_{x\in\R^N}
\bigl[u(t,x)-\phi_0(x_1-K(t)-\xi_n)\bigr]
\le 0.
\end{cases}
\]
Thus by the Lipschitz continuity of $\phi_0$, we can let $n\to\infty$ to obtain
 $\xi_*\in\mathcal S$ and hence $\xi_*=\min\mathcal S$.

Suppose for contradiction that $\liminf_{t\to\infty}[h(t)-K(t)]<\xi_*$. Then there exist $\delta>0$
and a sequence $t_n\to\infty$ such that
\begin{equation}\label{eq5.3}
h(t_n)-K(t_n)\le\xi_*-2\delta.
\end{equation}
We shall use \eqref{eq5.2} to find an element of $\mathcal S$ smaller than $\xi_*$, reaching the desired contradiction.

For $-\delta/(4c_0)\le s\le0$ and $x\in\R^N$, set
\[
u_n(s,x)=u(t_n+s,x+(K(t_n)+\xi_*)e_1),\quad
w_n(s,x)=\phi_0(x_1-c_0s)-u_n(s,x).
\]

\smallskip
\noindent\textbf{Step 1.} \textit{We show that for each $M>2\delta$, there exists $a_M>0$ such that, for all large $n$,}
\begin{equation}\label{eq5.4}
w_n(0,x)=\phi_0(x_1)-u_n(0,x)\ge a_M\quad\text{for }x\in\R^N\text{ with }-M\le x_1\le-\delta/2.
\end{equation}

Since $t_n-\delta/(4c_0)\to\infty$ and $K(t_n+s)-K(t_n)-c_0s=-k_N\log(1+s/t_n)\to0$ uniformly in $s\in [-\delta/(4c_0),0]$,
\eqref{eq5.1} with $\xi=\xi_*$ and the Lipschitz continuity of $\phi_0$ give, for some $\eta_n>0$ with $\eta_n\to0$,
\[
u_n(s,x)\le\phi_0(x_1+K(t_n)-K(t_n+s))+\eta_n/2
\le\phi_0(x_1-c_0s)+\eta_n.
\]
Thus
\begin{equation}\label{eq5.6}
w_n(s,x)\ge-\eta_n\quad\text{for }(s,x)\in[-\delta/(4c_0),0]\times\R^N.
\end{equation}

Fix $x\in\R^N$ with $x_1\le-\delta/2$. Then $x_1-c_0s\le-\delta/4$.
The definition of $J_*$ and \eqref{eq1.3} give
\begin{equation}\label{eq5.7}
\begin{aligned}
&\partial_s\phi_0(x_1-c_0s)+d\phi_0(x_1-c_0s)-f(\phi_0(x_1-c_0s))=d\int_{-\infty}^0J_*(x_1-c_0s-z)\phi_0(z)\,dz\\
=\;&d\int_{-\infty}^{c_0s}J_*(x_1-y_1)\phi_0(y_1-c_0s)\,dy_1=d\int_{-\infty}^{\infty}J_*(x_1-y_1)\phi_0(y_1-c_0s)\,dy_1\\
=\;& d\int_{\R^N}J(x-y)\phi_0(y_1-c_0s)\,dy.
\end{aligned}
\end{equation}

From the equation of $u$ we obtain,  for $ x+(K(t_n)+\xi_*)e_1<h(t_n+s)$,
\[
(u_n)_s(s,x)+du_n(s,x)-f(u_n(s,x))
= d\int_{\R^N}J(x-y)u_n(s,y)\,dy.
\]
Since $f(0)=0$ and $J\ge0$, we have,  for $ x+(K(t_n)+\xi_*)e_1\geq h(t_n+s)$,
\[
(u_n)_s(s,x)+du_n(s,x)-f(u_n(s,x))=0
\le d\int_{\R^N}J(x-y)u_n(s,y)\,dy.
\]
From these and \eqref{eq5.7} we obtain
\begin{equation}\label{eq5.8}
\begin{aligned}
(w_n)_s(s,x)&\ge d\int_{\R^N}J(x-y)w_n(s,y)\,dy-dw_n(s,x)
+f(\phi_0(x_1-c_0s))-f(u_n(s,x))\\
&=d\int_{\R^N}J(x-y)w_n(s,y)\,dy+b_n(s,x)w_n(s,x),
\end{aligned}
\end{equation}
where $b_n=-d+\int_0^1 f'(u_n+\lambda w_n)\,d\lambda$.
By \eqref{eq3.1}, $|b_n(s,x)|\le C$ independently of $n,s,x$.

For $-\delta\le x_1\le-\delta/2$, \eqref{eq5.3} and the known fact $h(t)/t\to c_0$ as $t\to\infty$ give, for all large $n$,
\[
\mbox{$x_1+K(t_n)+\xi_*\ge h(t_n)+\delta>h(t_n+s)$ and hence
 $u_n(s,x)=0$.}
 \]
  Thus, since $x_1-c_0s\le-\delta/4$, we have, for all large $n$,
\[w_n(s,x)=\phi_0(x_1-c_0s)\ge\phi_0(-\delta/4)>0
\quad\text{for }-\delta/(4c_0)\le s\le0,\ -\delta\le x_1\le-\delta/2.
\]
In other words, we have
\begin{equation}\label{eq5.9}
w_n(s,x)\ge a_1\quad\text{for }-\theta_1\le s\le0,\quad -L_1\le x_1\le-\delta/2
\quad\text{and all large }n,
\end{equation}
with
\[
a_1:=\phi_0(-\delta/4),\ \theta_1:=\delta/(4c_0),\ L_1:=\delta.
\]

Since $J$ is continuous and $J(0)>0$, we may fix $0<\rho<\delta/4$ such that
$\kappa:=\int_{\{\rho\le z_1\le2\rho\}}J(z)\,dz>0$.
Let $-L_1-\rho\le x_1\le-L_1$. If $\rho\le y_1-x_1\le2\rho$, then
$-L_1\le y_1\le-L_1+2\rho\le-\delta/2$.
Since $J$ is radial and $\int_{\R^N}J(z)\,dz=1$, \eqref{eq5.6} and \eqref{eq5.9} give, for $-\theta_1\le s\le0$ and all large $n$,
\[
\int_{\R^N}J(x-y)w_n(s,y)\,dy
\ge a_1\int_{\{\rho\le y_1-x_1\le2\rho\}}J(x-y)\,dy-(1-\kappa)\eta_n
\ge\kappa a_1-\eta_n>0.
\]
Multiplying \eqref{eq5.8} by $\exp(-\int_{-\theta_1}^s b_n(r,x)\,dr)$
and integrating from $-\theta_1$ to $s$, we obtain
\[
w_n(s,x)\ge w_n(-\theta_1,x)\exp\left(\int_{-\theta_1}^s b_n(r,x)\,dr\right)
+d(\kappa a_1-\eta_n)\int_{-\theta_1}^s\exp\left(\int_\tau^s b_n(r,x)\,dr\right)\,d\tau.
\]
For $-\theta_1/2\le s\le0$, $-L_1-\rho\le x_1\le-L_1$ and all large $n$, it follows from
\eqref{eq5.6} and $|b_n|\le C$ that
\begin{equation}\label{eq5.10}
w_n(s,x)\ge-e^{C\theta_1}\eta_n+\frac{d\theta_1}{2}e^{-C\theta_1}(\kappa a_1-\eta_n)
\ge\frac{d\theta_1}{4}e^{-C\theta_1}\kappa a_1,
\end{equation}
where we have used the fact that $s+\theta_1\ge\theta_1/2$ and $\eta_n\to0$.
Thus \eqref{eq5.9} implies
\[
w_n(s,x)\ge a_2 \quad\text{for }
 -\theta_2\le s\le0,\ 
-L_2 \leq x_1\le-\delta/2\ \  \mbox{ and  all large $n$,}
\]
where 
\[
a_2:=a_1\min\{1,d\theta_1 e^{-C\theta_1}\kappa/4\}>0,\ \theta_2=\theta_1/2,\ L_2:=L_1+\rho.
\]

Continuing this process from $j=1,2,...$, until $j=m$  with $m$ satisfying $\delta+m\rho\geq M$, we obtain
\[
w_n(s,x)\ge a_m \quad\text{for }
 -\theta_m\le s\le0,\ 
-L_m \leq x_1\le-\delta/2\ \  \mbox{ and  all large $n$.}
\]
Taking $s=0$ gives \eqref{eq5.4}.

\Needspace{5\baselineskip}
\smallskip
\noindent\textbf{Step 2.} \textit{We use the trapping property \eqref{eq5.2} to show that $\xi_*-C^*\varepsilon\in\mathcal S$ for some $\varepsilon>0$, reaching the desired contradiction.}

Since $\phi_0(-\infty)=1$ and $\phi_0'(-\infty)=0$, we can choose $M>2\delta+1$ so large that
\[
\phi_0(z)\ge\frac12,\quad -\phi_0'(z)\le\frac1{8C^*}
\quad\text{for }z\le-M+1.
\]
With $a_M$ as in \eqref{eq5.4}, choose $\varepsilon_*>0$ so small that
$2C^*\varepsilon<\min\{1,\delta\}$ and $2C^*\varepsilon\|\phi_0'\|_\infty\le a_M$ for every $\varepsilon\in (0, \varepsilon_*]$.

We claim that, for  every $\varepsilon\in (0, \varepsilon_*]$ and all sufficiently large $n$,
\begin{equation}\label{eq:shifted-profile}
u_n(0,x)\le(1+\varepsilon)\phi_0(x_1+2C^*\varepsilon)\quad\text{for all }x\in\R^N.
\end{equation}
Take $n_0$ so large that \eqref{eq5.4} holds and $\eta_n\le\varepsilon/4$ for $n\geq n_0$.
For $x_1\le-M$, we have $x_1+2C^*\varepsilon\le-M+1$. Hence, by \eqref{eq5.6} and the choice of $M$, for such $x$ and $n\geq n_0$,
\[
u_n(0,x)\le\phi_0(x_1)+\eta_n
\le\phi_0(x_1+2C^*\varepsilon)+\frac{2C^*\varepsilon}{8C^*}+\frac{\varepsilon}{4}
\le(1+\varepsilon)\phi_0(x_1+2C^*\varepsilon).
\]
For $-M<x_1\le-\delta/2$, \eqref{eq5.4} and the choice of $\varepsilon$ give, for all large $n$,
\[
u_n(0,x)\le\phi_0(x_1)-a_M\le\phi_0(x_1+2C^*\varepsilon).
\]
For $x_1>-\delta/2$, \eqref{eq5.3} gives $x_1+K(t_n)+\xi_*>h(t_n)$, so $u_n(0,x)=0$.
Thus \eqref{eq:shifted-profile} always holds.

Now set $\xi:=\xi_*-2C^*\varepsilon$. By \eqref{eq5.3}, \eqref{eq:shifted-profile} and the definition of $u_n$, for every $\varepsilon\in (0,\varepsilon_*]$ and all large $n$ (depending on $\varepsilon$) we have
\[
\begin{cases}
h(t_n)\le K(t_n)+\xi_*-2\delta<K(t_n)+\xi,\\
u(t_n,x)\le(1+\varepsilon)\phi_0(x_1-K(t_n)-\xi)\ \mbox{ for all }\  x\in\R^N.
\end{cases}
\]
Thus $\xi=\xi_*-2C^*\varepsilon\in\mathcal S(\epsilon)$ for every $\varepsilon\in (0, \varepsilon_*]$.
Applying \eqref{eq5.2}, we obtain $\xi+C^*\varepsilon=\xi_*-C^*\varepsilon\in\mathcal S$,
which contradicts the definition of $\xi_*$.
\end{proof}

\subsection{\texorpdfstring{Convergence of $h(t)-c_0t$ and $g(t)+c_0t$}{Convergence of h(t)-c0t and g(t)+c0t} for $N=1$}\label{sec5.2}
\begin{theorem}\label{tm5.2}
Let $\mathcal S$ be given by \eqref{eq5.1} with $N=1$.
Under the assumptions of Theorem~\ref{tm1.3}\textup{(i)}, we have
\[
\lim_{t\to\infty}[h(t)-c_0t]=\min\mathcal S\in\R.
\]
\end{theorem}

\begin{proof}
\noindent\textbf{Step 1.} \textit{We construct an upper solution to show that $\mathcal S\ne\varnothing$.}

By \eqref{eq3.14} and $0\le\phi_0\le1$, we may choose $\omega>0$ so small that
\begin{equation}\label{eq5.11}
\inf_{z\le0}\bigl[-2c_0\phi_0'(z)-\mathcal L[\phi_0](z)-\omega\phi_0(z)\bigr]>0.
\end{equation}

Set $C^*=2c_0/\omega$.
Let $T>1$, $0<\varepsilon<1$ and $\xi\in\R$. For $t\ge T$, set
\begin{equation}\label{eq5.12}
\left\{\begin{aligned}
&\bar h(t)=c_0t+\xi+C^*\varepsilon\bigl(1-e^{-\omega(t-T)}\bigr),\\
&\bar u(t,x)=\bigl(1+\varepsilon e^{-\omega(t-T)}\bigr)\phi_0(x-\bar h(t)),\quad x\in\R.
\end{aligned}\right.
\end{equation}

For $t>T$ and $g(t)<x<\bar h(t)$, put $z=x-\bar h(t)$. Since $J\ge0$, we have
\[
\int_{g(t)}^{\bar h(t)}J(x-y)\bar u(t,y)\,dy
\le\bigl(1+\varepsilon e^{-\omega(t-T)}\bigr)
\int_{-\infty}^0 J(z-y)\phi_0(y)\,dy
=\bigl(1+\varepsilon e^{-\omega(t-T)}\bigr)A_*[\phi_0](z).
\]
By \eqref{F}, as $\sigma\to0$,
\begin{equation}\label{eq5.13}
(1+\sigma)f(v)-f((1+\sigma)v)
=\sigma[f(v)-vf'(v)]+o(|\sigma|)
\quad\text{uniformly for }0\le v\le2.
\end{equation}
For $t>T$ and $g(t)<x<\bar h(t)$, we obtain from
\eqref{eq1.3}, \eqref{eq2.40}, \eqref{eq5.12} and \eqref{eq5.13} that
\begin{equation}\label{eq:upper-pde}
\begin{aligned}
&\bar u_t(t,x)-d\int_{g(t)}^{\bar h(t)}J(x-y)\bar u(t,y)\,dy+d\bar u(t,x)-f(\bar u(t,x))\\
\ge\;&{-}\omega\varepsilon e^{-\omega(t-T)}\phi_0(z)
+\bigl(1+\varepsilon e^{-\omega(t-T)}\bigr)
\bigl[(c_0-\bar h')\phi_0'(z)+f(\phi_0(z))\bigr]-f(\bar u(t,x))\\
=\;&\varepsilon e^{-\omega(t-T)}
\bigl[-2c_0\phi_0'(z)-\mathcal L[\phi_0](z)-\omega\phi_0(z)+o(1)\bigr]>0,
\end{aligned}
\end{equation}
where the last inequality follows from \eqref{eq5.11} for $0<\varepsilon\le\varepsilon_*$,
with $\varepsilon_*>0$ sufficiently small and independent of $T$ and $\xi$.

For $t\ge T$, we have $\bar u(t,g(t))\ge0$, $\bar u(t,\bar h(t))=0$ and
\begin{equation}\label{eq:upper-speed}
\begin{aligned}
&\bar h'(t)-\mu\int_{g(t)}^{\bar h(t)}\int_{\bar h(t)}^\infty J(x-y)\bar u(t,x)\,dy\,dx\\
\ge\;&\bar h'(t)-\bigl(1+\varepsilon e^{-\omega(t-T)}\bigr)\F_\infty[\phi_0]
=c_0\varepsilon e^{-\omega(t-T)}>0.
\end{aligned}
\end{equation}

Now fix $0<\varepsilon\le\varepsilon_*$. By \eqref{eq3.1}, we may choose $T>1$ so large that
\[
\sup_{x\in\R}u(T,x)\le1+\varepsilon/2.
\]
Since $\phi_0(-\infty)=1$, we can choose $\xi$ so large that $h(T)<c_0T+\xi=\bar h(T)$ and
\[
u(T,x)\le1+\varepsilon/2\le(1+\varepsilon)\phi_0(h(T)-c_0T-\xi)
\le\bar u(T,x)
\quad\text{for }g(T)\le x\le h(T).
\]
By the comparison principle and \eqref{eq5.12}, for $t\ge T$ and $x\in\R$,
\begin{equation}\label{eq5.16a}
\left\{\begin{aligned}
&h(t)\le \bar h(t)\le c_0t+\xi+C^*\varepsilon,\\
&u(t,x)\le \bar u(t,x)\le\phi_0(x-c_0t-\xi-C^*\varepsilon)
+\varepsilon e^{-\omega(t-T)},
\end{aligned}\right.
\end{equation}
where we used the monotonicity of $\phi_0$ and $0\le\phi_0\le1$.
Thus $\xi+C^*\varepsilon\in\mathcal S$ by \eqref{eq5.1}, and hence $\mathcal S\ne\varnothing$.

\Needspace{8\baselineskip}
\medskip
\noindent\textbf{Step 2.} \textit{We use the upper solution constructed in Step~1 to verify \eqref{eq5.2}.}

Suppose $\xi\in\mathcal S(\varepsilon)$ and $0<\varepsilon\le\varepsilon_*$. Let $t_n\to\infty$ be the sequence given by $S(\varepsilon)$.
Then for all large $n$ and $T=t_n$ we have
\[
\left\{\begin{aligned}
&h(T)\le c_0T+\xi,\\
&u(T,x)\le(1+\varepsilon)\phi_0(x-c_0T-\xi)\quad\text{for all }x\in\R.
\end{aligned}\right.
\]
It follows from \eqref{eq5.12} that $h(T)\le\bar h(T)$ and $u(T,x)\le\bar u(T,x)$ for all $x\in\R$.
By \eqref{eq:upper-pde} and \eqref{eq:upper-speed}, we can use   the comparison principle to obtain as in Step~1 that \eqref{eq5.16a} holds, which clearly implies
$\xi+C^*\varepsilon\in\mathcal S$.
This proves \eqref{eq5.2}.

\Needspace{6\baselineskip}
\smallskip
\noindent\textbf{Step 3.} \textit{We construct a lower solution to show that $h(t)-c_0t$ is bounded from below.}

For $r\ge1$, set
\begin{equation}\label{eq5.14}
\eta(r)=r^{-3/2}+\frac2{c_0}\bigl(\F_\infty[1]-\F_r[1]\bigr).
\end{equation}
By \eqref{eq2.48}, $\eta(r)\downarrow0$ as $r\to\infty$ and
\[
0<-\eta'(r)=\frac32r^{-5/2}
+\frac{4\mu}{c_0}\int_{2r}^\infty J(y)\,dy
\le Cr^{-2}=o(\eta(r))\quad\text{as }r\to\infty,
\]
where we have used \eqref{M2} and the fact that
$\eta(r)\ge r^{-3/2}$.

Let $R_0\ge1$ and $T_1>0$. For $t\ge T_1$, set
\[
\left\{\begin{aligned}
&\underline h'(t)=c_0-2c_0\eta(\underline h(t)),\quad \underline h(T_1)=R_0,\\
&\underline u(t,x)=(1-\eta(\underline h(t)))\phi_0(|x|-\underline h(t)),\quad x\in\R.
\end{aligned}\right.
\]
For $R_0$ sufficiently large, $c_0/2\le \underline h'(t)\le c_0$ for $t\ge T_1$.
We show that $(\underline u,-\underline h,\underline h)$ is a lower solution of \eqref{eq1.2} for suitable $R_0$ and $T_1$.

For $t>T_1$ and $|x|<\underline h(t)$, put $z=|x|-\underline h(t)$. Since $J$ and $\underline u$ are even, it follows from \eqref{eq2.13} that
\[
\int_{-\underline h(t)}^{\underline h(t)} J(x-y)\underline u(t,y)\,dy=(1-\eta(\underline h(t)))A_{\underline h(t)}[\phi_0](z).
\]
Moreover, by \eqref{M2} and \eqref{eq2.45},
\[
\sup_{-\underline h(t)\le z\le0}
|A_*[\phi_0](z)-A_{\underline h(t)}[\phi_0](z)|
\le C\underline h(t)^{-2}=o(\eta(\underline h(t)))
\quad\text{as }\underline h(t)\to\infty.
\]
Thus, using \eqref{eq1.3}, \eqref{eq2.40} and \eqref{eq5.13}, we obtain
\[
\begin{aligned}
&\underline u_t(t,x)-d\int_{-\underline h(t)}^{\underline h(t)} J(x-y)\underline u(t,y)\,dy+d\underline u(t,x)-f(\underline u(t,x))\\
=\;&{-}\underline h'(t)\eta'(\underline h(t))\phi_0(z)
+d(1-\eta(\underline h(t)))\bigl[A_*[\phi_0](z)-A_{\underline h(t)}[\phi_0](z)\bigr]\\
&+2c_0\eta(\underline h(t))(1-\eta(\underline h(t)))\phi_0'(z)
+(1-\eta(\underline h(t)))f(\phi_0(z))-f(\underline u(t,x))\\
=\;&\eta(\underline h(t))\bigl[2c_0\phi_0'(z)+\mathcal L[\phi_0](z)\bigr]+o(\eta(\underline h(t)))<0,
\end{aligned}
\]
where the last inequality follows from \eqref{eq3.14} when $\underline h(t)$ is sufficiently large.

For $t\ge T_1$, $\underline u(t,\pm \underline h(t))=0$. By \eqref{eq2.45} and \eqref{eq5.14},
\[
\begin{aligned}
&\mu\int_{-\underline h(t)}^{\underline h(t)}\int_{\underline h(t)}^\infty J(x-y)\underline u(t,x)\,dy\,dx-\underline h'(t)
=(1-\eta(\underline h(t)))\F_{\underline h(t)}[\phi_0]-\underline h'(t)\\
\ge\;&c_0\eta(\underline h(t))-\bigl(\F_\infty[1]-\F_{\underline h(t)}[1]\bigr)-C\underline h(t)^{-2}
\ge \tfrac12 c_0\eta(\underline h(t))-C\underline h(t)^{-2}>0.
\end{aligned}
\]
The corresponding inequality at $-\underline h(t)$ follows by symmetry.

We now fix $R_0$ sufficiently large. Since spreading occurs, we can choose $T_1$ so that
\[
[-R_0,R_0]\subset(g(T_1),h(T_1)),\quad \underline u(T_1,x)\le1-\eta(R_0)\le u(T_1,x)\quad\text{for }|x|\le R_0.
\]
By the comparison principle of Cao et al.~\cite{ref:free-boundary} and $\underline h'(t)\ge c_0/2$, for $t\ge T_1$,
\[
h(t)-c_0t\ge \underline h(t)-c_0t
=R_0-c_0T_1-2c_0\int_{T_1}^t \eta(\underline h(s))\,ds
\ge R_0-c_0T_1-4\int_{R_0}^\infty \eta(r)\,dr.
\]
Using \eqref{eq2.48} and \eqref{M2}, we obtain
\[
\begin{aligned}
\int_{R_0}^\infty \eta(r)\,dr
&=\frac{2}{\sqrt{R_0}}
+\frac{2\mu}{c_0}\int_{2R_0}^\infty J(y)
\int_{R_0}^{y/2}(y-2r)\,dr\,dy\\
&=\frac{2}{\sqrt{R_0}}
+\frac{\mu}{2c_0}\int_{2R_0}^\infty (y-2R_0)^2J(y)\,dy<\infty.
\end{aligned}
\]
Thus $h(t)-c_0t$ is bounded from below.
The conclusion now follows from Lemma~\ref{le5.1}.
\end{proof}

Applying Theorem~\ref{tm5.2} to $u(t,x)$ and $u(t,-x)$,
we obtain \eqref{eq1.13}.

\subsection{\texorpdfstring{Convergence of $h(t)-c_0t+k_N\log t$ for $N\geq 2$}{Convergence of h(t)-c0t+kN log t}}\label{sec5.3}
Assume that $N\ge2$ and $J$ has compact support. To prove \eqref{eq1.15}, we need the following finer estimates
for constructing upper and lower solutions of \eqref{eq1.1}
by perturbing the argument of $\phi_0$.

\begin{lemma}\label{le5.2}
Let $v_0$ and $v_*$ be given by \eqref{eq1.17}. For all sufficiently large $H$, define
\begin{equation}\label{eq5.15}
\Phi_H(z)=\phi_0\left(z+\frac{v_0(z)+c_0k_Nv_*(z)}{H\phi_0'(z)}\right),\ z\le0,\ \mbox{ and } \ \Phi_H(z)=0,\  z>0.
\end{equation}
 Then $0<\Phi_H(z)<1$ for $z<0$.
There exists a constant $C>0$, independent of $H$, such that
\begin{equation}\label{eq5.16}
|\Phi_H(z)-\phi_0(z)|\le\frac C H\phi_0(z),\quad
|\Phi_H'(z)-\phi_0'(z)|+H|\partial_H \Phi_H(z)|\le\frac C H\quad\text{for }z\le0,
\end{equation}
and
\begin{equation}\label{eq5.17}
\left\{\begin{aligned}
&\left|c_0\left(1-\frac{k_N}H\right)\Phi_H'+dA_H[\Phi_H]-d\Phi_H+f(\Phi_H)\right|
\le\frac C{H^2},\quad -H\le z<0,\\
&\left|\F_H[\Phi_H]-c_0\left(1-\frac{k_N}H\right)\right|\le\frac C{H^2}.
\end{aligned}\right.
\end{equation}
\end{lemma}

\begin{proof}
\noindent\textbf{Step 1.} \textit{We estimate $v_0+c_0k_Nv_*$.}
Recall from the proof of Proposition~\ref{le2.5} that $\mathcal L[\phi_0']=0$ and $\phi_0'(-\infty)=0$.
Let $L_J$ be as in Lemma~\ref{le2.3}.
Define $q(z)=\phi_0''(z)/\phi_0'(z)$ for $z\le0$ and set $q(z)=q(0)$ for $z>0$.
Then the function
\[
B(z):=-\frac{c_0}{d}q(z)-\int_\R J_*(y)\exp\left(\int_z^{z-y}q(s)\,ds\right)\,dy
\]
is continuous on $\R$. For $z<-L_J$, we have
\[
\exp\left(\int_z^{z-y}q(s)\,ds\right)=\frac{\phi_0'(z-y)}{\phi_0'(z)}
\quad\text{for }|y|\le L_J,
\]
and hence $B(z)=-1+f'(\phi_0(z))/d$ by $\mathcal L[\phi_0']=0$.
Since $q(z)=q(0)$ for $z>0$ and $J_*$ is supported in $[-L_J,L_J]$, we obtain
\[
B(-\infty)=-1+\frac{f'(1)}d,\quad
B(+\infty)=-\frac{c_0}{d}q(0)-\int_\R J_*(y)e^{-yq(0)}\,dy.
\]
Applying Lemma~3.4 of~\cite{ref:zhang-li-wang} to $q$ with $c=-c_0/d$, we obtain
\begin{equation}\label{eq5.18}
\lim_{z\to-\infty}\frac{\phi_0''(z)}{\phi_0'(z)}=\lambda,
\end{equation}
where $\lambda$ satisfies
\[
d\int_\R J_*(y)e^{-\lambda y}\,dy-d+c_0\lambda+f'(1)=0.
\]
Since $\phi_0'(-\infty)=0$, we have $\lambda\ge0$, and hence $\lambda>0$ by $f'(1)<0$.

Let $v=v_0+c_0k_Nv_*$. We claim that
\begin{equation}\label{eq5.19}
|v(z)|\le C|z|\,|\phi_0'(z)|,\quad |v'(z)|\le C(1+|z|)|\phi_0'(z)|,\quad z\le0.
\end{equation}
By \eqref{eq5.18}, $q$ is bounded on $(-\infty,0]$ and $q\ge\lambda/2$ near $-\infty$.
Hence, for $z,z+y\le0$ and $y\le L_J$,
\begin{equation}\label{eq:phi0-prime-shift}
|\phi_0'(z+y)|=|\phi_0'(z)|\exp\left(\int_z^{z+y}q(s)\,ds\right)\le Ce^{\lambda y/2}|\phi_0'(z)|.
\end{equation}
Taking $z=0$ gives $|\phi_0'(y)|\le Ce^{\lambda y/2}$ for $y\le0$.
Since $\phi_0=0$ on $[0,\infty)$, for $z\le0$ and $|y|\le L_J$,
\[
\begin{aligned}
1-\phi_0(z+y)
=\int_{-\infty}^{\min\{y,-z\}}|\phi_0'(z+s)|\,ds\le C|\phi_0'(z)|\int_{-\infty}^{L_J}e^{\lambda s/2}\,ds
\le C|\phi_0'(z)|.
\end{aligned}
\]
Thus, by the evenness of $J_*$,
\[
\begin{aligned}
\left|\int_\R yJ_*(y)\phi_0(z+y)\,dy\right|
=\left|\int_\R yJ_*(y)[\phi_0(z+y)-1]\,dy\right|
\le C|\phi_0'(z)|.
\end{aligned}
\]
Together with the boundedness of $q$, these estimates yield
\begin{equation}\label{eq5.20}
\begin{aligned}
1-\phi_0(z)+|\phi_0''(z)|+\left|\int_\R yJ_*(y)\phi_0(z+y)\,dy\right|\le C|\phi_0'(z)|\le Ce^{\lambda z/2},\quad z\le0.
\end{aligned}
\end{equation}
In particular, $|\mathcal L[v]|\le C|\phi_0'|$ by \eqref{eq1.17}.

In view of \eqref{eq5.18} and $f'(1)<0$, choose $S>L_J$ so large that
$f'(\phi_0(z))<0$ and $\phi_0''(z+y)<0$ for $z<-S$ and $|y|\le L_J$.
Since $\mathcal L[\phi_0']=0$ and $J_*$ is even, we have, for $z<-S$,
\[
\mathcal L[z\phi_0'](z)
=c_0\phi_0'(z)+d\int_0^{L_J}yJ_*(y)[\phi_0'(z+y)-\phi_0'(z-y)]\,dy
\le c_0\phi_0'(z).
\]
Since $v\in C^1([-S,0])$, $v(0)=0$ and $\phi_0'<0$ on $[-S,0]$, it follows from the above estimates that,
for all sufficiently large $C_1>0$, $w:=C_1z\phi_0'\pm v$ satisfies
\[
\mathcal L[w]\le0\quad\text{in }(-\infty,-S),\quad
w\ge0\quad\text{on }[-S,\infty).
\]
By \eqref{eq5.20} and Corollary~\ref{co2.6}, $w(-\infty)=0$.
The maximum principle now gives $|v(z)|\le C_1z\phi_0'(z)$ for $z\le0$.
Finally, by \eqref{eq1.16},
\[
c_0v'(z)=\mathcal L[v](z)+[d-f'(\phi_0(z))]v(z)-d\int_{-\infty}^0J_*(z-\xi)v(\xi)\,d\xi,\quad z<0.
\]
Since $J_*$ is even and supported in $[-L_J,L_J]$, setting $\xi=z+y$ gives
\[
\left|\int_{-\infty}^0J_*(z-\xi)v(\xi)\,d\xi\right|=\left|\int_{-L_J}^{\min\{L_J,-z\}}J_*(y)v(z+y)\,dy\right|\le\sup_{\substack{|y|\le L_J\\z+y\le0}}|v(z+y)|.
\]
Moreover, by \eqref{eq:phi0-prime-shift}, we have, for $|y|\le L_J$ and $z,z+y\le0$,
\[
|v(z+y)|\le C|z+y|\,|\phi_0'(z+y)|\le C(|z|+L_J)e^{\lambda y/2}|\phi_0'(z)|\le C(1+|z|)|\phi_0'(z)|.
\]
It follows from $|\mathcal L[v]|\le C|\phi_0'|$ and the boundedness of $f'$ on $[0,1]$ that
\[
|v'(z)|\le C\bigl[|\phi_0'(z)|+\sup_{\substack{|y|\le L_J\\z+y\le0}}|v(z+y)|\bigr]\le C(1+|z|)|\phi_0'(z)|.
\]
This proves \eqref{eq5.19}.

\smallskip
\noindent\textbf{Step 2.} \textit{We estimate $\Phi_H-\phi_0$ and $c_0\Phi_H'+f(\Phi_H)$.}
By \eqref{eq5.19} and the boundedness of $q$,
\begin{equation}\label{eq5.21}
\left|\frac{v(z)}{\phi_0'(z)}\right|\le C|z|,\quad \left|\left(\frac{v}{\phi_0'}\right)'(z)\right|=\frac{|v'(z)-q(z)v(z)|}{|\phi_0'(z)|}\le C(1+|z|)\quad\text{for }z\le0.
\end{equation}
Thus, for all sufficiently large $H$ and $z\le0$,
\[
z+\frac{v(z)}{H\phi_0'(z)}\le z+\frac{C|z|}H\le\frac z2,
\]
and hence $0<\Phi_H(z)<1$ for $z<0$.
Moreover, \eqref{eq5.20} gives
\[
|\phi_0'(y)|+|\phi_0''(y)|\le Ce^{\lambda y/2}\le Ce^{\lambda z/4}\quad\text{for }y\le z/2\le0.
\]
By the mean value theorem and \eqref{eq5.21},
\begin{equation}\label{eq:profile-shift-estimate}
|\Phi_H(z)-\phi_0(z)|+\left|\phi_0'\left(z+\frac{v(z)}{H\phi_0'(z)}\right)-\phi_0'(z)\right|\le\frac CH\left|\frac{v(z)}{\phi_0'(z)}\right|e^{\lambda z/4}\le\frac{C|z|}H e^{\lambda z/4}.
\end{equation}
The first estimate in \eqref{eq5.16} now follows from
\[
|z|e^{\lambda z/4}\le C\min\{1,|z|\}\le C\phi_0(z),
\]
where the last inequality was used in the proof of Corollary~\ref{co2.6}.
Differentiating \eqref{eq5.15} with respect to $z$ and $H$, we obtain
\[
\Phi_H'(z)=\phi_0'\left(z+\frac{v(z)}{H\phi_0'(z)}\right)\left[1+\frac1H\left(\frac v{\phi_0'}\right)'(z)\right],\quad H\partial_H\Phi_H(z)=-\frac{v(z)}{H\phi_0'(z)}\phi_0'\left(z+\frac{v(z)}{H\phi_0'(z)}\right).
\]
It follows from \eqref{eq5.20}--\eqref{eq:profile-shift-estimate} that
\[
|\Phi_H'(z)-\phi_0'(z)|+H|\partial_H\Phi_H(z)|\le\frac CH(1+|z|)e^{\lambda z/4}\le\frac CH.
\]

For $z<0$, \eqref{eq1.3} gives
$c_0\phi_0'+f(\phi_0)=d(\phi_0-A_*[\phi_0])$.
Differentiating the right-hand side twice and using $\phi_0(0)=0$, we obtain
\[
(c_0\phi_0'+f(\phi_0))''(z)=d\bigl[\phi_0''(z)-A_*[\phi_0''](z)+J_*(z)\phi_0'(0)\bigr]=O(e^{\lambda z/2}),
\]
where the estimate follows from \eqref{eq5.20} and the compact support of $J_*$.
By \eqref{eq5.21} and \eqref{eq:profile-shift-estimate},
\[
\left|\frac{v}{H\phi_0'}\right|^2e^{\lambda z/4}+\frac1H\left|\left(\frac v{\phi_0'}\right)'\right|\left|\phi_0'\left(z+\frac{v}{H\phi_0'}\right)-\phi_0'(z)\right|\le\frac C{H^2}(1+|z|)^2e^{\lambda z/4}\le CH^{-2}.
\]
Applying Taylor's formula to $\phi_0$ and $c_0\phi_0'+f(\phi_0)$ at $z$, we obtain, uniformly for $z\le0$,
\begin{equation}\label{eq5.22}
\Phi_H(z)=\phi_0(z)+\frac{v(z)}{H\phi_0'(z)}\phi_0'(z)+O\left(\frac{z^2}{H^2}e^{\lambda z/4}\right)=\phi_0(z)+\frac{v(z)}H+O(H^{-2})
\end{equation}
and
\begin{equation}\label{eq5.23}
\begin{aligned}
&c_0\Phi_H'+f(\Phi_H)=[c_0\phi_0'+f(\phi_0)]\left(z+\frac{v}{H\phi_0'}\right)+\frac{c_0}H\left(\frac v{\phi_0'}\right)'\phi_0'\left(z+\frac{v}{H\phi_0'}\right)\\
=\;&c_0\phi_0'+f(\phi_0)+\frac{v}{H\phi_0'}[c_0\phi_0''+f'(\phi_0)\phi_0']+\frac{c_0}H\left(\frac v{\phi_0'}\right)'\phi_0'+O\left(\frac{(1+|z|)^2}{H^2}e^{\lambda z/4}\right)\\
=\;&c_0\phi_0'+f(\phi_0)+\frac vH[c_0q+f'(\phi_0)]+\frac{c_0}H(v'-qv)+O(H^{-2})\\
=\;&c_0\phi_0'+f(\phi_0)+\frac{c_0v'+f'(\phi_0)v}H+O(H^{-2}).
\end{aligned}
\end{equation}

\smallskip
\noindent\textbf{Step 3.} \textit{We prove \eqref{eq5.17}.}
For $-H/2\le z\le0$, \eqref{eq5.20} gives
\[
\left|\frac1{H+z}-\frac1H\right|\left|\int_\R yJ_*(y)\phi_0(z+y)\,dy\right|
\le\frac{C|z|\,|\phi_0'(z)|}{H^2}\le CH^{-2}.
\]
Hence, for $H>4L_J$, \eqref{eq2.24} and \eqref{eq5.16} give
\[
\begin{aligned}
&A_H[\Phi_H](z)-A_*[\Phi_H](z)=\frac{N-1}{2(H+z)}\int_\R yJ_*(y)\Phi_H(z+y)\,dy+O(H^{-2})\\
=\;&\frac{N-1}{2(H+z)}\int_\R yJ_*(y)\phi_0(z+y)\,dy+O(H^{-2})\\
=\;&\frac{N-1}{2H}\int_\R yJ_*(y)\phi_0(z+y)\,dy+O(H^{-2}).
\end{aligned}
\]
By \eqref{eq5.21} and the monotonicity of $\phi_0$, we have
\[
\Phi_H(y)=\phi_0\left(y+\frac{v(y)}{H\phi_0'(y)}\right)\ge\phi_0(y/2)\ge\phi_0(-H/8),\quad y\le-H/4.
\]
It follows from \eqref{eq2.21} and \eqref{eq5.20} that, for $-H\le z<-H/2$,
\[
|A_H[\Phi_H](z)-A_*[\Phi_H](z)|\le2\sup_{y\le-H/4}[1-\Phi_H(y)]
\le2[1-\phi_0(-H/8)]\le Ce^{-\lambda H/16}.
\]
Moreover, by \eqref{eq2.44} and \eqref{eq5.20}, for $-H\le z<-H/2$,
\[
\frac{|\mathcal L[v_0](z)|}H=\frac{d(N-1)}{2H}\left|\int_\R yJ_*(y)\phi_0(z+y)\,dy\right|\le\frac CH e^{-\lambda H/4}\le CH^{-2}.
\]
Hence, uniformly for $-H\le z<0$,
\[
d\bigl(A_H[\Phi_H]-A_*[\Phi_H]\bigr)(z)=-\frac{\mathcal L[v_0](z)}H+O(H^{-2}).
\]

Since $\|A_*[w]\|_\infty\le\|w\|_\infty$, it follows from \eqref{eq5.22}, \eqref{eq5.23} and \eqref{eq1.3} that
\begin{equation}\label{eq5.24}
\begin{aligned}
&c_0\Phi_H'+dA_*[\Phi_H]-d\Phi_H+f(\Phi_H)\\
=\;&c_0\phi_0'+dA_*[\phi_0]-d\phi_0+f(\phi_0)
+\frac1H\mathcal L[v]+O(H^{-2})\\
=\;&\frac{\mathcal L[v]}H+O(H^{-2}).
\end{aligned}
\end{equation}
Adding the last two expansions and using \eqref{eq1.17} and \eqref{eq5.16}, we obtain
\[
\begin{aligned}
&c_0\Phi_H'+dA_H[\Phi_H]-d\Phi_H+f(\Phi_H)=\frac{\mathcal L[v]-\mathcal L[v_0]}H+O(H^{-2})\\
=\;&\frac{c_0k_N}H\mathcal L[v_*]+O(H^{-2})=\frac{c_0k_N}H\phi_0'+O(H^{-2})=\frac{c_0k_N}H\Phi_H'+O(H^{-2}).
\end{aligned}
\]
Finally, by \eqref{eq1.19} and the definition of $v$,
\[
G_0+\F_\infty[v]=G_0+\F_\infty[v_0]+c_0k_N\F_\infty[v_*]=-c_0k_ND_0+c_0k_N(D_0-1)=-c_0k_N.
\]
Hence, by \eqref{eq2.22}, \eqref{eq5.22} and $G[\phi_0]=G_0$,
\begin{align*}
\F_H[\Phi_H]&=\F_\infty[\Phi_H]+\frac{G[\Phi_H]}H+O(H^{-2})\\
&=c_0+\frac{G_0+\F_\infty[v]}H+O(H^{-2})=c_0\left(1-\frac{k_N}H\right)+O(H^{-2}).\qedhere
\end{align*}
\end{proof}

\Needspace{6\baselineskip}
\begin{theorem}\label{tm5.3}
Let $K(t)=c_0t-k_N\log t$ and let $\mathcal S$ be given by \eqref{eq5.1}.
Under the assumptions of Theorem~\ref{tm1.3}\textup{(ii)}, with $J$ compactly supported, we have
\[
\lim_{t\to\infty}\bigl[h(t)-c_0t+k_N\log t\bigr]=\min\mathcal S\in\R.
\]
\end{theorem}

\begin{proof}
As $u$ is radial and $\phi_0$ is nonincreasing, we may take $x=re_1$, $r\ge0$, in \eqref{eq5.1} and \eqref{eq5.2}.

\smallskip
\noindent\textbf{Step 1.} \textit{We construct upper and lower solutions of \eqref{eq1.1}.}
By \eqref{eq3.14}, choose $\omega>0$ so small that
\begin{equation}\label{eq5.25}
\inf_{z\le0}\left[-2c_0\phi_0'(z)-\mathcal L[\phi_0](z)-\frac{3\omega}2\phi_0(z)\right]>0.
\end{equation}
Let $C^*=8c_0/\omega$ and $0<\varepsilon<1/4$. Take $T>e^2$ so large that $(\log T)/\sqrt T\le\varepsilon^2$.
For $|\xi|\le k_N\log T$, $t\ge T$ and $r\ge0$, set
\begin{equation}\label{eq5.26}
\left\{\begin{aligned}
&H_\pm(t)=K(t)+\xi\pm C^*\varepsilon\left(1-\frac1{\sqrt{1+\omega(t-T)}}\right),\\
&U_\pm(t,r)=\left(1\pm\frac{2\varepsilon}{[1+\omega(t-T)]^{3/2}}\right)
\Phi_{H_\pm(t)}(r-H_\pm(t)).
\end{aligned}\right.
\end{equation}
To simplify notation, we write $(H,U)$ for $(H_\pm,U_\pm)$.
Then for $t\ge T$, we have
\[
|H-c_0t|\le k_N(\log T+\log t)+C^*\varepsilon\le C\log t,\quad
H'=K'(t)\pm\frac{4c_0\varepsilon}{[1+\omega(t-T)]^{3/2}}.
\]
Hence
\begin{equation}\label{eq5.27}
\begin{aligned}
&H^{-2}+\left|K'(t)-c_0\left(1-\frac{k_N}H\right)\right|
=H^{-2}+\frac{k_N|H-c_0t|}{tH}
\\
\le\;&C\frac{\log t}{t^2}\le C\varepsilon^2 t^{-3/2}\le\frac{C\varepsilon^2}{[1+\omega(t-T)]^{3/2}}.
\end{aligned}
\end{equation}

\smallskip
\noindent\textbf{Step 2.} \textit{We verify the conditions for upper and lower solutions apart from the initial inequalities.}
By \eqref{eq5.26} and \eqref{eq5.27}, for $t\ge T$,
\begin{equation}\label{eq5.28}
H'=c_0\left(1-\frac{k_N}H\right)
+\frac{\pm4c_0\varepsilon+O(\varepsilon^2)}{[1+\omega(t-T)]^{3/2}}.
\end{equation}

For $t>T$ and $0\le r<H$, put $z=r-H$. Since $z_t=-H'$,
\eqref{eq5.26} and \eqref{eq2.14} give
\begin{equation}\label{eq5.29}
\left\{\begin{aligned}
&U_t(t,r)=\mp\frac{3\omega\varepsilon\Phi_H(z)}{[1+\omega(t-T)]^{5/2}}
+\left(1\pm\frac{2\varepsilon}{[1+\omega(t-T)]^{3/2}}\right)H'\bigl[\partial_H\Phi_H(z)-\Phi_H'(z)\bigr],\\
&d\int_0^H\widetilde J(r,\rho)U(t,\rho)\,d\rho-dU(t,r)
=\left(1\pm\frac{2\varepsilon}{[1+\omega(t-T)]^{3/2}}\right)d\bigl[A_H[\Phi_H](z)-\Phi_H(z)\bigr].
\end{aligned}\right.
\end{equation}
It follows from \eqref{eq5.16}, the first estimate in \eqref{eq5.17} and \eqref{eq5.28} that, for $-H\le z<0$,
\begin{equation}\label{eq5.30}
\begin{aligned}
&{-}H'\Phi_H'-dA_H[\Phi_H]+d\Phi_H-f(\Phi_H)\\
=\;&\left[c_0\left(1-\frac{k_N}H\right)-H'\right]\Phi_H'+O(H^{-2})\\
=\;&\frac{\mp4c_0\varepsilon+O(\varepsilon^2)}{[1+\omega(t-T)]^{3/2}}\bigl[\phi_0'(z)+O(H^{-1})\bigr]+O(H^{-2})\\
=\;&\frac{\mp4c_0\varepsilon\phi_0'(z)+O(\varepsilon^2)}{[1+\omega(t-T)]^{3/2}},
\end{aligned}
\end{equation}
where the last equality follows from \eqref{eq5.27} and the boundedness of $\phi_0'$.

By \eqref{eq5.16} and \eqref{eq5.27}, $\|\Phi_H-\phi_0\|_\infty\le C/H\le C\varepsilon$.
Since $f'$ is uniformly continuous on $[0,1]$, \eqref{eq5.13} and \eqref{eq2.40} give, uniformly for $t>T$ and $-H\le z<0$,
\begin{equation}\label{eq5.31}
\begin{aligned}
&\left(1\pm\frac{2\varepsilon}{[1+\omega(t-T)]^{3/2}}\right)f(\Phi_H)-f(U)\\
=\;&\frac{\pm2\varepsilon}{[1+\omega(t-T)]^{3/2}}
\bigl[f(\Phi_H)-\Phi_Hf'(\Phi_H)+o(1)\bigr]\\
=\;&\frac{2\varepsilon}{[1+\omega(t-T)]^{3/2}}
\bigl[\mp\mathcal L[\phi_0]+o(1)\bigr]\quad\text{as }\varepsilon\to0.
\end{aligned}
\end{equation}
By \eqref{eq5.16}, \eqref{eq5.27} and \eqref{eq5.28},
\[
|H'\partial_H\Phi_H|\le CH^{-2}\le\frac{C\varepsilon^2}{[1+\omega(t-T)]^{3/2}},\quad \frac{\Phi_H(z)}{1+\omega(t-T)}\le\Phi_H(z)\le\phi_0(z)+C\varepsilon.
\]
Combining these estimates with \eqref{eq5.29}--\eqref{eq5.31},
we obtain, for $t>T$ and $0\le r<H$,
\[
\begin{aligned}
&{\pm}\frac{[1+\omega(t-T)]^{3/2}}{2\varepsilon}
\left[U_t(t,r)-d\int_0^H\widetilde J(r,\rho)U(t,\rho)\,d\rho+dU(t,r)-f(U(t,r))\right]\\
=\;&{-}\frac{3\omega\Phi_H(z)}{2[1+\omega(t-T)]}+\left(1\pm\frac{2\varepsilon}{[1+\omega(t-T)]^{3/2}}\right)\bigl[-2c_0\phi_0'(z)+O(\varepsilon)\bigr]-\mathcal L[\phi_0](z)+o(1)\\
=\;&{-}\frac{3\omega\Phi_H(z)}{2[1+\omega(t-T)]}-2c_0\phi_0'(z)-\mathcal L[\phi_0](z)+o(1)\\
\ge\;&{-}2c_0\phi_0'(z)-\mathcal L[\phi_0](z)-\frac{3\omega}2\phi_0(z)+o(1)>0,
\end{aligned}
\]
where the last inequality follows from \eqref{eq5.25} for all sufficiently small $\varepsilon>0$.

It remains to verify the free boundary conditions.
By Lemma~\ref{le5.2}, $U$ is nonnegative and continuous on
$[T,\infty)\times[0,\infty)$. For $t\ge T$, we have $U(t,H(t))=0$ and, by
\eqref{eq2.14},
\[
\mu\int_0^H\left(\frac rH\right)^{N-1}U(t,r)
\int_H^\infty\widetilde J(r,\rho)\,d\rho\,dr
=\left(1\pm\frac{2\varepsilon}{[1+\omega(t-T)]^{3/2}}\right)\F_H[\Phi_H].
\]
It follows from \eqref{eq5.17}, \eqref{eq5.27}--\eqref{eq5.28} and
the definition of $k_N$ in \eqref{eq1.19} that
\[
\begin{aligned}
&{\pm}\left[H'-\left(1\pm\frac{2\varepsilon}{[1+\omega(t-T)]^{3/2}}\right)\F_H[\Phi_H]\right]\\
=\;&{\mp}\frac1H\bigl[G_0+\F_\infty[v_0]+c_0k_N(1+\F_\infty[v_*])\bigr]
+\frac{2\varepsilon(2c_0-\F_H[\Phi_H])+O(\varepsilon^2)}{[1+\omega(t-T)]^{3/2}}\\
=\;&\frac{2c_0\varepsilon+O(\varepsilon^2)}{[1+\omega(t-T)]^{3/2}}>0,
\end{aligned}
\]
provided $0<\varepsilon\le\varepsilon_*$ for some small $\varepsilon_*>0$.

\smallskip
\noindent\textbf{Step 3.} \textit{We show that $\mathcal S\ne\varnothing$ and $h(t)-K(t)$ is bounded.}
Fix $0<\varepsilon\le\varepsilon_*$ and let $C$ be as in \eqref{eq5.16}. For all sufficiently large $T$ and all $|\xi|\le k_N\log T$,
\[
\frac{C}{H_\pm(T)}=\frac{C}{K(T)+\xi}\le\frac{C}{c_0T-2k_N\log T}\le\frac{\varepsilon}{2}.
\]
Thus, by \eqref{eq5.16} and \eqref{eq5.26}, for $r\ge0$,
\begin{equation}\label{eq5.32}
\left\{\begin{aligned}
&U_+(T,r)\ge(1+2\varepsilon)(1-\varepsilon/2)\phi_0(r-K(T)-\xi)
\ge(1+\varepsilon)\phi_0(r-K(T)-\xi),\\
&U_-(T,r)\le(1-2\varepsilon)(1+\varepsilon/2)\phi_0(r-K(T)-\xi)
\le(1-\varepsilon)\phi_0(r-K(T)-\xi).
\end{aligned}\right.
\end{equation}

Take $\xi=k_N\log T$, so that $H_\pm(T)=c_0T$. By \eqref{eq1.14},
$h(T)-c_0T\to-\infty$ as $T\to\infty$. Since $\phi_0(-\infty)=1$, it follows from
\eqref{eq3.1} and \eqref{eq5.32} that for all large $T$,
$h(T)<c_0T$ and
\[
u(T,r)\le1+\varepsilon/2\le(1+\varepsilon)\phi_0(h(T)-c_0T)\le(1+\varepsilon)\phi_0(r-c_0T)\le U_+(T,r),\quad 0\le r\le h(T).
\]
Fix such a $T$. By \eqref{eq1.5} and \eqref{eq5.32}, we can choose $\tau>0$ so large that
$h(T+\tau)>c_0T$ and
\[
u(T+\tau,r)\ge1-\varepsilon\ge(1-\varepsilon)\phi_0(r-c_0T)\ge U_-(T,r),\quad 0\le r\le c_0T.
\]
By the comparison principle of Du and Ni~\cite{ref4},
we have, for $t\ge T$,
\[
\left\{\begin{aligned}
&h(t)\le H_+(t),\quad u(t,r)\le U_+(t,r),\quad r\ge0,\\
&h(t+\tau)\ge H_-(t),\quad u(t+\tau,r)\ge U_-(t,r),\quad r\ge0.
\end{aligned}\right.
\]
Since $K(t+\tau)-K(t)\to c_0\tau$ and $H_\pm(t)-K(t)\to\xi\pm C^*\varepsilon$ by \eqref{eq5.26}, we have
\[
\xi-C^*\varepsilon-c_0\tau\le\liminf_{t\to\infty}[h(t)-K(t)]
\le\limsup_{t\to\infty}[h(t)-K(t)]\le\xi+C^*\varepsilon.
\]
Moreover, by \eqref{eq5.16} and \eqref{eq5.26}, for $t\ge T$ and $r\ge0$,
\[
u(t,r)\le U_+(t,r)\le
\left(1+\frac{2\varepsilon}{[1+\omega(t-T)]^{3/2}}\right)
\left(1+\frac C{H_+(t)}\right)\phi_0(r-K(t)-\xi-C^*\varepsilon).
\]
Since $0\le\phi_0\le1$, we have
\[
\sup_{r\ge0}\bigl[u(t,r)-\phi_0(r-K(t)-\xi-C^*\varepsilon)\bigr]\le\left(1+\frac{2\varepsilon}{[1+\omega(t-T)]^{3/2}}\right)\left(1+\frac C{H_+(t)}\right)-1\to0
\]
as $t\to\infty$.
Thus $\xi+C^*\varepsilon\in\mathcal S$ by \eqref{eq5.1}.

\smallskip
\noindent\textbf{Step 4.} \textit{We verify \eqref{eq5.2} and complete the proof.}

Suppose $\xi\in\mathcal S(\varepsilon)$ and $0<\varepsilon\le\varepsilon_*$. Let $t_n\to\infty$ be the sequence given by $S(\varepsilon)$.
Then for all large $n$ and $T=t_n$ we have
 $|\xi|\le k_N\log T$ and \eqref{eq5.32} holds.
Moreover, by \eqref{eq5.26} and \eqref{eq5.32},
\[
\left\{\begin{aligned}
&h(T)\le K(T)+\xi=H_+(T),\\
&u(T,r)\le(1+\varepsilon)\phi_0(r-K(T)-\xi)\le U_+(T,r),\quad 0\le r\le h(T).
\end{aligned}\right.
\]
Then we can use the comparison principle as in Step~3 to obtain upper bounds for $h(t)$ and $u(t, x)$ which lead to
$\xi+C^*\varepsilon\in\mathcal S$.
This proves \eqref{eq5.2}. Lemma~\ref{le5.1} now gives
\eqref{eq1.15} with $H_\infty=\min\mathcal S$.
\end{proof}

\end{document}